\documentclass[11pt,a4paper,reqno]{amsart}
\usepackage[margin=2cm]{geometry}
\usepackage{amsmath,amsthm,mathtools}
\usepackage{fontspec,unicode-math}
\DeclareMathAlphabet{\amsbb}{U}{msb}{m}{n}
\AtBeginDocument{\let\mathbb\amsbb}
\usepackage{microtype,enumitem,booktabs,array,etoolbox,fancyhdr,graphicx}
\usepackage{tikz-cd,needspace}
\usepackage[unicode,hidelinks]{hyperref}
\setlist[enumerate]{itemsep=3pt,font=\upshape}
\newtheorem*{namedthm}{\namedthmname}
\newcounter{namedthm}
\makeatletter
\newenvironment{named}[1]
 {\def\namedthmname{#1}\refstepcounter{namedthm}%
  \namedthm\def\@currentlabel{#1}}
 {\endnamedthm}
\makeatother
\theoremstyle{plain}
\newtheorem{theorem}{Theorem}[section]
\newtheorem{lemma}[theorem]{Lemma}
\newtheorem{proposition}[theorem]{Proposition}

\newtheorem{corollary}[theorem]{Corollary}
\theoremstyle{definition}

\newtheorem{remark}[theorem]{Remark}
\newtheorem{example}[theorem]{Example}
\numberwithin{equation}{section}
\newcommand{\A}{\mathbb A}
\newcommand{\C}{\mathbb C}
\newcommand{\Z}{\mathbb Z}
\newcommand{\Gm}{\mathbb G_m}
\newcommand{\Nis}{\mathrm{Nis}}
\newcommand{\Sm}{\mathrm{Sm}}
\newcommand{\HI}{\mathrm{HI}}
\DeclareMathOperator{\B}{B}
\DeclareMathOperator{\iu}{i}
\DeclareMathOperator{\Spec}{Spec}
\DeclareMathOperator{\Res}{Res}
\DeclareMathOperator{\Hom}{Hom}

\DeclareMathOperator{\im}{im}
\DeclareMathOperator{\coker}{coker}
\DeclareMathOperator{\id}{id}

\title[MOTIVIC HUREWICZ AND MIXED MILNOR SYMBOLS]{The motivic Hurewicz map and mixed Milnor symbols}
\author{Peng Du}
\address{School of Mathematical Sciences, Zhejiang Normal University,
Jinhua 321004, Zhejiang, China}
\email{pengdudp@gmail.com}
\date{}
\hypersetup{pdftitle={The motivic Hurewicz map and mixed Milnor symbols},pdfauthor={Peng Du}}
\newcommand{\hpi}{\symbfit{\pi}}
\newcommand{\strongmid}{\mathrel{\vcenter{\hbox{\scalebox{1.55}[1.20]{$\mid$}}}}}
\newcommand{\strongnmid}{\mathrel{\mkern1.5mu\vcenter{\hbox{\scalebox{1.75}[1.36]{$\nmid$}}}\mkern1.5mu}}
\begin{document}
\begin{abstract}
Morel asked whether the degree-one motivic Hurewicz map is an epimorphism and whether its kernel is the commutator subgroup. We prove epimorphy for every pointed $\A^1$-connected space over a perfect field $k$. We also show that a Nisnevich sheaf of groups over $k$ is strongly $\A^1$-invariant if and only if it is very strongly $\A^1$-invariant in the sense of Asok, Bachmann and Hopkins. The category $\mathbf S_k$ of such sheaves is semi-abelian, hence Barr-exact. The Hurewicz map realises abelianisation in $\mathbf S_k$, so its kernel is the internal commutator of the motivic fundamental group. The ordinary commutator can be strictly smaller, even for a smooth rational affine sixfold over $\mathbb Q$. This answers Morel's second question in the negative.

For any integer $n>1$ and any number field $k$ containing all $2n$-th roots of unity, the discrepancy between the two commutators can be $\Z/n$ over $k$ and vanish over every completion. Over each number field we realise every finite abelian group as the entire discrepancy and determine the least dimension in our family of torus quotients for each nonzero group. Using mixed Milnor symbols, we exhibit a single smooth rational affine ninefold over $\mathbb Q$ whose discrepancy at the ground field contains every finite abelian group as a direct summand.
\end{abstract}
\maketitle
\makeatletter
\renewcommand{\tocsection}[3]{%
  \indentlabel{\@ifnotempty{#2}{\makebox[2.15em][l]{\ignorespaces#1 #2.}}}#3}
\patchcmd{\@tocline}{\hfil}{\leaders\hbox{\,.\,}\hfil}{}{}
\makeatother
{\large\setcounter{tocdepth}{1}\tableofcontents}
\section{Introduction}
For a pointed $\A^1$-connected space $\mathcal X$ over a perfect field $k$, Morel's Hurewicz theorem \cite[Theorem~6.35]{Morel} identifies
\[
 h_{\mathcal X}\colon\hpi_1^{\A^1}(\mathcal X)\longrightarrow
 \mathbf H_1^{\A^1}(\mathcal X)
\]
as initial among homomorphisms to strictly $\A^1$-invariant abelian sheaves (\emph{strict sheaves} for short). In \cite[Remark~6.36]{Morel} he asks whether this map is epic and whether its kernel is the commutator subgroup. We give an affirmative answer to the first question and a smooth affine counterexample to the second.

All sheaves are Nisnevich sheaves unless otherwise specified. We call strongly $\A^1$-invariant sheaves of groups \emph{strong groups}. Pullback along $U\times\A^1\to U$ preserves Nisnevich cohomology for every smooth $U$, in degrees zero and one for strong groups and in all degrees for strict sheaves \cite[Definition~1.4 and Lemma~1.5]{Bach}. Unqualified \emph{invariance} refers to sections alone.

Ordinary images, quotients, commutators and epimorphisms are taken in Nisnevich sheaves. In particular $[G,G]$ is the sheafification of the sectionwise commutator subgroup. Write $\mathbf S_k$ for the full category of strong groups.

Asok, Bachmann and Hopkins \cite[Remarks~3 and~4.3]{ABH} isolate two issues. The first is a gap in the proof of a quotient theorem used to deduce epimorphy. The second is whether the ordinary abelianisation of a very strongly $\A^1$-invariant group is $\A^1$-invariant.

\begin{named}{\textsc{Main Theorem A}}\label{main:A}
For a morphism $f\colon G\to H$ of strong groups over a perfect field, the ordinary image $I$ is strong and the sheaf $H/I$ of left cosets is invariant. The Hurewicz map of every pointed $\A^1$-connected space is an ordinary epimorphism.
\end{named}

\smallskip\noindent\textbf{The gap in the quotient argument.}
Choudhury and Hogadi stated the epimorphy and image assertions in \cite[Theorems~1.2 and~1.5]{CH}. Both proofs use their quotient theorem \cite[Theorem~1.3]{CH}. Asok, Bachmann and Hopkins pointed out in \cite[Remark~3]{ABH} that the proof of \cite[Lemma~2.9]{CH} contains a gap, leaving the proof of the quotient theorem incomplete. The latter is numbered Theorem~1.4 in their remark. We follow the preprint numbering specified in \cite{CH}. See also \cite[\S4 and acknowledgements]{BHS}, \cite[Appendix~B]{WW} for knot complements and \cite{GW} for related questions on coverings.

We prove Theorem~A directly. The homotopy fibre of $\B G\to\B H$ has a transitive $H$-action on henselian components. Choudhury's homogeneous-space theorem makes its component sheaf invariant, even for a nonnormal image. Sections~2--3 need no quotient theorem.

Asok, Bachmann and Hopkins call an invariant group \emph{very strongly $\A^1$-invariant} if every invariant quotient is strong \cite[Definition~2.6]{ABH}. They establish this for $\A^1$-solvable groups \cite[Proposition~2.11]{ABH}. Theorem~\ref{thm:very} removes the solvability assumption by lifting changes of frame on punctured neighbourhoods while keeping one parameter fixed.

\begin{named}{\textsc{Main Theorem A$'$}}\label{main:quot}
Every invariant quotient of a strong group over a perfect field is strong. Equivalently, the ordinary quotient of a strong group by a strong normal subgroup is strong. The category $\mathbf S_k$ is semi-abelian, hence Barr-exact. For a strong group every Nisnevich torsor on the complement of an affine hyperplane arrangement over $k$ is trivial.
\end{named}

A regular category is \emph{Barr-exact} if every internal equivalence relation is the kernel pair of a quotient \cite[\S2.1]{JMT}. Here the quotient is the ordinary sheaf quotient by the class of the identity. Corollary~\ref{cor:exactcategory} identifies the kernel of the Hurewicz map as the internal commutator in $\mathbf S_k$.

The change of frame in the proof gives specialisation to the punctured normal line bundle and gluing along any smooth divisor (Theorem~\ref{thm:torsorglue}). Deletion gives the assertions on arrangements here and in Corollary~\ref{cor:arrloop}. The end of Section~4 treats solvability, derived series and relative commutators as in \cite[Remarks~2.12, 4.6 and~4.8]{ABH}, and proves a Stallings comparison at each finite stage.

\smallskip\noindent\textbf{The ordinary abelianisation question.}
In \cite[Remark~4.3]{ABH}, Asok, Bachmann and Hopkins observed that it was unknown whether the ordinary abelianisation $G_{\rm ab}$ of a very strongly $\A^1$-invariant group sheaf $G$ is necessarily $\A^1$-invariant. For $G=\hpi_1^{\A^1}(\mathcal X)$ write $G_{\rm ab}=G/[G,G]$. Theorem~A identifies the discrepancy $\Delta_{\mathcal X}$ in the exact sequence
\[
 0\longrightarrow \Delta_{\mathcal X}\longrightarrow G_{\rm ab}
 \longrightarrow\mathbf H_1^{\A^1}(\mathcal X)\longrightarrow0,
 \qquad \Delta_{\mathcal X}=\ker h_{\mathcal X}/[G,G].
\]
If $G$ is very strongly invariant, invariance of $G_{\rm ab}$ would make it strong, hence strict. The universal property would then force $\Delta_{\mathcal X}=0$. Conversely, vanishing makes $G_{\rm ab}$ strict. Thus the question is exactly Morel's kernel question for these groups.

For a first example let $k=\C(x,y)$, $L=\C(u,v)$ with $u^2=x$, $v^2=y$, and let $p\colon\Spec L\to\Spec k$. Put $P=\Res_{L/k}\Gm$, $S=P\times\Gm$, $\mathcal K=p_*\mathbf K_2^M$, where $\mathbf K_2^M$ is the unramified Milnor $K$-theory sheaf with field values $\mathbf K_2^M(F)=K_2^M(F)$. The standard simple coroots $e_1-e_2$ and $e_2-e_3$ of $\mathrm{SL}_3$ give a map
\[
 S\longrightarrow H=\Res_{L/k}\mathrm{SL}_3,\qquad
 (a,b)\longmapsto\operatorname{diag}(a,a^{-1}b,b^{-1}).
\]
The second unit is pulled back from the base. Point $X=H/S$ by the identity coset.

\begin{named}{\textsc{Main Theorem B}}\label{main:B}
The variety $X$ is smooth, rational, affine and $\A^1$-connected of dimension $27$. Its fundamental group $\Pi$ has nilpotence class two and fits into a central exact sequence
\[
 1\longrightarrow\mathcal K\longrightarrow\Pi
 \xrightarrow{q} S\longrightarrow1,\qquad
 \mathbf H_1^{\A^1}(X)\cong S,\quad h_X=q.
\]
The ordinary abelianisation $\Pi_{\rm ab}$ fails to be invariant. One has
\[
 \Delta_X(k)\cong
 K_2^M(L)/\big(2K_2^M(L)+
 \langle\{a,b\} : a\in L^\times,\ b\in k^\times\rangle\big),
 \qquad \dim_{\mathbb F_2}\Delta_X(k)=|\C|.
\]
The symbol $\{u,v\}$ has order two in this quotient. After passage to a splitting field the recomputed Hurewicz kernel equals the ordinary commutator.
\end{named}

Theorem~B answers \cite[Remark~4.3]{ABH} in the negative. Both $\mathcal K$ and $S$ are strictly $\A^1$-invariant abelian sheaves. Thus $\Pi$ is very strongly $\A^1$-invariant by \cite[Proposition~2.11]{ABH}, independently of Theorem~A$'$. Even the two inclusions into $X\vee X$ fail to generate its fundamental group after ordinary abelianisation, as we explain after Corollary~\ref{cor:exactcategory}.

Theorem~\ref{thm:small} gives smaller examples over any characteristic-zero field $k$ admitting a quadratic extension. Over $k(s,t)$ their discrepancies contain direct sums of $|k|$ copies of $\Z/3$ in dimension six and of $\Z$ in dimension nine. The latter separates the two commutators even rationally. We can also keep both the variety and the ground field fixed.

\begin{named}{\textsc{Main Theorem B$'$}}\label{main:fixed}
There is a smooth rational affine $\A^1$-connected ninefold $Z_2$ over $\mathbb Q$ such that
\[
        \Delta_{Z_2}(\mathbb Q)\cong
        \bigoplus_{p\equiv5,7\ \mathrm{mod}\ 12}\mathbb F_p^\times/\{1,-1\}.
\]
Every finite abelian group occurs as a direct summand. Localisation identifies this group with the direct sum of the discrepancies over all completions. The ninefold is an $\mathrm{SL}_2$-torsor over a rational affine sixfold $Z_1$. Projection induces $\Delta_{Z_2}/3\simeq\Delta_{Z_1}$ as sheaves. Over the rational function field $\mathbb Q(z)$ the group $\Delta_{Z_2}(\mathbb Q(z))$ contains every countable direct sum of finitely generated abelian groups as a direct summand.
\end{named}

The varieties come from the two-dimensional torus of units of $\mathbb Q(\sqrt3)$. The proof in Section~\ref{sec:nine} computes the internal commutators by affine-line paths, then removes the split primes by ray classes. More generally, for a quadratic number field $L$, the ninefold contains all finite abelian groups in this sense precisely when at least two finite primes ramify. Its discrepancies over the completions determine $L$, even when the abstract group over $\mathbb Q$ is the same.

We return to the family containing the example of Theorem~B. Two coefficients govern its commutator. The first simple coroot pairs with itself to give $2$ and with the second to give $-1$. The latter coefficient puts every mixed symbol $\{a,b\}$, with $a\in L^\times$ and $b\in k^\times$, in the commutator. Modulo such symbols one can move a unit over $L$ along an affine line. In the proof of Theorem~\ref{thm:paths} we choose the interpolation so that at most one coordinate vanishes at any point. A Nisnevich neighbourhood isolates the vanishing coordinate. We can then set the corresponding symbol to zero without changing its class on the overlap. Thus for this family of quotients a single application of the sheaf $\mathscr S$ of naive $\A^1$-chain components gives
\[
 \mathscr S(\Delta_X)=*,\qquad
 \mathscr S(\Pi_{\rm ab})\xrightarrow{\sim}\mathbf H_1^{\A^1}(X).
\]
The general calculation distinguishes two subgroups of $\mathcal K$. With respect to the standard pairing $B$ of Section~\ref{sub:split-pairing}, the cocharacters $\lambda,\mu$ of Section~\ref{sub:weil} have Gram matrix $\bigl(\begin{smallmatrix}e&c\\ c&e'\end{smallmatrix}\bigr)$. Let $J_0$ be the image of the base Milnor sheaf. Write $D_{\rm mix}$ for the sheaf generated by mixed symbols and $g=\gcd(e,c)$. Then
\[
 [\Pi,\Pi]=e\mathcal K+gD_{\rm mix}+e'J_0,\qquad
 \ker h_X=g\mathcal K+e'J_0 .
\]
For $[L:k]>1$, projection to $S$ gives the Hurewicz map exactly when $g=1$. The range of saturated pairs matters even for small examples over number fields. An elementary divisor of order $7$ is attainable at size $3$, while one of order $3$ requires size at least $4$.

For classifying spaces alone the group law in Section~9 gives a shorter counterexample using the same path and residue.

\begin{named}{\textsc{Main Theorem C}}\label{main:C}
Let $A$ be a nonzero finite abelian group.
\begin{enumerate}
\item Let $k=\C(x,y)$. Then there is a finite extension $L/k$ for which a smooth rational affine $\A^1$-connected quotient $X$ of $\Res_{L/k}\mathrm{SL}_5$ by $(\Res_{L/k}\Gm)\times\Gm$ has $\bigoplus_{|\C|}A$ as a direct summand of $\Delta_X(k)$.
\item Over every number field $k$ there is a smooth rational affine $\A^1$-connected variety $X$ with $\Delta_X(k)\cong A$. For $k=\mathbb Q$ write $m=\exp A$ and let $M$ be its largest prime-power divisor. Let $\mathcal P$ consist of the integers $m\geqslant2$ not divisible by four whose odd prime divisors are all $1\bmod3$. In the family of Section~\ref{sub:weil} with $L$ a field the least dimension is
\[
 \begin{cases}
 14M-1& m\in\mathcal P,\\
 28M-1& m\notin\mathcal P,\ 4\nmid m,\\
 46M-1& 4\mid m .
 \end{cases}
\]
In particular the number of summands of order two is unbounded in dimension $27$. One can also arrange that $\Delta_X(\mathbb Q(\iu))=0$.
\item For any number fields $L/k$ in the family of Section~\ref{sub:weil}, localisation of $\Delta_X(k)$ onto the sum of the discrepancies over the completions is surjective. Its kernel is cyclic. A class of order $n>1$ in it forces $\mu_n\subset k$ and $n^2\strongmid[L:k]$. Over a given $k$ such a class occurs with $L/k$ Galois exactly when $\mu_{2n}\subset k$. Over each such base the least dimension for this order is $14n^2-1$ for odd $n$ and $23n^2-1$ for even $n$. In both cases one can take $L/k$ abelian, with global discrepancy $\Z/n$ and every local discrepancy zero.
\item The order of this kernel always divides $|\mu(k)|$. It divides $|\mu(k)|/2$ for all extensions and pairs unless $k\cap\mathbb Q(\mu_{2^\infty})$ is a nontrivial totally real extension of $\mathbb Q$. Over each exceptional base failure is possible in degree $d$ exactly when $4\mid d$ and $d$ has an odd prime divisor. In each such degree the least dimension is $23d-1$, starting with $275$ in degree $12$.
\end{enumerate}
\end{named}

For instance, over $\mathbb Q(\iu,\sqrt3)/\mathbb Q$ the two standard simple coroots of $\mathrm{SL}_3$ give a group of order two generated by $\{\sqrt3,1+\iu\}$. Nonvanishing uses only one residue in $\mathbb F_9$. More generally, let $L/k$ be any extension of number fields. At each finite place $w$ above $v$ let $\rho_w$ be the largest $d$ such that $L_w$ contains $\mu_d$ and every element of $k_v^\times$ is a $d$th power in $L_w$. We prove
\[
 K_2^M(L)/\langle\{a,b\} : a\in L^\times,\ b\in k^\times\rangle
 \xrightarrow{\sim}\bigoplus_{w\ {\rm finite}}K_2^M(L_w)/\rho_w .
\]
Each summand is cyclic of order $\rho_w$. For $g=1$ reduction modulo $e$ gives $\Delta_X(k)$. The finite calculation uses Brauer invariants and cyclotomic descent. A bound on the exponent using primes in ray classes gives the integral formula. Sections~5--8 are independent of Theorem~A$'$.

For example, over $\mathbb Q$ a single $\Z/8$ occurs in dimension $367$. For abelian extensions, the elementary divisor $2^a$ has even multiplicity in the integral mixed quotient for every integer $a\geqslant3$. The discrepancy can escape this restriction. The least dimension for a single $\Z/8$ in the abelian case is $2175$ by Theorem~\ref{thm:abelian-unrestricted}. Even an extension of the base of degree prime to $7$ can change the $7$-primary part (Corollary~\ref{cor:basejump}).

The localisation statements in Theorem~C turn on a different distinction. Mixed symbols can be isolated at one place. The term $e'J_0$ uses the same global class at every place. Theorem~\ref{thm:pt} computes these relations by Poitou--Tate duality. In Theorem~\ref{thm:invisible} the mixed group has two factors of order $n$. Both disappear locally, but the global relations form only the antidiagonal. At the first exceptional degree Theorem~\ref{thm:half} uses just one place, with local factors of degrees eight and four. The obstruction is already visible over $\mathbb Q(\sqrt2)$, whereas localisation is injective over $\mathbb Q$.

\begin{named}{\textsc{Main Theorem D}}\label{main:D}
For any finite separable extension $L/k$ in characteristic zero, with $P,S,\mathcal K$ defined as above, the comparison
$\mathbf H_2^{\Nis}(\B S)\to\mathbf H_2^{\A^1}(\B S)$
contains as a natural direct summand
\[
 P\otimes_\Z\Gm\longrightarrow\mathcal K,\qquad
 a\otimes b\longmapsto\{a,b\}.
\]
For the biquadratic example the cokernel of this summand is $\Delta_X$. More generally, for any quasi-trivial torus $T$ the comparison on second homology of $\B T$ is epic if and only if $T$ is split. Equivalently, the ordinary and internal commutators agree in $C/\Gamma_3 C$, where $C=T\amalg_{\mathbf S_k}T$ and $\Gamma_3 C$ is the third term of its internal lower central series. The subscript on $\amalg$ indicates that the coproduct is taken in $\mathbf S_k$. Both criteria hold also with rational coefficients.
\end{named}

The tensor product on the left is that of ordinary abelian sheaves. Section~9 uses the normalisation of a norm divisor to identify the universal strict target. A related calculation concerning Milnor--Witt theory and the free strict sheaf on a finite separable point has been announced by Morel and Sawant \cite{SawantTalk}. The seminar abstract does not determine the precise overlap. We give a direct argument for the pairing needed here. Theorem~\ref{thm:fulltorus} computes the full comparison. Corollary~\ref{cor:two-step} gives the group interpretation. The integral issue is that a skew pairing need not be alternating. Lemma~\ref{lem:torusadj} resolves this on the off-diagonal factor. Two successive residues then give the rational obstruction over $k(s,t)$.

For the torus $P$ of Theorem~B$'$, the full comparison for $\B P$ links Theorems~B$'$ and~D integrally. Its cokernel at $\mathbb Q$ is the same direct sum as in Theorem~B$'$ \emph{before} dividing by signs. Transfer to the discrepancy of the ninefold has no section, although it becomes an isomorphism after inverting two. Reduction modulo three recovers the discrepancy of the sixfold already as a sheaf (Theorem~\ref{thm:signbridge}). For every quadratic field extension in characteristic zero the epimorphism has no section even in sheaves of sets. For a quadratic number field $L$ it splits on rational points as a map of groups precisely when $L=\mathbb Q(\iu)$ (Corollary~\ref{cor:nosection}).

The distinction between sections and field values persists on the projective line. For the ninefold of Theorem~B$'$, sections of $\Delta_{Z_2}$ interpolate arbitrary values at finitely many rational points. Yet the sections vanishing at \emph{every} rational point contain a free direct summand of countably infinite rank. Residues in the variable miss these classes at every nonsplit point. A single Gauss valuation above any chosen odd inert prime detects a summand of this size (Theorem~\ref{thm:interpolation}).

\section{Invariant sheaves and the degree-one universal property}
\label{sec:preliminaries}

We use simplicial Nisnevich sheaves on $\Sm_k$, the smooth finite-type schemes over a perfect field $k$. Write $\hpi_i^{\Nis}(X)$ for the Nisnevich homotopy sheaf and $\hpi_i^{\A^1}(X)=\hpi_i^{\Nis}(L_{\A^1}X)$ for the unstable motivic homotopy sheaf, with $L_{\A^1}$ denoting motivic localisation. The notation $\B G$ denotes the Nisnevich classifying space. A \emph{local space} means an $\A^1$-local space. For an abelian group or sheaf $A$, we write $A[m]=\ker(m\colon A\to A)$ for its $m$-torsion. In the derived category, brackets denote shifts.

By a \emph{function field} over $k$ we mean any finitely generated field extension $F/k$, possibly of transcendence degree zero. Since $k$ is perfect, every such extension is separably generated and can be written as $F=k(U)$ for a smooth integral $k$-scheme $U$ of finite type. We evaluate sheaves on essentially smooth schemes, henselisations and function fields by passage to smooth models.

\subsection{Strong and strict invariance}

A group sheaf $G$ is \emph{strongly $\A^1$-invariant} if pullback to $U\times\A^1$ preserves $H^i_{\Nis}(U;G)$ for $i=0,1$, or equivalently if $\B G$ is local. For an abelian sheaf, \emph{strict $\A^1$-invariance} requires this in every degree. Write $\HI(k)$ for the category of strict sheaves. Taking the identity quotient shows that very strong invariance implies strong invariance. For abelian sheaves all three conditions agree over a perfect field by \cite[Proposition~2.8]{ABH} and \cite[Theorem~5.46]{Morel}. See also \cite[Theorems~1.6 and~1.7]{Bach}.

Strong groups are closed under finite limits and extensions \cite[Lemmas~3.1.14 and~3.1.16]{AFH}. The category $\HI(k)$ is abelian with exact inclusion into Nisnevich abelian sheaves \cite[Theorem~3.1.12]{AFH}. A Nisnevich homotopy fibre sequence with local fibre and simplicially connected local base has local total space, even for disconnected fibre \cite[Lemma~2.2.10]{AWW}, \cite[Lemma~3.1.4]{AFH}.

\begin{lemma}\label{lem:subsheaf-invariance}
An ordinary subsheaf of an $\A^1$-invariant sheaf of
sets is $\A^1$-invariant.
\end{lemma}

\begin{proof}
A section over $U\times\A^1$ equals the pullback of its restriction at zero in the ambient sheaf, hence also in the subsheaf. The zero section gives injectivity.
\end{proof}

Strong invariance need not pass to subgroups. In an ordinary exact sequence
\begin{equation}\label{eq:quotient-criterion}
 1\longrightarrow N\longrightarrow G\longrightarrow Q
 \longrightarrow1
\end{equation}
with $G$ strong, the quotient $Q$ is invariant if and only if $N$ is strong \cite[Lemma~2.7]{ABH}. Indeed, if $Q$ is invariant, the Nisnevich homotopy fibre $G/N$ of $\B N\to\B G$ is local, so $\B N$ is local by the fibre sequence criterion. The converse here only gives invariance on sections.

\subsection{Ordinary commutators and Hurewicz morphisms}

The ordinary quotient $G_{\mathrm{ab}}=G/[G,G]$ is initial among maps to Nisnevich abelian sheaves. Nisnevich covers of fields split, so evaluation at a field is exact and
\begin{equation}\label{eq:field-commutators}
 [G,G](F)=[G(F),G(F)].
\end{equation}

For pointed $\A^1$-connected $\mathcal X$, Morel's degree-one theorem gives natural bijections
\begin{equation}\label{eq:hurewicz-universal}
 \Hom_{\HI(k)}
   \bigl(\mathbf H_1^{\A^1}(\mathcal X),M\bigr)
 \xrightarrow{\ \sim\ }
 \Hom_{\mathrm{Grp}_{\Nis}}
   \bigl(\hpi_1^{\A^1}(\mathcal X),M\bigr)
\end{equation}
for all $M\in\HI(k)$
\cite[Theorem~6.35]{Morel}. The Hurewicz map induces these bijections.
Since its target is abelian, the Hurewicz map factors as
\[
 \hpi_1^{\A^1}(\mathcal X)
 \longrightarrow
 \bigl(\hpi_1^{\A^1}(\mathcal X)\bigr)_{\mathrm{ab}}
 \longrightarrow \mathbf H_1^{\A^1}(\mathcal X).
\]
Only the first arrow is formally an ordinary epimorphism. The second is universal for strict targets.

For a strong group $G$ the local connected space $\B G$ has fundamental group $G$. Conversely every motivic fundamental group is strong. Thus it suffices to study $h_G\colon G\to\mathbf H_1^{\A^1}(\B G)$. This is the \emph{internal abelianisation} in $\mathbf S_k$. Indeed, finite products are computed in group sheaves, so the interchange law identifies the abelian group objects with the strong abelian sheaves. These are precisely the strict sheaves, and \eqref{eq:hurewicz-universal} applies.

\subsection{Two fibre-sequence facts}

We will use both local objects and spaces that
become connected only after localisation.
The distinction matters for the central covers
constructed below.

\begin{lemma}\label{lem:torsor-fiber}
Let $G$ be strongly $\A^1$-invariant and let
$E\to Y$ be a Nisnevich $G$-torsor. Its
classifying map gives a motivic homotopy
fibre sequence
\[
 E\longrightarrow Y\longrightarrow \B G.
\]
If $E$ is $\A^1$-connected and
$\A^1$-simply connected, the connecting
morphism identifies $\hpi_1^{\A^1}(Y)$
with $G$.
\end{lemma}

\begin{proof}
The torsor is a homotopy pullback of the
universal $G$-torsor, so the displayed sequence
is a Nisnevich homotopy fibre sequence.
Morel's localisation criterion
\cite[Theorem~6.53 and the following paragraph]{Morel}
applies to the base $\B G$: it is simplicially
connected, and its ordinary fundamental group
is the strongly invariant sheaf $G$.
The sequence therefore remains a fibre
sequence after motivic localisation.
Since $\B G$ is local and is a $1$-type, the
assertion about fundamental groups follows
from the long exact sequence.
\end{proof}

\begin{lemma}\label{lem:coset-fiber}
If $I\hookrightarrow H$ is an ordinary
monomorphism of Nisnevich group sheaves,
the sheaf $H/I$ of left cosets $hI$ is the Nisnevich
homotopy fibre of $\B I\to \B H$.
If $H$ is strongly invariant and $H/I$ is
invariant, then $I$ is strongly invariant.
\end{lemma}

\begin{proof}
The fibre is the Nisnevich stackification of the action groupoid for right multiplication by $I$ on $H$. This action is free, so the projection to the discrete sheaf of orbits $H/I$ is a stalkwise equivalence.

Inversion induces an isomorphism of pointed sheaves $H/I\xrightarrow{\sim}I\backslash H$ given by $hI\mapsto Ih^{-1}$. It carries left translation by $a$ to right translation by $a^{-1}$. Thus either choice of side gives the same invariance condition, even when $I$ is not normal. We use $H/I$ for the left $H$-action in Section~\ref{sec:images}.

If $H/I$ is invariant, it is
$\A^1$-local. The base $\B H$ is local and
connected. The local-total-space criterion
\cite[Lemma~2.2.10]{AWW} makes $\B I$ local.
\end{proof}

\section{Ordinary images and Hurewicz epimorphy via homogeneous fibres}
\label{sec:homogeneous}

We recall Choudhury's argument in the form needed for ordinary images.

\subsection{Local transitivity and generic detection}

\begin{theorem}[Choudhury]\label{thm:homogeneous-components}
Let $M$ be an $\A^1$-invariant group sheaf, regarded as a
discrete motivic space, and let $\mathcal F$ be a pointed
$\A^1$-local space with an associative unital $M$-action.
Suppose that $M(R)$ acts transitively on
$\pi_0(\mathcal F(R))$ for every essentially smooth
henselian local $k$-algebra $R$. Then
$\hpi_0^{\Nis}(\mathcal F)$ is $\A^1$-invariant.
\end{theorem}

\begin{proof}
This is the homogeneous-space case of
\cite[Definitions~4.5--4.6 and Theorem~4.18]{Choudhury14}.
A group sheaf is an $H$-loop with inverse, as required
there. We recall the argument in this setting. Put
$C=\hpi_0^{\Nis}(\mathcal F)$.

A section of a pointed local space over an essentially smooth local scheme which is generically in the base component is in that component locally \cite[Corollary~4.17]{Choudhury14}, \cite[Proposition~2.9]{Bach}. We recall the finite-field argument below. For a henselisation $R$ descend a representative and its generic nullhomotopy to an integral pointed \'etale neighbourhood and its fraction field. This is possible since those fraction fields have filtered colimit $\operatorname{Frac}R$.

On $R$ actual components agree with $C(R)$. If two agree generically, translate the first to the base component by an element of $M(R)$. The assertion just recalled applies to the translate of the second. Thus $C(R)\to C(\operatorname{Frac}R)$ is injective. Testing on all henselian stalks gives injectivity of $C(U)\to C(k(U))$ for every smooth integral $U$.

For a function field $K/k$, locality and \cite[Theorem~3.1 and Corollary~3.2]{Choudhury14} give
\begin{equation}\label{eq:field-affine-line}
 C(K)\xrightarrow{\ \sim\ }C(\A^1_K).
\end{equation}
Indeed, choose actual representatives on a dense open of the line and on Nisnevich neighbourhoods of the missing points, with one point above each. Over the generic points of these neighbourhoods the two representatives agree up to homotopy since field covers split. Spread the homotopies, removing finitely many other points from the neighbourhoods. Homotopy descent on the distinguished square now gives a representative on the line. Finally compare a section on $U\times\A^1$ with its value at zero. They agree on the generic line by \eqref{eq:field-affine-line}, hence everywhere by generic injectivity applied componentwise.
\end{proof}

\subsection{The presentation input over finite fields}
\label{subsec:finite-fields}

\begin{lemma}\label{lem:finite-field-generic}
The assertion about the base component in Theorem~\ref{thm:homogeneous-components} holds over finite fields.
\end{lemma}
\begin{proof}
Spread the section and its generic nullhomotopy to a smooth affine neighbourhood and a dense principal open with complement $Z$. For a point in $Z$ we may work at a closed specialisation of it in $Z$, since any open containing the specialisation contains the original point. Use \cite[Theorem~1.1 and Remark~1.3]{HK} in the argument of \cite[Remark~4.16]{Choudhury14}. It gives an \'etale presentation $\Omega\to\A^1_V$ near that point, identifying $Z_\Omega$ with a closed subscheme finite over $V$ and equal to its own full inverse image. Two applications of Nisnevich excision give
\begin{equation}\label{eq:finite-field-excision}
 \Omega/(\Omega-Z_\Omega)\simeq\A^1_V/(\A^1_V-Z_\Omega)
 \simeq\mathbb P^1_V/(\mathbb P^1_V-Z_\Omega).
\end{equation}
Finiteness ensures that the support remains closed and misses infinity. In the last quotient the map from $\A^1_{V,+}$ is null. Contract the coordinate to zero and join zero to infinity by $s\mapsto[s:1-s]$. Thus the quotient map from $\Omega_+$ is null. The section with its chosen nullhomotopy factors through this quotient, proving the assertion as in \cite[Lemma~6.6 and Corollary~6.7]{Morel}.
\end{proof}

\subsection{The image theorem and the Hurewicz map}
\label{sec:images}

We first allow arbitrary strong targets.

\begin{theorem}\label{thm:ordinary-images}
Let $f\colon G\to H$ be a homomorphism in $\mathbf S_k$.
Its ordinary image $I=\im_{\Nis}(f)$ is strongly
$\A^1$-invariant, and the sheaf $H/I$ of left cosets
is $\A^1$-invariant.
\end{theorem}

\begin{proof}
The fibre $\mathcal F=\operatorname{fib}(\B G\to\B H)$ is local by closure under limits. It is the stackification of the action groupoid for the right $G$-action $h\xrightarrow{g}hf(g)$, which commutes with left translation by $H$. On a henselian local ring $R$ all Nisnevich torsors are trivial, so
\begin{equation}\label{eq:action-groupoid-stalk}
 \hpi_0^{\Nis}(\mathcal F)(R)=\pi_0(\mathcal F(R))=H(R)/f(G(R)).
\end{equation}
On this stalk $f(G(R))=I(R)$ since $G\to I$ is a Nisnevich epimorphism. The orbits are therefore the left cosets $hI(R)$, so sheafification gives $\hpi_0^{\Nis}(\mathcal F)\simeq H/I$. Left translation by $H(R)$ is transitive on these cosets whether or not $I$ is normal. Thus $H/I$ is invariant by Theorem~\ref{thm:homogeneous-components}, and $I$ is strong by Lemma~\ref{lem:coset-fiber}.
\end{proof}

As in Lemma~\ref{lem:coset-fiber}, inversion transports left translation on $H/I$ to the action $a\cdot(Ih)=Iha^{-1}$ on $I\backslash H$. The right $G(R)$-action on $H(R)$ has stabiliser $(\ker f)(R)$ at every point, so the fibre need not be discrete. For instance, the map $G\to 1$ gives $\mathcal F\simeq\B G$ and $H/I=*$.

\begin{corollary}\label{cor:strict-images}
If $G$ is strongly invariant, $M$ is strictly
invariant and abelian, and $f\colon G\to M$ is
a group homomorphism, then $\im_{\Nis}(f)$
is strictly $\A^1$-invariant.
\end{corollary}

\begin{proof}
The ordinary image is strong by
Theorem~\ref{thm:ordinary-images}. It is abelian,
so Morel's strong-to-strict theorem applies.
\end{proof}

\begin{theorem}\label{thm:hurewicz-epi}
For every pointed $\A^1$-connected motivic space
$\mathcal X$ over a perfect field,
$h_{\mathcal X}$ is an epimorphism of ordinary
Nisnevich sheaves.
\end{theorem}

\begin{proof}
Factor $h_{\mathcal X}=i q$ through its ordinary image $i\colon I\hookrightarrow M=\mathbf H_1^{\A^1}(\mathcal X)$. By Corollary~\ref{cor:strict-images}, $I$ is strict. Apply \eqref{eq:hurewicz-universal} with target $I$ to get $r\colon M\to I$ with $rh_{\mathcal X}=q$. Apply uniqueness with target $M$ to obtain $ir=\id_M$. Thus $i$ is an isomorphism.
\end{proof}

Theorems~\ref{thm:ordinary-images}
and~\ref{thm:hurewicz-epi} prove Main Theorem~A.
The last argument only requires ordinary images
in strict abelian targets to be strict.

\begin{corollary}\label{cor:cover}
For a pointed $\A^1$-connected space $\mathcal X$ the homotopy fibre of the Hurewicz classifying map $L_{\A^1}\mathcal X\to\B\mathbf H_1^{\A^1}(\mathcal X)$ is connected and local, with fundamental group $\ker h_{\mathcal X}$. Its higher homotopy sheaves agree with those of $L_{\A^1}\mathcal X$.
\end{corollary}
\begin{proof}
Local objects are closed under limits. The base is a $1$-type, and the map on fundamental groups is epic by Theorem~\ref{thm:hurewicz-epi}. Apply the homotopy sequence.
\end{proof}

\subsection{Regularity and ordinary quotients}

Recall that a category with finite limits is \emph{regular} if every map factors as a regular epimorphism followed by a monomorphism and regular epimorphisms are stable under pullback. A regular epimorphism is a coequaliser of some parallel pair \cite[\S2.1]{JMT}.

\begin{corollary}\label{cor:regular-category}
The category $\mathbf S_k$ is regular. Its regular epimorphisms are precisely the Nisnevich epimorphisms between its objects.
\end{corollary}

\begin{proof}
Finite limits are created in group sheaves by \cite[Lemma~3.1.16]{AFH}. By Theorem~\ref{thm:ordinary-images} the ordinary image factorisation $f=iq$ lies in $\mathbf S_k$. Fullness makes $q$ the coequaliser of the kernel pair there as well. Such epimorphisms are stable under pullback. Conversely, if $f$ coequalises a pair universally, $q$ coequalises it since $i$ is monic. Factoring $q$ through $f$ gives a right inverse to $i$ by epimorphy of $f$. Thus $i$ is invertible.
\end{proof}

There is a related consequence for strong
reflection. For an arbitrary group sheaf
$Q$, put
\[
 L_{\mathrm{str}}Q=\hpi_1^{\A^1}(\B Q).
\]
This is its reflection into $\mathbf S_k$
\cite[Definition~3.1.10 and the preceding paragraph]{AFH}.
Indeed, maps from $\B Q$ to the local
$1$-type $\B H$ identify homomorphisms
$Q\to H$ with homomorphisms
$L_{\mathrm{str}}Q\to H$ for every
strong $H$.

\begin{corollary}\label{cor:quotient-reflection}
If $G\twoheadrightarrow Q$ is an ordinary
epimorphism with $G$ strongly invariant,
the reflection unit $Q\to L_{\mathrm{str}}Q$
is an ordinary epimorphism.
\end{corollary}

\begin{proof}
The unit has the same image as the composite from $G$, hence a strong image by Theorem~\ref{thm:ordinary-images}. The reflection property makes its inclusion split epic, as in the proof of Theorem~\ref{thm:hurewicz-epi}.
\end{proof}

\begin{remark}\label{rem:regular-not-exact}
If $Q=G/N$, the corollary says that
$L_{\mathrm{str}}Q=G/N'$ for a strong
normal subgroup $N'\supseteq N$.
It does not give $N'=N$. Even when
$N$ is strong, \cite[Lemma~2.7]{ABH}
gives only invariance of the ordinary
quotient $G/N$. The stronger assertion and Barr-exactness are proved separately in Section~\ref{sec:quotient}.
\end{remark}

\begin{remark}\label{rem:word-map}
The commutator word $G\times G\to G$ need not be a homomorphism. For strong $G$ the subgroup $[G,G]$ is invariant by Lemma~\ref{lem:subsheaf-invariance}. By \eqref{eq:quotient-criterion} it is strong precisely when $G_{\rm ab}$ is invariant. Theorem~B exhibits the failure of both properties in this equivalence.
\end{remark}
\section{Strong quotients, torsors and central series}\label{sec:quotient}

Consider an exact sequence of Nisnevich sheaves of groups
\begin{equation}\label{eq:GNQ}
 1\longrightarrow N\longrightarrow G\longrightarrow Q\longrightarrow1
\end{equation}
with $N$ and $G$ strong. By \eqref{eq:quotient-criterion}, $Q$ is invariant. To prove strong invariance we shall extend a section of a torsor, prescribed at zero, from the generic affine line. The local issue is whether a change of frame on a punctured neighbourhood can be lifted through $G\to Q$.

We use schemes obtained as limits of smooth schemes with affine transition maps. For the noetherian limits used below, sections, torsors and isomorphisms of torsors are computed by passage to the limit. Indeed, take a finite trivialising Nisnevich cover and its transition functions. The cover descends by finite presentation, including a finite filtration by closed subschemes with sections on successive differences \cite[Proposition~1.6]{HoyNis}. The finitely many transition functions and their identities descend after increasing the index. The same argument applies to isomorphisms. In particular strong invariance may be used on these bases.

\subsection{Moving the support with one coordinate fixed}

\begin{lemma}\label{lem:move}
Let $R$ be the henselisation at a point of a smooth $k$-scheme. Suppose that $t$ cuts out a smooth divisor through the point. For any strong group $A$,
\[
 H^1_{\Nis}(\Spec R[1/t];A)=* .
\]
\end{lemma}
\begin{proof}
Write $F$ for the residue field and $d=\dim R$. Descend $t$ to a pointed \'etale neighbourhood where it still defines a smooth divisor. We reduce to an $F$-rational point of a smooth $d$-fold over $F$. Indeed, lift a separating transcendence basis of $F/k$ to functions and pass to the generic fibre of the resulting map to affine space. The local ring is unchanged. The differentials of the lifts are independent in $\Omega_{F/k}$, so the map is smooth at the point and $dt$ remains nonzero in the fibre since it is a nonzero conormal vector. The point is now closed with finite separable residue extension. Base change by that extension and take the diagonal point. This pointed \'etale neighbourhood leaves the henselisation unchanged. We continue to evaluate $A$ by smooth models over $k$.

For $d=1$ the open is the spectrum of a field. Otherwise spread the torsor to $X[1/t]$ for a smooth affine integral pointed neighbourhood $(X,x)$ over $F$. It has a section on a dense open. Let $C$ be the reduced closure in $X$ of the complement of this open in $X[1/t]$. We may suppose $x\in C$ and $D=(t=0)$ integral. No component of $C$ lies in $D$, so $C\cap D$ is proper in $D$.

Choose \'etale coordinates $(t,z_2,\ldots,z_d)$ centred at $x$. Put $u=z_d$ and choose an integer $b\geqslant2$. For $2\leqslant j<d$ put $y_j=z_j-u^{b^{d-j}}$. The map
\[
 p=(t,y_2,\ldots,y_{d-1})\colon X\longrightarrow\A_F^{d-1}
\]
is smooth of relative dimension one near $x$, with $(p,u)$ \'etale. For large $b$, $p|_C$ is quasi-finite at $x$. To see this, choose a function vanishing on $C$ with nonzero image in $\widehat{\mathcal O}_{D,x}=F\lBrack z_2,\ldots,z_d\rBrack$. The lexicographically first monomial of its image has uniquely least weight for weights $b^{d-2},\ldots,b,1$ once $b$ exceeds all its exponents. At the first differing exponent the increase outweighs the entire remaining weight of that fixed monomial. Thus the restriction to the formal fibre $t=y_2=\cdots=y_{d-1}=0$ is nonzero, and the fibre of $C$ has dimension zero at $x$. This works also over finite fields.

Let $T$ be the henselisation of the base at $p(x)$. Shrink $X_T$ around $x$ to an open $W$ where $u\colon W\to\A^1_T$ is separated \'etale and $C_W$ is finite over $T$ with special fibre supported at $x$. Indeed, restrict first to the quasi-finite locus on the support. By Zariski's main theorem it embeds as an open of a finite $T$-scheme. The local summand at $x$ lies entirely in this open by henselian decomposition. Its complement in the support is closed there, so we may remove it from the ambient scheme.

The special-fibre algebra of $C_W$ is a quotient of $F\lBrack u\rBrack$ of finite length, hence generated by $u$. Nakayama's lemma applied to finitely many powers of $u$ shows that $C_W\to\A^1_T$ is a closed immersion. Write $Z$ for the image. The section $C_W$ of $W\times_{\A^1_T} Z\to Z$ is open and closed. Remove its complement from $W$ to obtain an \'etale neighbourhood of $Z$ inducing an isomorphism over $Z$.

Now invert $t$. This is a base change on $T$ since $p$ retained $t$. On the resulting distinguished square glue the torsor on $W[1/t]$ to the trivial torsor off $Z$ using the chosen section. The section $u=1$ misses $Z$ already over $T$, since its inverse image is closed and misses the closed point. The glued torsor on $\A^1_{T[1/t]}$ is trivial at $1$, hence trivial by strong invariance of $A$. Pull back along $\Spec R[1/t]\to W[1/t]$, induced by the local map from the base to $R$ and the universal property of henselisation.
\end{proof}

Over infinite fields one can alternatively apply \cite[Theorem~E]{Fed} to the Nisnevich semisheaf $H^1_{\Nis}(-;A)$ on each smooth affine pointed neighbourhood, then pass to the henselisation. The limit condition follows as above and the local triviality condition is immediate since $A$ comes from $k$. Strong invariance gives the affine-line condition over fields and also the section condition with parameters. Indeed a finite support over a semilocal base with finitely many closed points admits a constant section of the ambient line missing it, since $k$ is infinite. Every section after taking a product has the same pullback on torsor classes. The proof above needs no cardinality assumption.

\subsection{A normalised change of frame}

For an invariant group $A$ put
\[
 A_{-1}(B)=\ker\big(A(\Gm\times B)\xrightarrow{1^*}A(B)\big).
\]
This sheaf is invariant. By a chart over a smooth scheme $B$ we mean a separated \'etale map $p\colon W\to\A^1_B$ inducing an isomorphism over zero. Write $W^\circ=p^{-1}(\Gm\times B)$. For $\alpha\in A_{-1}(B)$ we suppress $p^*$ on $W^\circ$. Consider the following map of sets, in the indicated order,
\begin{equation}\label{eq:chart}
 A_{-1}(B)\times A(W)\longrightarrow A(W^\circ),\qquad
 (\alpha,w)\longmapsto\alpha\, w|_{W^\circ}.
\end{equation}

\begin{lemma}\label{lem:measurement}
The map \eqref{eq:chart} is injective. If it is surjective for all charts, then for every left $A$-torsor $E$ on $W$ every section $s$ on $W^\circ$ has a unique expression
\begin{equation}\label{eq:resQ}
 s=\alpha e|_{W^\circ},\qquad \alpha\in A_{-1}(B),\quad e\in E(W).
\end{equation}
This expression commutes with base change of $B$ between smooth schemes. The surjectivity condition holds for any strong $A$ and also for $Q$ in \eqref{eq:GNQ}.
\end{lemma}
\begin{proof}
If $s=\alpha e=\beta e'$, then $\beta^{-1}\alpha$ agrees on $W^\circ$ with the regular element carrying $e$ to $e'$. By the distinguished square these two elements give a section on $\A^1_B$. It is $1$ at $1$, hence everywhere. This proves uniqueness and injectivity. Uniqueness also gives the base change assertion.

For a strong group $A$ and $g\in A(W^\circ)$ glue trivial left torsors with frames $e_U$ on $U=\Gm\times B$ and $e_W$ on $W$ by $e_U=g e_W$. Such gluing is ordinary descent. The self-intersection of the \'etale member is covered by the diagonal and the part over $U$, so the transition isomorphism determines the other descent maps. The resulting torsor on $\A^1_B$ is trivial at $1$, hence has a global frame $e_0$. Write $e_U=u e_0$ and $e_W=w e_0$. We obtain
\[
 g=\big(u\,u(1)^{-1}\big)\big(u(1)w^{-1}\big).
\]
This proves surjectivity for strong groups.

To pass to torsors, at a point of the zero fibre take the henselisation $S$ of $W$ and a frame $e_S$ on $S$. Write $s=a e_S$ on $S[1/t]$, where $t$ is the affine coordinate. We treat two cases together.
\begin{enumerate}
\item If \eqref{eq:chart} is surjective for $A$ on all charts, spread the frame to a pointed separated \'etale neighbourhood $W'\to W$.
\item For $A=Q$ we have yet to prove surjectivity. Lifting $a$ to $G$ amounts to trivialising an $N$-torsor on $S[1/t]$. Lemma~\ref{lem:move} gives such a lift. Spread the frame and the lift to $W'$ as above, with the lift defined off zero.
\end{enumerate}
In both cases we must recover a chart after refinement. Set $B'=W'\times_W B$. In $W'\times_B B'$ remove the part of the zero fibre $B'\times_B B'$ outside the diagonal. It is closed since the diagonal of $B'\to B$ is open. The remaining $\widetilde W$ is a chart over $B'$ mapping to $W$. Apply \eqref{eq:chart} there to the transition in the first case, and to its lift to $G$ in the second case, projecting back to $Q$. This gives \eqref{eq:resQ} on $\widetilde W$ in both cases.

The $B'$ cover $B$ in the Nisnevich topology. The fibre product of two such charts over $W$ is a chart over the product of their zero fibres over $B$. Indeed this fibre product is obtained inside the product over $\A^1_B$ by pulling back the open and closed diagonal of $W/\A^1_B$. The same argument applies to the self-product of each refinement. On every such overlap we compare both expressions for the pullback of $s$ in the same torsor. Uniqueness, which required only invariance on sections, makes the normalised factors agree there. They descend to $\alpha$ on $B$. The local frames agree on these same products by uniqueness and glue with $\alpha^{-1}s$ on $W^\circ$. This proves existence, including surjectivity for $Q$ by taking its trivial torsor.
\end{proof}

The proof also gives an exact sequence of ordinary group sheaves
\[
 1\longrightarrow N_{-1}\longrightarrow G_{-1}\longrightarrow Q_{-1}\longrightarrow1 .
\]
Indeed for $\alpha\in Q_{-1}(B)$ apply the second case to $W=\A^1_B$, $s=\alpha$ and the trivial torsor with identity frame. By uniqueness the normalised factors obtained from $G$ lift $\alpha$ locally. Left exactness is immediate.

\begin{corollary}\label{cor:hartogs}
Let $A$ be invariant and suppose \eqref{eq:chart} is surjective for all charts. On a smooth scheme, sections of an $A$-torsor extend uniquely across closed subsets of codimension at least two.
\end{corollary}
\begin{proof}
For a smooth divisor $D\subset Y$, work locally on $Y$ and choose an equation $t$ for $D$ and \'etale coordinates on $D$. Lift the coordinates to $Y$ and form $Y\times_{\A^{\dim D}}D$. Keep only the diagonal over $D$ and shrink about it. This gives a common \'etale neighbourhood of $D$ in $Y$ and of zero in $\A^1_D$, with affine parameter $t$. By descent, extension from $Y-D$ may be checked on this chart. It is unique by Lemma~\ref{lem:measurement}.

In particular restriction of sections to a dense open is injective. Indeed for a smooth closed complement of positive codimension, enclose it locally in a smooth divisor and use the preceding uniqueness. For a general closed complement first remove the closed remainder of its reduced smooth locus from the ambient scheme, then proceed by noetherian induction. Here we use perfection of $k$.

For existence across a smooth support of codimension at least two choose locally a smooth divisor $D$ containing it. The normalised factor on $D$ is trivial away from the support. Hence it is trivial by the injectivity just proved on $D\times\Gm$. Thus \eqref{eq:resQ} yields the extension. Injectivity gives agreement with the original section and glues the extensions. The same induction handles arbitrary support.
\end{proof}

\subsection{A criterion for strong invariance}

\begin{proposition}\label{prop:chartcriterion}
An invariant group $A$ is strong if and only if \eqref{eq:chart} is surjective for every chart and $H^1_{\Nis}(\A^1_F;A)=*$ for every finitely generated field extension $F/k$.
\end{proposition}
\begin{proof}
Necessity follows from Lemma~\ref{lem:measurement} and Nisnevich splitting over fields. Conversely, take an $A$-torsor $E$ on $\A^1_z\times U$ with $U$ smooth. Nisnevich locally on $U$ take $U$ integral and fix a frame of $E$ at $z=0$. Applying the hypothesis to $F=k(U)$ gives a section over $\A^1_F$. Translate it by a constant to give the prescribed frame. The result is unique by invariance of $A$. Spread the section and its prescribed value to $\A^1_z\times U_0$ for a dense open $U_0\subset U$.

After removing a subset of codimension at least two in $U$, the complement of $U_0$ is a disjoint union of smooth divisors. Near each such divisor $D$, take the common \'etale neighbourhood in the proof of Corollary~\ref{cor:hartogs} and multiply the entire chart by $\A^1_z$. The divisor parameter $t$ comes from $U$. The normalised factor belongs to $A_{-1}(\A^1_z\times D)$. Its restriction at $z=0$ is trivial by the fixed frame and base change in Lemma~\ref{lem:measurement}. By invariance of $A_{-1}$ the factor is trivial everywhere. Thus the section extends across $\A^1_z\times D$, and Corollary~\ref{cor:hartogs} handles the remaining subset. It still takes its prescribed value by injectivity on dense opens.

We have extended frames at zero locally on $U$. On overlaps their transition functions come from $U$ by invariance of $A$. Descent identifies $E$ with the pullback of its zero fibre. This proves strong invariance.
\end{proof}

The chart condition can fail already for Choudhury's reduced free abelian sheaf on $\Gm$ \cite[Lemmas~4.4 and~4.6]{Choudhury14}. On a connected smooth $U$ it is the free abelian group on the units, modulo $[1]=0$. Take $W=\A^1-\{1\}$ with parameter $t$. The generator $[t(t-1)]$ on $W^\circ$ cannot occur in the sum of the two images in \eqref{eq:chart}. Indeed on $\Gm$ the letters have the form $[ct^a]$ and on $W$ the form $[c(t-1)^b]$, with $c\in k^\times$ and $a,b\in\Z$.

\begin{theorem}\label{thm:very}
In \eqref{eq:GNQ} the quotient $Q$ is strong. Hence every strong group over a perfect field is very strongly $\A^1$-invariant.
\end{theorem}
\begin{proof}
By Lemma~\ref{lem:measurement} and Proposition~\ref{prop:chartcriterion} it remains to treat a $Q$-torsor on $\A^1_F$ for a function field $F/k$. It has a section off finitely many closed points. At each missing point take a trivialising integral Nisnevich neighbourhood, retaining only the chosen point above the missing set. On the punctured neighbourhoods the transition functions lift generically to $G$ since field covers split. These neighbourhoods are curves, so one can shrink away from finitely many other points to obtain lifts on the entire punctured neighbourhoods. Gluing on the resulting distinguished square gives a $G$-torsor inducing the given one. It is trivial by strong invariance of $G$. The missing points need not be separable over $F$. Apply \eqref{eq:quotient-criterion} to obtain the last assertion.
\end{proof}

\begin{corollary}\label{cor:exactcategory}
The category $\mathbf S_k$ is semi-abelian and in particular Barr-exact. For every $G\in\mathbf S_k$ there are natural identifications
\[
 \operatorname{Ab}_{\mathbf S_k}(G)\cong\mathbf H_1^{\A^1}(\B G),
 \qquad [G,G]_{\mathbf S_k}=\ker h_G .
\]
The internal commutator is the least strong normal subgroup containing the ordinary commutator. In particular
\[
 \Delta_{\B G}\cong [G,G]_{\mathbf S_k}/[G,G].
\]
\end{corollary}
\begin{proof}
Regularity follows from Corollary~\ref{cor:regular-category}. An internal equivalence relation $R\hookrightarrow G\times G$ is an equivalence relation in group sheaves, since finite limits and hence monomorphisms are preserved. Its identity class $N$ is strong by pullback along $g\mapsto(g,1)$, and normal by conjugation by the diagonal. Two sections $x,y$ are related precisely when $xy^{-1}$ belongs to $N$. Thus $R=G\times_{G/N}G$, and $G/N$ is strong by Theorem~\ref{thm:very}.

For semi-abelianity use \cite[\S\S2.3 and~2.5]{JMT}. The trivial group is a zero object, coproducts are given by $L_{\mathrm{str}}(G*H)$ \cite[Remark~7.11]{Morel}, and the split short five lemma holds stalkwise since kernels are computed in group sheaves.

Since finite products are computed in group sheaves, interchange identifies the internal abelian objects with the abelian strong groups, hence with strict sheaves. Conversely the abelian group law on a strict sheaf is an internal operation by fullness. Thus \eqref{eq:hurewicz-universal} identifies $h_G$ with internal abelianisation. Its kernel is strong and contains $[G,G]$. Conversely, for any strong normal subgroup $N$ containing $[G,G]$, the quotient $G/N$ is strong by Theorem~\ref{thm:very} and abelian, hence strict. Its projection factors through $h_G$, giving $\ker h_G\subseteq N$. This proves the commutator assertion since the two copies of $G$ commute in a quotient precisely when it is abelian.
\end{proof}

There is a consequence for wedges. Put $C=G\amalg_{\mathbf S_k}G$ with projections $p_1,p_2$ and fold $\nabla$. The fold sends $\ker(p_1,p_2)$ onto $[G,G]_{\mathbf S_k}$. Indeed the image is strong by Theorem~\ref{thm:ordinary-images}, normal since the fold is split epic, and contains $[G,G]$ by taking commutators across the two copies. It is killed by $h_G$ since $h_G\nabla=h_Gp_1+h_Gp_2$. Thus the difference $\nabla_{\rm ab}-(p_1)_{\rm ab}-(p_2)_{\rm ab}$ induces an epimorphism
\[
 \coker\big(G_{\rm ab}\oplus G_{\rm ab}\longrightarrow C_{\rm ab}\big)
 \twoheadrightarrow\Delta_{\B G}.
\]
Indeed the difference vanishes on both copies and its restriction to $\ker(p_1,p_2)$ already has the indicated image. For pointed $\A^1$-connected $X$ and $G=\hpi_1^{\A^1}(X)$ we have $C=\hpi_1^{\A^1}(X\vee X)$ by mapping into $\B H$ for strong $H$ \cite[Remark~7.11]{Morel}. Here $\Delta_{\B G}=\Delta_X$ by \eqref{eq:hurewicz-universal}. In Theorem~B even on $k$-sections the cokernel therefore surjects onto an $\mathbb F_2$-vector space of dimension $|\C|$. In particular the reflection unit $G*G\to C$ need not be a Nisnevich epimorphism.

There is now a short second proof of Theorem~\ref{thm:ordinary-images}. For $G\to H$ in $\mathbf S_k$ the kernel $N$ is strong by finite limits, hence the ordinary image $I=G/N$ is strong by Theorem~\ref{thm:very}. By Lemma~\ref{lem:coset-fiber}, the sheaf $H/I$ of left cosets is the homotopy fibre of $\B I\to\B H$ and hence is invariant. This recovers the implication used by Choudhury and Hogadi without using \cite[Lemma~2.9]{CH}.

\subsection{Gluing torsors along a smooth divisor}\label{sec:glue}
The normalised factor in Lemma~\ref{lem:measurement} retains more information if we keep the value of the regular factor on the divisor. The resulting operation is a homomorphism even for nonabelian groups. This gives a deletion theorem for arrangements of hyperplanes.

Fix a strong group $A$. Put $A^{\Gm}(B)=A(\Gm\times B)$ and write $\operatorname{Tors}_A(B)$ for the groupoid of Nisnevich $A$-torsors. The group $A^{\Gm}$ is strong. Indeed it is the fundamental group at the constant map of the local internal mapping space from $\Gm$ to $\B A$. Here products with $\Gm$ preserve the generating projections of motivic localisation, and \cite[Theorem~1.6]{Bach} applies also to disconnected local spaces.

\begin{lemma}\label{lem:spec}
Let $D=(t=0)$ be a smooth principal divisor in a smooth scheme $Y$, with complement $U$ and inclusions $i,j$ respectively. On the small Nisnevich site of $Y$ there is an epimorphism of sheaves of groups
\[
 \operatorname{sp}_t\colon j_*A|_U\longrightarrow i_*(A^{\Gm}|_D).
\]
On sections extending over the divisor it is restriction followed by constant inclusion. The inverse image of the constant subgroup $i_*A|_D$ is exactly $A|_Y$.
\end{lemma}
\begin{proof}
On a chart $W$ over $B$ with coordinate $t$ and retraction $p\colon W\to B$, write $g=\alpha(t,p)\,w$ by Lemma~\ref{lem:measurement}. Define
\[
 \operatorname{sp}_t(g)=\alpha(t)\,w|_B\ \in A(\Gm\times B).
\]
We first work with the indicated retraction. This formula is natural under base change and restriction to refinements preserving the retraction, by uniqueness. It is the identity on elements pulled back from $\Gm\times B$.

For a regular factor $w$ and $h\in A(\Gm\times B)$ we claim
\[
 \operatorname{sp}_t(w\,h(t,p))=w|_B\,h .
\]
Pull the chart back along $(t,s,b)\mapsto(st,b)$ to a chart over $\A^1_s\times B$. Use the pullback of $w$ on the new chart, but evaluate $h$ at $t$, not at $st$. The specialisation of their product is independent of $s$ by invariance on $\Gm\times B$. At $s=0$ the chart is the whole line and the regular factor is $w|_B$. Evaluation at $s=1$ proves the claim. Left multiplication by a normalised factor and right multiplication by a regular factor respect the formula directly. Factoring two arbitrary elements now proves multiplicativity.

We also need independence of the retraction. Suppose a chart over $B'$ maps to one over $B$, preserving $t$ but possibly changing the retraction. Write $f\colon W'\to B$ for the composite with the old retraction. On the same dilated chart over $\A^1_s\times B'$ evaluate $h(t,f)$ using the new coordinate $t$ and the pullback of $f$ from $W'$. At $s=0$ this is $h(t,f|_{B'})$. At $s=1$ it is the given pullback. Their specialisations agree by invariance. This proves compatibility for the pulled-back factor and hence also for general sections, since the regular factor restricts in the usual way.

The common neighbourhoods in Corollary~\ref{cor:hartogs} supply charts Nisnevich locally along $D$ using the fixed equation $t$. On overlaps refine again to such charts. The compatibility just proved descends the formula and proves naturality on the small site. Surjectivity is local by pullback from $\Gm\times B$. A section has constant specialisation precisely when $\alpha=1$, which is equivalent to regular extension. Uniqueness on dense opens glues these extensions.
\end{proof}

\begin{theorem}\label{thm:torsorglue}
Let $D\subset Y$ be a smooth effective Cartier divisor in a smooth scheme and put $U=Y-D$. Write $N=N_{D/Y}\simeq\mathcal O_Y(D)|_D$ for the normal line bundle of $D$ in $Y$. Let $\pi\colon N^\times\to D$ be the projection from the complement of its zero section. There is a natural equivalence
\[
 \operatorname{Tors}_A(Y)\ \simeq\
 \operatorname{Tors}_A(U)\mathop{\times}^{h}_{\operatorname{Tors}_A(N^\times)}
 \operatorname{Tors}_A(D).
\]
The two functors to the base are specialisation and pullback along $\pi$. For $D=(t=0)$ the equation identifies the base with $\operatorname{Tors}_{A^{\Gm}}(D)$ and pullback with extension of structure group by constant inclusion.
\end{theorem}
\begin{proof}
Write $i,j$ for the inclusions of $D,U$. We first glue the maps of Lemma~\ref{lem:spec} into
\[
 j_*A|_U\longrightarrow i_*\pi_*(A|_{N^\times}).
\]
On changing $t$ to $t'=et$ for a unit $e$, the fibre coordinate on the normal line bundle changes by $t'=e|_D\,t$. We claim that the new expression for a specialised section $h(t,b)$ is $h(t'/e|_D,b)$. Indeed one can use a common chart near the divisor, since both coordinates give \'etale maps there with the same retraction. Regular factors restrict as before. For a factor pulled back from $\Gm\times B$, dilate the new chart by $t'\mapsto st'$ as in Lemma~\ref{lem:spec}. Evaluate $h$ at $t'/e_s$, with $e_s$ the pullback of $e$ to that chart. At $s=1$ this gives the original section and at $s=0$ the claimed expression. Invariance makes the two specialisations equal. This is exactly the transition on $N^\times$.

Work on the small site of $Y$. The direct image of the classifying stack from $U$ is the classifying stack of $j_*A|_U$. In fact a torsor on the puncture is trivial on each punctured henselian neighbourhood by Lemma~\ref{lem:move}, and automorphisms of the trivial torsor give exactly the direct image group. For $D$ the analogous assertion holds because the corresponding closed subscheme of a henselian local scheme is henselian local or empty. Using the pointed trivial torsors, first take the base stack to be $\B(i_*\pi_*(A|_{N^\times}))$. The two homomorphisms into its group are specialisation and pullback. On $A|_Y$ their composites coincide.

Take the homotopy pullback over this base stack. On stalks it is connected because the specialisation homomorphism is surjective, and its automorphism group at the trivial object is $A$ by Lemma~\ref{lem:spec}. It is a $1$-type, so the comparison from $\B A$ is an equivalence. It remains to identify the base stack. For a henselian local scheme $S$ on $D$, every $A$-torsor on $\Gm\times S$ extends over $\A^1_S$. Indeed, apply the pullback just proved to the zero divisor of the trivial line. The specialised $A^{\Gm}$-torsor on $S$ is trivial, so it can be matched to the trivial $A$-torsor there. This argument passes to henselisations by the limit assertion at the start of this section. Strong invariance now trivialises the extension. Thus $\pi_*(\B A|_{N^\times})$ is locally connected, with automorphisms of the base point given by $\pi_*(A|_{N^\times})$. The base stack is therefore $i_*\pi_*(\B A|_{N^\times})$. Taking sections on $Y$ proves the formula.
\end{proof}

\begin{corollary}\label{cor:arrangement}
For the complement $V$ of any finite arrangement of affine hyperplanes in $\A^n_k$, every Nisnevich torsor under a strong group on $V$ is trivial. The same holds on the complement of a union of coordinate divisors in the spectrum of a henselisation as in Lemma~\ref{lem:move}, with the equations part of a smooth coordinate system.
\end{corollary}
\begin{proof}
In either setting the assertion holds with no divisor removed. Induct simultaneously for all strong groups on the number of deleted divisors. Just before the last deletion the remaining part of the last divisor is itself a complement of fewer hyperplanes or coordinate divisors, omitting empty intersections and repetitions. By induction every $A^{\Gm}$-torsor there is trivial. The specialisation of a given torsor on the complement can therefore be identified with that of the trivial torsor on the divisor. Theorem~\ref{thm:torsorglue} extends the torsor across this divisor. It is now trivial by induction. In the local case the chosen coordinates descend to a smooth neighbourhood. Spread the torsor, the trivialisation on the divisor and the isomorphism of specialisations to a common stage, using the limit argument at the beginning of this section.
\end{proof}

\begin{corollary}\label{cor:arrloop}
Let $V$ be as in the affine case of Corollary~\ref{cor:arrangement}. For every pointed connected local space $Z$ the internal mapping space $\mathbf R\underline{\Hom}(V,Z)$ is connected and local, and for $i>0$
\[
 \hpi_i^{\Nis}\bigl(\mathbf R\underline{\Hom}(V,Z)\bigr)
 \xrightarrow{\sim}\underline{\Hom}_{\rm Set}(V,\hpi_i^{\Nis}(Z))
\]
at the constant base point. In particular the fundamental group of $L_{\A^1}\Sigma_s V_+$ is projective for ordinary epimorphisms between strong groups.
\end{corollary}
\begin{proof}
Evaluate on $V_R$ for a smooth henselian local base $R$ obtained by henselisation as in Lemma~\ref{lem:move}. The proof of Corollary~\ref{cor:arrangement} works after this base change: start with affine space over $R$ by strong invariance, and pass to limits as before. For a strict sheaf $M$ all positive cohomology on $V_R$ vanishes by the same induction. For deletion of $D$ in $Y$, purity with the given linear equation identifies $H^{p+1}_D(Y;M)$ with $H^p(D;M_{-1})$. This follows from the Thom space of the trivial normal line and \cite[Theorem~6.13]{Morel}. For $p>0$ the latter group vanishes by induction, and the localisation sequence applies.

The first Postnikov stage on $V_R$ has only the trivial torsor. Each subsequent fibre over the base point is an Eilenberg--Mac Lane space with strict coefficients, whose space of sections has just the indicated homotopy group in its original degree. Induction gives connectivity and the asserted homotopy groups at every finite stage by the homotopy sequence. To pass to $Z$, one can first work on any smooth neighbourhood of the henselian point. Its product with $V$ has Nisnevich cohomological dimension bounded by its dimension. Thus, for fixed homotopy degree, sufficiently high Postnikov layers do not affect sections in that degree, uniformly on the \'etale neighbourhoods. Indeed obstructions and choices for a layer in degree $m$ are cohomology in degrees $m+1,m$ and, for homotopies of order $i$, in degrees at least $m-i$, with the pulled-back local coefficients. The dimension bound is unchanged under the pointed \'etale refinements \cite[Theorem~1.14]{Bach}. The Postnikov tower converges on each small site by \cite[Proposition~A.3\textup{(}3\textup{)}]{BHNorms}. Together with the uniform bound this justifies passage to the filtered limit. Locality follows from product compatibility.

Finally, pointed maps from $L_{\A^1}\Sigma_s V_+$ to $\B G$ correspond to $G(V)$ by adjunction, and hence to homomorphisms out of the stated fundamental group. Sections over $V$ lift through an epimorphism of strong groups, since their fibres are torsors under its strong kernel.
\end{proof}
\subsection{Solvability and the derived series}
The series below use the image theorem independently of the quotient theorem. An $\A^1$-solvable group sheaf admits a finite subnormal series of strong subsheaves with strict abelian factors \cite[Definition~2.10]{ABH}. For $G\in\mathbf S_k$ put
\[
 A(G)=\operatorname{Ab}_{\mathbf S_k}(G),\qquad
 G^{(0)}=G,\qquad G^{(j+1)}=\ker(G^{(j)}\to A(G^{(j)})).
\]
The kernels are strong by finite limits. By Main Theorem~A the successive ordinary quotients are $A(G^{(j)})$.

\begin{theorem}\label{thm:derived}
A strong group $G$ has an $\A^1$-solvable series of length at most $d$ if and only if $G^{(d)}=1$. This bound passes to strong subgroups.
\end{theorem}
\begin{proof}
Given a series $G=F_0\supseteq F_1\supseteq\cdots\supseteq F_d=1$, suppose $G^{(j)}\subseteq F_j$. Its map to $F_j/F_{j+1}$ factors through $A(G^{(j)})$, so $G^{(j+1)}\subseteq F_{j+1}$. Conversely use the derived series itself. The series is functorial, and its terms for a strong subgroup inject into the corresponding terms for $G$.
\end{proof}

\subsection{Relative commutators}
Let $N$ be a strong normal subgroup of a strong group $G$. Put
\[
 C_G(N)=\mathbf H_1^{\A^1}\big(\B(N/[N,G])\big)
\]
using the ordinary relative commutator. For any group sheaf $T$ and strict $M$, homomorphisms $T\to M$ correspond to pointed maps $\B T\to\B M$. Since $\B M$ is local and $\B T$ is $\A^1$-connected, Morel's theorem identifies $\mathbf H_1^{\A^1}(\B T)$ as the initial strict recipient of $T$. Thus $C_G(N)$ is the initial strict abelian recipient of $N$ with conjugation by $G$ acting trivially.

\begin{proposition}\label{prop:relative}
The map $N\to C_G(N)$ is an ordinary epimorphism. Its kernel $[N,G]_{\A^1}$ is strong and normal in $G$. If $G/N$ is strong then $G/[N,G]_{\A^1}$ is strong.
\end{proposition}
\begin{proof}
The ordinary image is strict by Corollary~\ref{cor:strict-images}. The map to that image kills $[N,G]$, so the universal property gives a right inverse to the inclusion. The kernel is strong by finite limits and normal by conjugation invariance. Finally use extension closure in
\[
 1\to C_G(N)\to G/[N,G]_{\A^1}\to G/N\to1 .
\]
\end{proof}
Theorem~\ref{thm:very} makes the condition on $G/N$ automatic. As in Corollary~\ref{cor:exactcategory}, $[N,G]_{\A^1}$ is the least strong normal subgroup of $G$ containing $[N,G]$. Indeed, for any such subgroup $D$ the image of $N$ in $G/D$ is strong by Theorem~\ref{thm:ordinary-images} and central, hence strict. Its quotient map from $N$ therefore factors through $C_G(N)$. In particular $[G,G]_{\A^1}=[G,G]_{\mathbf S_k}$.

By \cite[Lemma~4.7\textup{(}4\textup{)}]{ABH} we may identify $C_G(N)$ with $\mathscr S^\infty(N/[N,G])$.

Start with $\Gamma_1G=G$ and set $\Gamma_{j+1}G=[\Gamma_jG,G]_{\A^1}$, $P_jG=G/\Gamma_jG$. Induction from $P_1G=1$ gives strong terms and strong quotients, with strict central factors $\Gamma_jG/\Gamma_{j+1}G$ in $P_{j+1}G$. Functoriality follows from the universal property. This extends \cite[Construction~4.9 and Definition~4.10]{ABH}. Comparing with an arbitrary central series with strict factors by the induction of Theorem~\ref{thm:derived} shows that such a series has length at most $d$ for some choice if and only if $\Gamma_{d+1}G=1$.

\begin{theorem}[Stallings comparison]\label{thm:stallings}
If $f\colon G\to G'$ in $\mathbf S_k$ induces on classifying spaces an isomorphism on $\mathbf H_1^{\A^1}$ and an epimorphism on $\mathbf H_2^{\A^1}$, then $P_jG\to P_jG'$ is an isomorphism for all $j\geqslant1$.
\end{theorem}
\begin{proof}
Follow \cite[Proposition~4.14]{ABH}. The cases $j=1,2$ follow from $P_1G=1$ and $P_2G=A(G)$. For $j\geqslant2$, the natural five-term sequence of \cite[Lemma~4.7(1)--(3)]{ABH} for $\Gamma_jG,G,P_jG$ ends in the isomorphism $A(G)\to A(P_jG)$ since $\Gamma_jG$ is in the kernel of $G\to A(G)$. Thus
\[
 \mathbf H_2^{\A^1}(\B G)\to\mathbf H_2^{\A^1}(\B P_jG)
 \to \Gamma_jG/\Gamma_{j+1}G\to0
\]
is exact. In the comparison of these rows the first vertical map is epic and the second an isomorphism by induction. The cokernels agree. Compare the central extensions at stage $j+1$ to conclude.
\end{proof}
This conclusion concerns all finite stages. Recovery of $G$ from its tower would require further hypotheses.
\section{Central extensions and torus quotients}
\subsection{A multiplicative torsor on the split group}\label{sub:split-pairing}
From here on fields have characteristic zero. Fix a field $F$ and put $J=\mathrm{SL}_{r,F}$ for $r\geqslant3$, $K=\mathbf K_2^M$ on $\Sm_F$. By the split calculation of Morel and Sawant \cite[Theorem~1]{MS}, $J$ is $\A^1$-connected with $\hpi_1^{\A^1}(J)\cong K$. We need a multiplicative torsor realising such an isomorphism with an explicit torus commutator. We use $[x,y]=xyx^{-1}y^{-1}$. Let $s,t$ be the coordinates on the two factors of $\Gm^2$.

\begin{lemma}\label{lem:scalar}
A section of $K$ on $\Gm^2$ vanishing on $s=1$ and $t=1$ is a unique integral multiple of $\{s,t\}$. Every endomorphism of $K$ is multiplication by an integer.
\end{lemma}
\begin{proof}
These sections form $K_{-2}(F)=\mathbf K_0^M(F)=\Z$ by contraction. Indeed the localisation sequence at zero on the affine line splits by taking the symbol with its coordinate. With the convention of \eqref{eq:tame}, the residue of $\{s,t\}$ at $s=0$ is $t$, which has order $1$ at $t=0$. An endomorphism takes the universal symbol to such a section. Pulling back along pairs of units gives the same scalar on all symbols. Local generation by unit symbols follows from the Gersten theorem over an infinite field \cite[Definition~2.1 and Theorem~7.1]{Kerz}.
\end{proof}

The cocharacters $\Gm\to T$ of the diagonal torus are the maps $a\mapsto\operatorname{diag}(a^{z_1},\ldots,a^{z_r})$ for $z\in Y=\{z\in\Z^r : \sum z_j=0\}$. The Weyl-invariant quadratic form and its polarisation are
\[
 Q(z)=\tfrac12\sum z_j^2,\qquad B(z,z')=\sum z_jz'_j .
\]
The first is integral since $z_j^2\equiv z_j\bmod 2$. By \cite[Theorem~4.7]{BD} it gives a pointed multiplicative $K_2$-torsor on $J$ on the big smooth Zariski site and hence a central extension of Nisnevich sheaves
\begin{equation}\label{eq:split-cover}
 1\longrightarrow K\longrightarrow\widetilde J\longrightarrow J\longrightarrow1.
\end{equation}
Brylinski and Deligne use Quillen $K_2$. The local rings here have infinite residue fields, so products of units identify Milnor and Quillen $K_2$ by van der Kallen's theorem, recalled just before \cite[Theorem~7.5]{Kerz}. Together with the Gersten description this identifies the Nisnevich kernel. Sheafification is left exact and preserves local epimorphisms.

For cocharacters $\lambda,\mu$ and units $a,b$, local lifts satisfy
\begin{equation}\label{eq:bd}
 [\widetilde{\lambda(a)},\widetilde{\mu(b)}]=B(\lambda,\mu)\{a,b\}.
\end{equation}
Indeed restriction to $T$ has quadratic form $Q$ by \cite[Compatibility~4.9]{BD}. Now use \cite[Proposition~3.13 and Corollary~3.14]{BD}. The formula over fields holds on smooth schemes by unramifiedness, and the commutator is independent of the lifts by centrality.

\begin{proposition}\label{prop:primitive}
The boundary $\hpi_1^{\A^1}(J)\to K$ of \eqref{eq:split-cover} is an isomorphism. Hence $\widetilde J$ is $\A^1$-connected and $\A^1$-simply connected.
\end{proposition}
\begin{proof}
Fix an identification $\hpi_1^{\A^1}(J)\simeq K$. For strict $M$ we have natural identifications by \cite[Proposition~5.7]{MS}
\[
 \operatorname{CExt}(J,M)\cong H^2_{\Nis}(\B J;M)
 \cong H^1_{\Nis}(J;M)\cong\Hom(\hpi_1^{\A^1}(J),M).
\]
The last map is monodromy of the pointed torsor. Let $U$ be the central extension for our identification. By naturality \eqref{eq:split-cover} is the pushout of $U$ along an endomorphism of $K$, hence an integer $c$ by Lemma~\ref{lem:scalar}. For the first two simple coroots $e_1-e_2,e_2-e_3$, the commutator of lifts to $U$ of their values at $s,t$ vanishes on the two unit axes. It is thus $a\{s,t\}$ for some integer $a$. Its pushout is $ca\{s,t\}$, which equals $-\{s,t\}$ by \eqref{eq:bd}. Therefore $ca=-1$ and $c$ is a unit. Use the torsor sequence of Lemma~\ref{lem:torsor-fiber} to conclude. We henceforth choose the boundary itself as identification.
\end{proof}

\subsection{Restriction of scalars and torus quotients}\label{sub:weil}
Let $L/k$ be finite separable of degree $d$, $p\colon\Spec L\to\Spec k$. Put
\[
 H=\Res_{L/k}\mathrm{SL}_r,\quad P=\Res_{L/k}\Gm,\quad
 S=P\times\Gm,\quad\mathcal K=p_*\mathbf K_2^M .
\]
Suppose $\lambda,\mu\in Y$ satisfy
\begin{equation}\label{eq:lattice}
 \Z^2\xrightarrow{(\lambda,\mu)}\Z^r
 \text{ is injective with torsion-free cokernel}.
\end{equation}
Write
\[
 e=B(\lambda,\lambda),\quad c=B(\lambda,\mu),\quad e'=B(\mu,\mu),
 \qquad g=\gcd(e,c),\quad e_0=e/g .
\]
We allow $c$ to be arbitrary, including zero. Take
\[
 \iota\colon S\to H,\qquad (a,b)\mapsto
 \operatorname{diag}(a^{\lambda_j}b^{\mu_j})_{1\leqslant j\leqslant r}.
\]

\begin{proposition}\label{prop:quotient-geometry}
The morphism $\iota$ is a closed immersion. The quotient $X=H/S$ is smooth, rational and affine of dimension $(r^2-2)d-1$. The map $H\to X$ is a Zariski locally trivial $S$-torsor.
\end{proposition}
\begin{proof}
Over a splitting extension the map copies $b$ in every factor and uses the two cocharacters in each copy of $\mathrm{SL}_r$. Both operations are closed immersions of tori by saturation and the character criterion. Closed immersions descend. Smoothness and affineness follow from the reductive quotient theorem in characteristic zero, as recalled before \cite[Theorem~2.6]{AHWIII}. Subtract $d+1$ from $(r^2-1)d$ for the dimension. For a local $k$-algebra $R$,
\[
 H^1_{\rm fppf}(R;S)=\operatorname{Pic}(R\otimes_kL)\times\operatorname{Pic}(R)=0,
\]
since a finite algebra over a local ring is semilocal. Local sections spread by finite presentation.

Write the open cell of $\mathrm{SL}_r$ as $U^-U^+T$ with torus last. Right translation acts only on that last factor. Extend $\lambda,\mu$ to a basis of $Y$. The torus quotient is $(P/\Gm)\times P^{r-3}$. The first factor is the open norm-nonvanishing locus in $\mathbb P_k^{d-1}$, and $P$ is open in affine space. The unipotent factors give affine spaces, proving rationality.
\end{proof}

For a finite \'etale map, direct image preserves Nisnevich-local and motivically local objects and the corresponding equivalences on presheaves taking disjoint unions to products \cite[Proposition~2.11 and preceding discussion]{BHNorms}. Thus $L_{\A^1}p_*\simeq p_*L_{\A^1}$ here. A henselian local scheme becomes a finite disjoint union of henselian local schemes under this base change. Consequently homotopy sheaves commute with direct image, which is exact on abelian sheaves. Exactness and adjunction give $H^i_{\Nis}(U;p_*M)=H^i_{\Nis}(U_L;M)$. In particular $P,S,\mathcal K$ are strict.

Take \eqref{eq:split-cover} over $L$ and put $\widetilde H=p_*\widetilde J$. Henselian evaluation gives a central exact sequence
\[
 1\to\mathcal K\to\widetilde H\to H\to1 .
\]
Thus Proposition~\ref{prop:primitive} makes both groups connected after localisation, with fundamental groups $\mathcal K$ and $0$, respectively.

\begin{proposition}\label{prop:fundamental-extension}
Pointed at the identity coset, $X$ is $\A^1$-connected. Its fundamental group $\Pi$ identifies with $\widetilde H\times_H S$, giving a central exact sequence
\[
 1\to\mathcal K\to\Pi\xrightarrow{q}S\to1 .
\]
\end{proposition}
\begin{proof}
The torsor sequence $H\to X\to\B S$ gives connectedness. The pullback group $E$ is strong by extension closure. The composite $\widetilde H\to X$ is an $E$-torsor, since a section of $H\to X$ lifts Nisnevich locally and translation by the lift trivialises the composite. Apply Lemma~\ref{lem:torsor-fiber} to $\widetilde H\to X\to\B E$. The map to $S$ comes from the morphism of torsors.
\end{proof}

Put $D=[\Pi,\Pi]$ and let $D_{\rm mix}$ be the ordinary subsheaf generated by $\beta(a,b)=\{a,b\}$ for $(a,b)\in P\times\Gm$. Over $U$ we pull $b\in\Gm(U)$ back to $U_L$. Write $J_0$ for the image of the base sheaf $\mathbf K_2^M\to\mathcal K$. All images in the following formulas are ordinary sheaf images.

\begin{proposition}\label{prop:cartan}
The commutator of lifts is
\begin{equation}\label{eq:cartan}
 e\{a,a'\}+c\{a,b'\}+c\{b,a'\}+e'\{b,b'\}
\end{equation}
on the pair $(a,b),(a',b')$. Consequently
\[
 D=e\mathcal K+cD_{\rm mix}+e'J_0
   =e\mathcal K+gD_{\rm mix}+e'J_0 .
\]
\end{proposition}
\begin{proof}
Expand \eqref{eq:bd} on the two cocharacters over $L$. Anticommutativity puts both crossed terms in $cD_{\rm mix}$. Taking entries supported on the respective factors isolates each of the three types of terms. Unit symbols generate $\mathcal K$ locally as an abelian group, by applying Lemma~\ref{lem:scalar} on the finitely many henselian factors and extending units by $1$ in the other factors. This also gives the required generation on the base. The last equality follows from B\'ezout's identity since $D_{\rm mix}\subset\mathcal K$.
\end{proof}

\subsection{The discrepancy in dimensions six and nine}
The distinction in Corollary~\ref{cor:exactcategory} can already be seen in small dimensions. Here the torus is obtained by restriction of scalars, but the ambient group is split.

\begin{theorem}\label{thm:small}
Let $L/k$ be a quadratic field extension in characteristic zero. Write $m_a$ for multiplication by $a$ on $L$ in a fixed basis and $N$ for the norm. Embed $P=\Res_{L/k}\Gm$ in $J_1=\mathrm{SL}_3$ and $J_2=\mathrm{SL}_3\times\mathrm{SL}_2$ by $A$ and $(A,B)$, respectively, where
\[
 A(a)=\operatorname{diag}(m_a,N(a)^{-1}),\qquad
 B(a)=\operatorname{diag}(N(a),N(a)^{-1}).
\]
Pointed at the identity cosets, the quotients $Z_j=J_j/P$ are smooth rational affine $\A^1$-connected varieties of dimensions six and nine. For $F=k(s,t)$ the groups $\Delta_{Z_1}(F)$ and $\Delta_{Z_2}(F)$ have direct summands isomorphic to
\[
 \bigoplus_{c\in k}\Z/3\qquad\text{and}\qquad \bigoplus_{c\in k}\Z,
\]
respectively. In particular the ordinary and internal commutators can differ even rationally.
\end{theorem}
\begin{proof}
Over $L$ the two eigencharacters of $m_a$ form a basis, giving a closed immersion. Smoothness, affineness and Zariski local triviality follow as in Proposition~\ref{prop:quotient-geometry}. Via the trace pairing the first two entries of the first row in the $\mathrm{SL}_3$ factor represent $b\in L$. Right translation sends $b$ to $ba$. On the open where $b$ is a unit there is a unique representative with $b=1$. This slice is rational since on a dense open the determinant equation determines the last entry of that row. Both groups are $\A^1$-connected, since over local rings elementary matrices generate each factor and admit paths to the identity. Thus Lemma~\ref{lem:torsor-fiber} gives connectedness of $Z_j$ and an epimorphism $\Pi_j=\hpi_1^{\A^1}(Z_j)\to P$.

We give the short residue argument using the general formula proved independently in Theorem~\ref{thm:nineformula} below. Write $T$ for the image of transfer from $K_2^M(L(s,t))$ and $D$ for the subgroup generated by transfers of $\{a,b/\sigma b\}$, with $\sigma$ the quadratic involution. Take successive residues $w_c$ at $s=c$ and $t=0$, oriented by $w_c\{s-c,t\}=1$. On a transfer these are twice the analogous residues over $L$ by compatibility with norms. On $D$ they vanish since $b$ and $\sigma b$ have the same order and the leading coefficients have the same order in $t$. Thus $w_c/2$ on $T$ descends modulo $D+T[2]$, and its reduction modulo three descends modulo $D+3T$. These functions have finite support in $c$. The transfers of $\{s-c,t\}$ give simultaneous sections in the respective quotients, as claimed.
\end{proof}

We now return to the family $X=H/S$ of Section~\ref{sub:weil}. All dimension minima below refer to this family.

\section{Mixed symbols and the failure of ordinary abelianisation}
\subsection{Paths along the affine line}
For a sheaf of sets $T$ let $\mathscr S(T)$ be the sheafification of $U\mapsto T(U)/{\sim}$, where $\sim$ is the equivalence relation generated by $\gamma(0)\sim\gamma(1)$ for paths $\gamma\in T(U\times\A^1)$. Here $\gamma(0)$ and $\gamma(1)$ are the restrictions to $t=0$ and $t=1$. For abelian $T$ we can add paths, so $x\sim y$ exactly when $y-x\in\im(1^*-0^*)$.

\begin{theorem}\label{thm:paths}
Let $L/k$ be finite \'etale in characteristic zero and let $\mathcal K\twoheadrightarrow V$ be an ordinary quotient. Assume that over $L$ the symbol sheaf on the distinguished factor of $L\otimes_k L$ selected by multiplication maps to zero in $V_L$. Then every section of $V$ is Nisnevich locally joined to zero by a single section on the affine line. In particular $\mathscr S(V)=*$. This applies to $T_{\rm mix}=\mathcal K/D_{\rm mix}$ and all its ordinary quotients.
\end{theorem}
\begin{proof}
By local generation and lifting through an epimorphism it suffices to treat a symbol $\{a,b\}$ of units on $U_L$ locally over $U$. Call a unit suitable if on each geometric fibre its entries are pairwise distinct and different from $1$. Over the residue field of a chosen point require both $w$ and $b/w$ to be suitable. These are dense open conditions on a torus open in affine space, as seen over an algebraic closure. The residue field is infinite. Lift a point of the intersection to the finite locally free algebra and shrink the base to preserve the conditions. Since $\{a,b\}=\{a,w\}+\{a,b/w\}$, assume $b$ suitable.

Put $Y=\A^1_U$ and $g(t)=1+(b-1)t$ on $Y_L$. The function vanishes on the graph of $z=(1-b)^{-1}$. The map $z\colon U_L\to Y$ is a closed immersion. Indeed $1,z,\ldots,z^{d-1}$ form a basis in each geometric fibre by the Vandermonde determinant. Its image $Z$ is finite \'etale over $U$ and misses $0,1$. On $Y^\circ=Y-Z$ take the class $[\{a,g(t)\}]$ in $V$.

Over $Z$ the map $Y_L\to Y$ has a distinguished section given by that graph. Remove all other components of the inverse image of $Z$ and call the open $W$. This gives a distinguished square
\[
\begin{tikzcd}
 W^\circ=W\times_Y Y^\circ\ar[r]\ar[d]&W\ar[d]\\
 Y^\circ\ar[r]&Y .
\end{tikzcd}
\]
The map $W\to U_L$ splits off the diagonal $W_L=W\amalg W'$. On $W'$ the pullback of $g$ is a unit, since the only possible zeros over $W$ lie on the diagonal. Define a section of $\mathcal K(W)$ by zero on the diagonal and $\{a,g(t)\}$ on $W'$. Over $W^\circ$ the difference from the original symbol, up to sign, is
\[
 \{(a_{\rm diag},1),g_{\rm diag}(t)\}.
\]
Only the distinguished component contributes, so the difference vanishes in $V$. The sections glue to a path $\gamma$ in $V$ with $\gamma(0)=0$ and $\gamma(1)=[\{a,b\}]$. For the mixed quotient the hypothesis holds since the first entry may be supported on the distinguished factor and the second taken from the new base.
\end{proof}

\begin{corollary}\label{thm:mixed-density}
Every homomorphism from $\mathcal K$ to an invariant abelian sheaf killing the mixed pairing vanishes.
\end{corollary}
\begin{proof}
It factors through $T_{\rm mix}$. By invariance, $\gamma(0)$ and $\gamma(1)$ have the same image for every path $\gamma$.
\end{proof}

\begin{theorem}\label{thm:homogeneous-hurewicz}
For every pair in \eqref{eq:lattice} put $D^+=g\mathcal K+e'J_0$. Then
\[
 \ker h_X=D^+,\qquad
 \Delta_X=D^+/D,\qquad
 T_{\rm mix}/e_0\twoheadrightarrow\Delta_X,\quad [x]\longmapsto[gx].
\]
The kernel of this epimorphism is killed by $\gcd(g,e_0)$. In particular it is an isomorphism if $g$ and $e_0$ are coprime.
Moreover $\mathscr S(\Pi_{\rm ab})\simeq\Pi/D^+$ and $\mathscr S(\Delta_X)=*$.
If $g=1$ then $h_X$ identifies with $q\colon\Pi\to S$ and $\Delta_X=T_{\rm mix}/e$. For $[L:k]\geqslant2$ the condition $g=1$ is necessary for this identification of $h_X$ with $q$.
\end{theorem}
\begin{proof}
The sheaf $D^+$ is the image of a map between strict sheaves, so $D^+$ and $\mathcal K/D^+$ are strict. The group $\Pi/D^+$ is abelian by Proposition~\ref{prop:cartan} and is an extension of $S$ by $\mathcal K/D^+$. It is strict by extension closure. Every homomorphism from $\Pi$ to a strict sheaf kills $D$, hence $e'J_0$ and $gD_{\rm mix}$. Composing its restriction to $\mathcal K$ with multiplication by $g$ and applying Corollary~\ref{thm:mixed-density} shows that it kills $g\mathcal K$. This proves the kernel assertion by \eqref{eq:hurewicz-universal}.

The displayed epimorphism is well defined and onto since $g e_0=e$ and $e'J_0\subset D$. The inclusion $D^+\subset\mathcal K$ induces a map in the opposite direction since $D\subset e_0\mathcal K+D_{\rm mix}$. The composite on $T_{\rm mix}/e_0$ is multiplication by $g$, which proves the kernel bound. For two lifts $x,y$ of the same section of $\Pi/D^+$ to $\Pi_{\rm ab}$, Theorem~\ref{thm:paths} gives locally a path $\gamma$ in $\Delta_X$ with $\gamma(0)=0$ and $\gamma(1)=y-x$. Thus $x+\gamma$ joins $x$ to $y$. Conversely every path has constant image in $\Pi/D^+$. This proves the component assertions.

When $g=1$ use $J_0\subset D_{\rm mix}$. If $g>1$ and $[L:k]\geqslant2$, take a finite splitting field $F$ and evaluate at $F(x,y)$. Subtracting the first two coordinates modulo $g$ kills $D^+$ but detects the symbol $\{x,y\}$ in the first coordinate alone by two residues. Hence $\mathcal K/D^+\ne0$ and the Hurewicz kernel is strictly smaller than $\ker q$.
\end{proof}

If $\Delta_X\ne0$, some path $\gamma$ in $\Pi_{\rm ab}$ satisfies $\gamma(0)\ne\gamma(1)$. Thus $\Pi_{\rm ab}$ fails even degree-zero invariance. Equivalently $D$ is invariant but fails strong invariance by Remark~\ref{rem:word-map}.

\subsection{Small degrees}
Over fields, the generation assertion below in degrees two and three follows from the Bass--Tate argument \cite[Theorem~9]{Pos}. The fraction argument in \cite[Lemma~10]{Pos} is credited there to Alexander Vishik. We give the local version, since an ordinary quotient of sheaves need not be detected by its values on fields.
\begin{proposition}\label{prop:small}
If $[L:k]\leqslant3$ then $\mathcal K=D_{\rm mix}$. For a biquadratic extension $2\mathcal K\subset D_{\rm mix}$, hence $\Delta_X=T_{\rm mix}$ for every pair in \eqref{eq:lattice} with $g=1$.
\end{proposition}
\begin{proof}
Work over a henselian local ring $R$ with infinite residue field. Treat each connected factor $B$ of the finite \'etale algebra separately, extending the first entry by $1$ elsewhere. Its residue field is separable of the same degree. It suffices to treat a dense open of residue pairs. For any given $a,b$ choose units $w,z$ so that all four pairs with entries in $\{w,a/w\}\times\{z,b/z\}$ lie in that open after reduction. The four inverse images are dense opens under torus automorphisms followed by translations. Lift a point of their intersection and use bilinearity.

Choose $\theta$ lifting a primitive residue element. In degree two a general unit is a scalar unit times $\theta+c$ with $c\in R$. In degree three put $W=R+R\theta$. For $a$ with nonscalar residue, $W+aW$ surjects onto $B$ by Nakayama, since the residue plane cannot be stable under a generator of a cubic field. The kernel of $(u,v)\mapsto u-av$ on $W\oplus W$ is a rank-one direct summand. Lifting a nonzero residue solution writes $a=u/v$ with $u,v$ linear units. Generically both leading coefficients are units. Indeed the two residue lines are given by minors of this rank-three matrix, and any pair of distinct lines occurs by taking their ratio. A general pair of units thus gives, up to scalars, products and quotients of terms $\theta+c$ with pairwise distinct residue roots. For terms $\theta+c,\theta+c'$ apply the Steinberg relation to $-(\theta+c)/(c'-c)$ and expand. Their symbol is a sum of mixed symbols since $c'-c$ is a scalar unit. Degree one is immediate.

For the biquadratic case let $G=\operatorname{Gal}(L/k)$. Each $1+\sigma$ for $\sigma\ne1$ is transfer to a quadratic fixed field followed by restriction. Its image is mixed by the first assertion. So is the image of $\sum_{g\in G}g$ by transfer to $k$. These identities hold on local algebras by Quillen transfer, since scalar extension back is the sum of the conjugate functors. Use the local $K_2$ identification of Section~5. Subtract the full sum from $\sum_{\sigma\ne1}(1+\sigma)$ to get $2$. Finally $e$ is even.
\end{proof}
\subsection{The biquadratic example}
Take the extension and the two simple coroots of Theorem~B. Here $d=4$, $r=3$, $e=2$, so $X$ has dimension $27$. As field sections are exact the discrepancy is
\[
 \Delta_X(k)=K_2^M(L)/(2K_2^M(L)+D_{\rm mix}(k)).
\]
Use the residue convention, for a uniformiser $\pi$ and units $a,b$,
\begin{equation}\label{eq:tame}
 \partial\{\pi^r a,\pi^s b\}=(-1)^{rs}\bar b^r/\bar a^s.
\end{equation}

\begin{proposition}\label{prop:residue-witness}
The class of $\{u,v\}$ has order two. The dimension of $\Delta_X(k)$ over $\mathbb F_2$ is $|\C|$.
\end{proposition}
\begin{proof}
At $u=0$ every element of $k^\times$ has even valuation and leading coefficient in $\C(v^2)^\times$. So \eqref{eq:tame} induces
\[
 \Delta_X(k)\longrightarrow
 \C(v)^\times/(\C(v^2)^\times\C(v)^{\times2}).
\]
The image of $\{u,v\}$ is detected by the valuation at zero modulo two. For representatives $a$ of $\C^\times/\{\pm1\}$ take the differences of valuations at $a$ and $-a$ modulo two. These functionals give the identity matrix on the classes $\{u,v-a\}$, proving the lower bound. The set of pairs in $L^\times$ has cardinality $|\C|$, giving the upper bound. The commutator is nonzero, for instance by the residue of $\{u,y\}$ before reduction, so the nilpotence class is two.
\end{proof}

\begin{proposition}\label{thm:split-derived}
If $F/k$ splits $L$ then, for the recalculated group $\Pi_F=\hpi_1^{\A^1}(X_F)$,
\[
 [\Pi_F,\Pi_F]=\ker h_{X_F}=(\mathbf K_2^M)^d,\qquad
 (\Pi_F)_{\rm ab}=\mathbf H_1^{\A^1}(X_F)\simeq\Gm^{d+1}.
\]
\end{proposition}
\begin{proof}
The torsor quotient commutes with scalar extension. Repeat the calculation over $F$ using the product of $d$ split covers. Choose $a$ in one factor and $1$ in the others. The commutator with a common $b$ gives $-\{a,b\}$ in that factor and zero elsewhere. Unit symbols locally generate and the quotient is strict.
\end{proof}
This proves Theorem~B. By Theorem~\ref{thm:paths} and exactness of field sections, there is a path $\gamma$ in $\Pi_{\rm ab}$ over $k$ with $\gamma(0)=0$ and $\gamma(1)=[\{u,v\}]\ne0$. The two strict central factors certify the hypothesis of \cite[Remark~4.3]{ABH} by \cite[Proposition~2.11]{ABH}.

\subsection{Prescribed finite summands}
Keep $k=\C(x,y)$. The mixed coefficient must stay a unit while the first diagonal coefficient acquires prescribed divisibility.

\begin{lemma}\label{lem:cocharacters}
For every positive integer $m$ the diagonal torus of $\mathrm{SL}_5$ has cocharacters $\lambda,\mu$ satisfying \eqref{eq:lattice} with $2m\mid e$.
\end{lemma}
\begin{proof}
Take
\[
 \lambda=(s+1,s,z,t,-2s-1-z-t),\qquad\mu=(-1,1,0,0,0).
\]
Put $q=e/2=B(\lambda,\lambda)/2$. The mixed coefficient is $c=-1$. Since two maximal minors are $2s+1$ and $z$, it suffices to arrange $q\equiv0\bmod m$ and $\gcd(z,2s+1)=1$.

Let $j=v_2(m)$. If $j>0$, set $z=t=-1$. Then $q=3s^2-s+2$, whose simple root $s=0$ modulo $2$ lifts to a root modulo $2^j$. For each odd prime power $p^a\Vert m$, set $s=0$ and solve
\[
 z^2+zt+t^2+z+t+1\equiv0\pmod{p^a}.
\]
Modulo $3$ the pair $(1,1)$ is a nonsingular zero. For $p>3$ the invertible change $U=3z+3t+2$, $V=z-t$ gives $U^2+3V^2=-8$ over $\mathbb F_p$. The sets of values of $U^2$ and $-8-3V^2$ each have $(p+1)/2$ elements, so they meet. Every solution is nonsingular. Lift to $p^a$ and combine the triples by the Chinese remainder theorem. Since $\gcd(2s+1,m)=1$, changing $z$ by a multiple of $m$ makes $z\equiv1\bmod |2s+1|$.
\end{proof}

\begin{lemma}\label{rem:rank}
Let $m\geqslant2$ and write $\mathcal P$ for the set of such $m$ with $4\nmid m$ and every odd prime divisor congruent to $1\bmod3$. Under \eqref{eq:lattice} the smallest size $r$ for which $m\mid e_0$ is
\[
 r(m)=
 \begin{cases}
 3 & m\in\mathcal P,\\
 4 & 4\nmid m,\ m\notin\mathcal P,\\
 5 & 4\mid m .
 \end{cases}
\]
In each case one can attain the minimum with $g=1$. At size three one always has $\Delta_X\simeq T_{\rm mix}/e_0$.
\end{lemma}
\begin{proof}
For $r\leqslant4$ the primitive vector $\lambda$ has two or four odd entries by the sum-zero condition. With two, $e\equiv2\bmod4$. With four, $e\equiv4\bmod8$ and $c$ is even. Thus $4\nmid e_0$ in both cases.

At size three, saturation makes the pair a basis of the sum-zero lattice, so $ee'-c^2=3$. If $3\mid e$ then $3\mid c$ and $9\nmid e$, whence $3\nmid e_0$. Also $g\mid3$ by the determinant identity. Thus $\gcd(g,e_0)=1$ and Theorem~\ref{thm:homogeneous-hurewicz} applies. For any prime $p>3$ dividing $e$, $-3$ is a square modulo $p$, so $X^2+X+1$ has a root and $p\equiv1\bmod3$. Conversely, if $m\in\mathcal P$ choose $x\equiv0\bmod3$ with $x^2+x+1$ divisible by the odd part of $m$. This is possible by lifting simple roots at its prime factors and using the Chinese remainder theorem. Set
\[
 \lambda=(x,1,-x-1),\qquad \mu=(1,0,-1).
\]
These form a basis, $e=2(x^2+x+1)$ and $c=2x+1$. Since $2e=c^2+3$ and $3\nmid c$, we have $g=1$.

Size five is provided by Lemma~\ref{lem:cocharacters}.

For size four let $n$ be the odd part of $m$. Choose coprime odd integers $u,y$ with
$2u^2+y^2\equiv-1\bmod n$. Indeed, modulo each odd prime the two sets of values $2u^2$ and $-1-y^2$ intersect by their sizes. A solution is nonsingular, hence lifts to all prime powers. Combine solutions and parity by the Chinese remainder theorem. Fix $u$, and change $y$ by a multiple of $2n$ so that $y$ avoids every prime dividing $u$ outside $2n$. The congruence already ensures coprimality at the other primes. Take
\[
 \lambda=\tfrac12(u+1,u-1,y-u,-y-u),\qquad
 \mu=(-1,1,0,0).
\]
Then $2e=2u^2+y^2+1$. The pairing is $-1$ and the maximal minors include $u$ and $(y-u)/2$ up to sign. Thus the pair is saturated, and $m\mid e$ whenever $4\nmid m$.
\end{proof}

\begin{theorem}\label{thm:arbitrary}
Write $A=\bigoplus_{i=1}^s\Z/m_i$ with $m_i\geqslant2$ and $m=\operatorname{lcm}(m_i)$. Choose distinct $\alpha_i\in\C$ and put
\[
 L=\C(x,y)(u_1,\ldots,u_s,v),\qquad
 u_i^{m_i}=x-\alpha_i,\qquad v^m=y .
\]
With the preceding cocharacters $\bigoplus_{|\C|}A$ is a direct summand of $\Delta_X(k)$.
\end{theorem}
\begin{proof}
Put $L_0=\C(x)(u_1,\ldots,u_s)$. At $x=\alpha_i$ all other radicals split in the completed base field by Hensel's lemma, while the $i$th equation is Eisenstein. A chosen completion is $\C((u_i))$. Extend this valuation to $L_0(v)$ by the Gauss rule. Its uniformiser is $u_i$, residue field $\C(v)$, and elements of $k^\times$ have valuations in $m_i\Z$ and leading coefficients in $\C(v^m)^\times$ by expansion in $x-\alpha_i$.

Thus \eqref{eq:tame} induces $r_i\colon\Delta_X(k)\to R_i$ with
\[
 R_i=\C(v)^\times/(\C(v^m)^\times\,\C(v)^{\times m_i}).
\]
The section $\sigma_i([f])=[\{u_i,f\}]$ is well defined since $\C(v^m)^\times=\C(y)^\times\subset k^\times$ and $m_i\{u_i,f\}=\{x-\alpha_i,f\}$ is mixed up to sign. At other chosen places both entries are units. Hence $r_j\sigma_i=0$ for $j\ne i$ and $r_i\sigma_i=\id$.

For a primitive $m$th root $\zeta$ take representatives $I$ of $\C^\times/\langle\zeta\rangle$. The maps
\[
 R_i\longrightarrow\bigoplus_{a\in I}\Z/m_i,\qquad
 f\longmapsto\big(\operatorname{ord}_{v=a}f-\operatorname{ord}_{v=\zeta a}f\bmod m_i\big)_{a\in I}
\]
are defined since the valuations agree on $\C(v^m)^\times$. Their values have finite support and $v-a$ split the standard generators. Combine these splittings with $r_i,\sigma_i$.
\end{proof}
There is thus no uniform integer annihilating these discrepancies, although $\mathscr S$ kills each of them in one step.
\section{Mixed symbols over number fields and minimal dimensions}\label{sec:arith}
For a finite extension of number fields $L/k$ set
\[
 T(L/k)=K_2^M(L)/\langle\{a,b\} : a\in L^\times,\ b\in k^\times\rangle,
 \qquad C_n(L/k)=T(L/k)/n .
\]
The first group is $T_{\rm mix}(k)$. By Theorem~\ref{thm:homogeneous-hurewicz}, $\Delta_X(k)$ is a quotient of $C_{e_0}(L/k)$ for all saturated pairs, and equals $C_e(L/k)$ when $g=1$. Here a Nisnevich cover of a field admits a section. We will compute both groups, including the integral one. The answer depends on the embedding of the base multiplicative group at each ramified place.

For a finite place $w$ of $L$ over $v$ of $k$ write $K=L_w$, $F=k_v$ and define
\begin{equation}\label{eq:rho}
 \rho_w=\max\{d\geqslant1 : \mu_d\subset K,\ F^\times\subset K^{\times d}\},
 \qquad \delta_w(n)=\gcd(n,\rho_w).
\end{equation}
The set is closed under least common multiples, by B\'ezout's identity, and under divisors. Every $d$ in it divides the ramification index $r_w$ by the valuation of a base uniformiser. In particular the support of $\rho_w>1$ is finite.

\begin{theorem}\label{thm:localformula}
Localisation induces isomorphisms
\begin{align}
 C_n(L/k)&\xrightarrow{\sim}
 \bigoplus_{w\ {\rm finite}} K_2^M(L_w)/\delta_w(n) \quad(n\geqslant1),\label{eq:finite-loc}\\
 T(L/k)&\xrightarrow{\sim}
 \bigoplus_{w\ {\rm finite}} K_2^M(L_w)/\rho_w .\label{eq:int-loc}
\end{align}
Each local factor is canonically $\mu_{\delta_w(n)}(L_w)$ or $\mu_{\rho_w}(L_w)$, respectively. In particular, if $\mu_n\subset L$ and $h_w$ is the exponent of the image of $F^\times$ in $K^\times/K^{\times n}$, then $\delta_w(n)=n/h_w$.

For any finite extension $M/L$ the transfer $T(M/k)\to T(L/k)$ is surjective. In the coordinates of \eqref{eq:int-loc} it is
\[
 (\xi_u)_u\longmapsto
 \left(\prod_{u\mid w}\xi_u^{\,\rho_u(M/k)/\rho_w(L/k)}\right)_w .
\]
\end{theorem}

We first prove \eqref{eq:finite-loc}. Together with Sections~5--6 the finite calculation suffices for the dimension bounds on $\Delta_X(k)$. To verify the formula for $\delta_w(n)$ when $\mu_n\subset L$, observe that for $d\mid n$ a class $x$ in $K^\times/K^{\times n}$ is killed by $n/d$ precisely when it is represented by a $d$th power. Indeed the possible factor in $\mu_{n/d}$ is itself a $d$th power in $\mu_n$. The roots condition cannot be dropped from this shortcut. For $F=\mathbb Q_2$ and $K=F(\sqrt[3]{2})$ every element of $F^\times$ is a cube in $K$, by Hensel's lemma on units. Yet $\mu_3\not\subset K$ since $K/F$ is totally ramified. Thus $\delta_w(3)=1$ although $h_w=1$.

\subsection{Finite coefficients}
The maps in the theorem are well defined by bilinearity. The norm residue isomorphism \cite{MerkurjevSuslin} identifies $K_2^M(J)/n$ for a field $J$ of characteristic zero with $H^2(J;\mu_n^{\otimes2})$. For $\mu_n\subset J$ this is canonically $\operatorname{Br}(J)[n]\otimes_\Z\mu_n$. At a finite place the invariant identifies the first factor with $\tfrac1n\Z/\Z$ \cite[Theorem~1.5.34]{Poonen}. This proves the cyclicity assertion. We spell out the canonical identification when computing transfer below. Both localisation maps are surjective. Indeed write the desired elements as sums of local symbols. For a symbol at one place, approximate both entries there and the unit $1$ at each other place of the finite support of the target. Power subgroups are open. Weak approximation gives a global symbol with precisely the required images.

\begin{lemma}\label{lem:roots-case}
If $\mu_n\subset L$ then \eqref{eq:finite-loc} is an isomorphism. No roots of unity are required in $k$.
\end{lemma}
\begin{proof}
Take $n>1$ and choose a primitive root in $L$. By global reciprocity \cite[Theorem~1.5.36]{Poonen} the group $K_2^M(L)/n$ identifies with the finitely supported vectors of local invariants with sum zero. At finite places these lie in $\tfrac1n\Z/\Z$. Complex places contribute zero. A real place can occur only for $n=2$ and contributes $\tfrac12\Z/\Z$.

At a finite place the kernel of reduction to the factor in \eqref{eq:finite-loc} has order $h_w$ by surjectivity of reduction and the formula above. Include real places with $h_w=2$. Thus a vector mapping to zero has entries $c_w$ with $h_wc_w=0$. Choose an auxiliary finite place $w_*$ unramified over a place $v_*$ of $k$ outside the projection of its support. Decompose the vector into pairs $c_w,-c_w$ placed at $w,w_*$. For each pair choose $b\in k^\times$ of local order $h_w$ modulo $n$th powers in $L_w$, and with valuation one at $v_*$. This uses weak approximation, a negative sign in the real case and the fact that the finite abelian image defining $h_w$ contains an element of that order. We make a separate choice for each $w$.

The extension $L(\sqrt[n]{b})/L$ is cyclic of degree $n$ by the valuation at $w_*$. By Kummer theory \cite[VII, Theorem~A.3]{MilneCFT}, the local degrees at $w,w_*$ are $h_w,n$, respectively. Restriction multiplies invariants by the local degrees, so the class of the pair splits over this extension by reciprocity there. The relative Brauer group of a cyclic extension consists of cup products with its defining character \cite[(1.5.21)]{Poonen}. In our coordinates this gives a symbol $\{a,b\}$ up to sign, with $a\in L^\times$. This proves injectivity.
\end{proof}

\begin{proof}[Proof of \eqref{eq:finite-loc} in general]
By the Chinese remainder theorem it suffices to take $q=\ell^a$ with $\ell$ prime and $a\geqslant1$. Put
\[
 E=L(\mu_q),\qquad E_1=L(\mu_\ell),\qquad
 W_q=\{w\ {\rm finite} : q\strongmid\rho_w\}.
\]
In this proof the second entry of a mixed symbol always comes from $k$, including for $E$ and $E_1$. Use corestriction on $H^2(-;\mu_j^{\otimes2})$ to define transfer modulo $j\mid q$. By the projection formula and the norm on $H^1(-;\mu_j)$ it takes a mixed symbol to a mixed symbol. It commutes with reduction in $j$ by naturality of cup products, and with localisation by the restriction--corestriction formula, summing over places above the chosen one.

We claim that transfer gives a surjection
\begin{equation}\label{eq:descent}
 C_q(E/k)_{\operatorname{Gal}(E/L)}\longrightarrow C_q(L/k).
\end{equation}
It factors through coinvariants by Galois invariance. For surjectivity it suffices to reduce modulo $\ell$, since the cokernel is killed by $q$. Transfer from $E_1$ to $L$ is surjective modulo $\ell$ by restriction followed by transfer, as $[E_1:L]\strongmid\ell-1$. For $E/E_1$ apply Lemma~\ref{lem:roots-case} at $\ell$. Every place of $E_1$ contributing a nonzero factor has all its prolongations contributing, since the power condition persists. Transfer from any one prolongation is onto there. Indeed choose the same primitive $\ell$th root on both sides. Local corestriction on Brauer groups preserves the invariant, as follows from surjectivity of restriction on the full local Brauer group and the degree formula. This proves the claim.

By the roots case at $q$, the source before coinvariants is a sum of cyclic groups indexed by finite places $u$ of $E$. Each orbit contributes at most one cyclic group after taking coinvariants. If its order is still $q$, the original factor at $u$ must have order $q$ and its stabiliser must act trivially. On a factor of order $q$ the action is the cyclotomic character by the tensor description and invariance of the local Brauer invariant. Hence $\mu_q\subset L_w$, where $w$ lies below $u$. Then $E_u=L_w$, so $w\in W_q$. Consequently
\[
 \dim_{\mathbb F_\ell}\ell^{a-1} C_q(L/k)\leqslant |W_q|.
\]
The right side is precisely the dimension of the corresponding subgroup of the target of \eqref{eq:finite-loc}. Reduction modulo $\ell^{a-1}$ gives the assertion at $q/\ell$ on both sides. Starting with $C_1=0$, induction and surjectivity prove the isomorphism. The argument requires only the bound on the last layer of the coinvariants. See the example preceding Corollary~\ref{cor:basejump}.
\end{proof}

\subsection{Integral coefficients}
The finite calculations do not rule out a divisible subgroup. The following bound uses primes in ray classes.

\begin{lemma}\label{lem:bound}
The group $T(L/k)$ has bounded exponent.
\end{lemma}
\begin{proof}
Choose a finite set $S$ of finite places of $k$ containing all ramified places of $L/k$ and places whose ideal classes generate the class group of $k$. Put
\[
 R=\bigoplus_{w\nmid S}\kappa(w)^\times,
 \qquad \partial\colon K_2^M(L)\longrightarrow R
\]
for the tame symbols away from $S$. The kernel is finite. Indeed the kernel with all finite places included is the image of $K_2(\mathcal O_L)$ by the localisation sequence and Matsumoto's theorem. This image is finitely generated and torsion by Quillen's and Borel's theorems \cite[III.6.5, IV.6.9 and IV.1.18]{Weibel}. Omitting finitely many finite residue groups preserves finiteness of the kernel. It suffices to bound the exponent of $R/\partial D_{\rm mix}(k)$, since the induced map from $T(L/k)$ has finite kernel.

Fix a rational prime $\ell$. Write $N=[L:\mathbb Q]$, take $c=2$ if $\ell$ is odd and $c=3$ otherwise, and let $B=1+\operatorname{ord}_\ell(c^N-1)$. We show that the $\ell$-primary subgroup of this residue quotient is killed by $\ell^{B-1}$. These bounds are $1$ for almost all $\ell$.

Take $w\mid v$ outside $S$ of residue characteristic different from $\ell$ and $\xi\in\kappa(w)^\times$. There is $b\in k^\times$ with divisor $v$ away from $S$ by the choice of the class group generators. Choose a totally positive $a\in\mathcal O_L$ generating a prime ideal $\mathfrak u$ away from $S,v,\ell$, with
\[
 a\equiv\xi\bmod w,\qquad
 a\equiv1\bmod w'\quad(w'\ne w,\ w'\mid v),\qquad
 a\equiv c\bmod\ell^B\mathcal O_L .
\]
Indeed choose a totally positive representative of these congruences by adding a sufficiently large positive rational integer divisible by the modulus. In the narrow ray class of its principal ideal choose a prime avoiding the specified finite set, by the existence theorem and Chebotarev \cite[Chapter~V, Theorem~3.6]{MilneCFT}, \cite[Theorem~8.31]{Milne}. The quotient of the two ideals has a totally positive generator congruent to $1$ at the modulus.

The tame vector of $\{a,b\}$ away from $S$ is supported at $w,\mathfrak u$, with entry $\xi^{\pm1}$ at $w$ since $v$ is unramified. Thus the image of the $w$-entry alone is killed by $\mathrm N\mathfrak u-1$. Total positivity gives
\[
 \mathrm N\mathfrak u=\mathrm N_{L/\mathbb Q}(a)\equiv c^N\bmod\ell^B .
\]
The $\ell$-part of this annihilator is exactly $\ell^{B-1}$. The omitted residue groups in characteristic $\ell$ have order prime to $\ell$. Since $R$ is torsion, this gives the asserted bound on the entire primary subgroup and proves the lemma.
\end{proof}

\begin{proof}[Proof of \eqref{eq:int-loc} and the transfer formula]
Take $n$ divisible by the exponent in Lemma~\ref{lem:bound} and all $\rho_w$. Then \eqref{eq:finite-loc} is exactly \eqref{eq:int-loc}.

For a local factor of order $r$ identify
\[
 \operatorname{Br}(K)[r]\otimes\mu_r(K)\simeq\mu_r(K),
 \qquad \gamma\otimes\zeta\longmapsto\zeta^j
 \quad\text{if }\operatorname{inv}_K(\gamma)=j/r .
\]
At a place $u$ of $M$ above $w$ put $s=\rho_u(M/k)$ and $r=\rho_w(L/k)$. Both power conditions persist, so $r\mid s$. Use a common multiple of the two global exponents and all local orders to define transfer by the finite coefficient maps above. A further multiple gives the same map by compatibility with reduction. Locally we first reduce from $s$ to $r$ and then take corestriction at $r$. Reduction sends $\xi$ to $\xi^{s/r}$. Indeed it multiplies the Brauer invariant by $s/r$ and raises the root of unity to that power, so the numerator $j$ in denominator $r$ is unchanged. Corestriction at $r$ preserves the invariant and the root is already defined over $L_w$. This gives the stated product. Each power map is onto, proving surjectivity.
\end{proof}

\begin{corollary}\label{cor:cyclic}
If $L/k$ is cyclic then $T(L/k)=0$.
\end{corollary}
\begin{proof}
Suppose a prime $\ell$ divides $\rho_w$. The cyclic extension $K/F$ contains an $\ell$th root of a uniformiser. The field it generates is normal of degree $\ell$, so contains $\mu_\ell$. Hence $\mu_\ell\subset F$ by coprimality. But $F^\times/F^{\times\ell}$ has dimension at least two, by the valuation and a unit which is not an $\ell$th power (use a primitive root of maximal $\ell$-power order in $F$). Kummer theory gives a noncyclic subextension, a contradiction.
\end{proof}

\begin{corollary}\label{cor:Q}
For distinct primes $p_j\equiv3\bmod4$ and $L=\mathbb Q(\iu,\sqrt{p_1\cdots p_s})$ with $s\geqslant1$, the two standard simple coroots of $\mathrm{SL}_3$ give
\[
 T(L/\mathbb Q)=\Delta_X(\mathbb Q)\simeq(\Z/2)^s,\qquad\dim X=27.
\]
\end{corollary}
\begin{proof}
At $p_j$ every element of $\Z_{p_j}^\times$ is a square in the unramified quadratic extension. The ramified quadratic step then makes $p_j$ a square. There is one place, with $\rho_w=2$. At $2$ a field containing all square roots of $\mathbb Q_2^\times$ has degree at least eight by Kummer theory, using the independent classes of $-1,2,5$. Since $r_w\mid4$, we have $\rho_w=1$. Elsewhere the extension is unramified. Apply Theorem~\ref{thm:localformula} and Proposition~\ref{prop:small}.
\end{proof}

For $s=1$, $p_1=3$, the symbol $\{\sqrt3,1+\iu\}$ generates the group. Nonvanishing uses only the tame symbol at $3$ modulo squares. Every element of $\mathbb Q_3^\times$ is a square in that completion and $(1+\iu)^4=-1$ in $\mathbb F_9$.

The qualification on the coefficients matters even for the group of sections. Take $L=\mathbb Q(\zeta_3,\sqrt[3]2)$ and $\lambda=(1,1,-2)$, $\mu=(1,0,-1)$. These form a basis and $(e,c,e_0)=(6,3,2)$. At $2$ the unramified quadratic step supplies $\mu_3$. Every element of $\Z_2^\times$ is already a cube in $\mathbb Q_2$, so adjoining $\sqrt[3]2$ next gives $\rho_w=3$. At $3$ the radical extension is totally ramified since $(T-1)^3-2$ is Eisenstein. Its compositum with the ramified quadratic extension is totally ramified of degree six. Any element of $\Z_3^\times$ with nonsquare residue remains a nonsquare. A contribution at three would require degree at least nine by Lemma~\ref{lem:degree-bound} below. No other prime ramifies. Hence $T(L/\mathbb Q)/e\simeq\Z/3$, yet $\Delta_X(\mathbb Q)=0$ since it is a quotient of $T(L/\mathbb Q)/e_0$.

Even the epimorphism from $T(L/\mathbb Q)/e_0$ can have a nonzero kernel. Keep $L=\mathbb Q(\iu,\sqrt3)$ as in Corollary~\ref{cor:Q} and take
\[
 \lambda=(3,-2,-1,1,-1),\qquad\mu=(1,-2,0,1,0).
\]
A maximal minor is a unit and $(e,c,e',g,e_0)=(16,8,6,8,2)$. The source is $\Z/2$ but the discrepancy at $\mathbb Q$ vanishes. Indeed at the unique contributing place above $3$ the residue field is $\mathbb F_9$. Its group of units has order $8$, so $m_w=b=3$ and $u_w=0$ in Proposition~\ref{prop:mult} below. This kills the entire source.

\subsection{The least extension degree}
For $n\geqslant1$ put $S_n(X)=1+X+\cdots+X^{n-1}$. For a prime power $q=\ell^a>1$ set
\begin{equation}\label{eq:ck}
 \Gamma_k(q)=\im\big(\chi_q\colon\operatorname{Gal}(\bar k/k)\to(\Z/q)^\times\big),
 \qquad
 c_k(q)=\min\{n\geqslant1 : S_n(x)=0\bmod q\text{ for some }x\in\Gamma_k(q)\}.
\end{equation}
The cyclotomic character $\chi_q$, defined by $\sigma(\zeta)=\zeta^{\chi_q(\sigma)}$ for a primitive $q$th root of unity $\zeta$, identifies $\operatorname{Gal}(k(\zeta)/k)$ with $\Gamma_k(q)$. By Chebotarev \cite[Theorem~8.31]{Milne}, $c_k(q)$ is the least positive $n$ with $q\mid S_n(|\kappa(v)|)$ for infinitely many $v\nmid q$. Taking $x=1$ gives the upper bound in $2\leqslant c_k(q)\leqslant q$. Over $\mathbb Q$ one may take $x=-1$, so $c_{\mathbb Q}(q)=2$. If $\mu_q\subset k$ then $c_k(q)=q$.

There is a closed formula for this minimum. For odd $\ell$ put $h=[k(\mu_\ell):k]$. If $h=1$ then $c_k(q)=q$. Otherwise $c_k(q)$ is the least prime divisor of $h$. Indeed for $x\equiv1\bmod\ell$ the binomial theorem gives $\operatorname{ord}_\ell S_n(x)=\operatorname{ord}_\ell n$. For $x\not\equiv1\bmod\ell$ we need $x^n=1\bmod q$. The image modulo $\ell$ has order $h$, and the kernel of reduction is an $\ell$-group, proving the formula by Cauchy's theorem.

For $q=2^a$ put $t=\max\{j\leqslant a : -1\in\Gamma_k(2^j),\ j\geqslant1\}$. Then
\[
 c_k(2^a)=2^{a+1-t}.
\]
Indeed $n$ must be even. For a positive odd representative $x$,
$\operatorname{ord}_2 S_n(x)=\operatorname{ord}_2(x+1)+\operatorname{ord}_2 n-1$,
by factoring out the successive powers of two in $n$ and using $x^2\equiv1\bmod8$. The largest truncated valuation of $x+1$ is precisely $t$.

\begin{lemma}\label{lem:degree-bound}
If $q\mid\rho_w$ then $[L_w:k_v]\geqslant q\,c_k(q)$.
\end{lemma}
\begin{proof}
Use $K,F$ as in \eqref{eq:rho}. If the residue characteristic is different from $\ell$, put $P=|\kappa(v)|$ and let $n$ be the residue degree. Then $q\mid r_w$ and $q\mid P^n-1$ since $\mu_q\subset K$. A generator of $\kappa(v)^\times$ is a $q$th power in $\kappa(w)^\times$, which is equivalent to
\[
 q\mid (P^n-1)/(P-1)=S_n(P).
\]
Indeed the subgroup of order $P-1$ must be contained in the subgroup of order $(P^n-1)/q$. The arithmetic Frobenius gives $P\bmod q\in\Gamma_k(q)$.

In residue characteristic $\ell$ put $A=F^\times/F^{\times q}$. A uniformiser $\pi$ gives $F^\times=\pi^\Z\times U$ with $U=\mathcal O_F^\times$. Normalise the absolute value by $|\pi|_F=|\kappa(v)|^{-1}$. By \cite[VII, Proposition~6.8]{MilneCFT},
\[
 |A|=q[U:U^q]=q\,\frac{|\mu_q(F)|}{|q|_F}
     =q^{1+[F:\mathbb Q_\ell]}|\mu_q(F)|\geqslant q^2.
\]
Put $J=F(\mu_q)\subset K$ and let $B$ be the image of $A$ in $J^\times/J^{\times q}$. The kernel of $A\to B$ has order at most $[J:F]$. To prove this, decompose the abelian extension into cyclic steps $M'/M$ with generator $\sigma$. On the kernel for each step, $a=b^q\mapsto\sigma b/b$ gives an injection into $\mu_q(M')/(\sigma-1)\mu_q(M')$. Indeed a trivial class allows $b$ to be multiplied by a root of unity to lie in $M$. The kernel is therefore cyclic and is killed by $[M':M]$ by taking norms. Multiply the bounds along the tower.

Since $\mu_q\subset J$ and $F^\times\subset K^{\times q}$, Kummer theory over $J$ \cite[VII, Theorem~A.3]{MilneCFT} gives
\[
 [K:F]\geqslant [J:F]\,[J(\sqrt[q]{F^\times}):J]=[J:F]\,|B|
 \geqslant |A|\geqslant q^2\geqslant q\,c_k(q).\qedhere
\]
\end{proof}

\begin{remark}\label{rem:tametest}
The two numerical divisibilities in the first paragraph need not suffice for the given local field. Let $U/\mathbb Q_3$ be unramified quadratic, take $\iu^2=-1$ and $u=1+\iu\in U$. Both
\[
 U(\sqrt[4]{3}),\qquad U(\sqrt[4]{3u})
\]
have ramification index four and residue degree two over $\mathbb Q_3$. The field $U$ contains $\mu_4$ and every element of $\Z_3^\times$ is a fourth power in $U$. In the second field $3$ is not even a square since the residue of $u$ has order eight. Thus \eqref{eq:rho} gives $4$ and $1$ respectively.
\end{remark}

\begin{lemma}\label{lem:polynomial}
Prescribe separable algebras of fixed dimension $d\geqslant2$ at finitely many finite places of a number field $k$. There is a degree-$d$ field extension $L/k$ with these completions. At all other finite places each field factor is unramified or ramified quadratic. We may also require the normal closure to have group $\mathfrak S_d$.
\end{lemma}
\begin{proof}
Add an auxiliary place with an unramified field extension of degree $d$. For $d\geqslant3$ add two further places prescribing unramified products with degree partitions $(d-1,1)$ and $(2,1,\ldots,1)$. Prescribe split algebras at all remaining places of residue characteristic at most $d$. Write $S_0$ for this finite set. At its places take monic integral defining polynomials, translating integral primitive elements to make minimal polynomials distinct even for repeated factors. Sufficiently close coefficients give the same algebras. Indeed the simple roots lift nearby in a splitting field by Hensel's lemma. Disjoint Galois-equivariant root neighbourhoods identify the two permutation sets of roots. Compare \cite[Propositions~7.60--7.61]{Milne}.

Choose the nonconstant coefficients of a monic $g\in\mathcal O_k[T]$ with constant term zero in the required neighbourhoods. Require $g'$ to have simple roots with pairwise distinct critical values of $g$. This is a nonempty open condition by $T^d-T$. The simultaneous coefficient congruence classes are Zariski dense, being a product of infinite sets. Only finitely many primes outside $S_0$ fail either property on reduction, by the discriminants of $g'$ and of the polynomial of critical values. At each such prime choose a constant $a$ avoiding all negatives of critical values lying in the residue field. There are at most $d-1$ forbidden values and the field has more than $d$ elements. Choose $a$ globally by the Chinese remainder theorem, also approximating the constant terms at $S_0$.

The polynomial $g+a$ is irreducible by the first auxiliary place. Outside $S_0$ its reduction has only simple roots or a single double root and otherwise simple roots over an algebraic closure. The unique double root is rational over the residue field. Hensel factorisation separates the quadratic block from the square-free part, which yields unramified extensions. Finally, for $d\geqslant3$ the extra Frobenius elements give a $(d-1)$-cycle and a transposition. The former makes the transitive group doubly transitive, so it contains every transposition.
\end{proof}

\begin{theorem}\label{thm:exactfinite}
Let $A=\bigoplus_{j=1}^s\Z/q_j\ne0$ with prime powers $q_j>1$ and exponent $m$. With $c_k(q_j)$ as in \eqref{eq:ck}, put
\[
 d_k(A)=\max_j q_j c_k(q_j).
\]
For any $d\geqslant d_k(A)$ there is a degree-$d$ extension $L/k$, with normal closure of group $\mathfrak S_d$, for which $T(L/k)\simeq A$. This bound is necessary even to have $C_n(L/k)\simeq A$ for some $n$.

In the family of Section~\ref{sub:weil} with $L$ a field, the least dimension realising $\Delta_X(k)\simeq A$ is
\begin{equation}\label{eq:min-dim}
 (r(m)^2-2)d_k(A)-1 .
\end{equation}
Here $r(m)$ is the minimum in Lemma~\ref{rem:rank}. Over $\mathbb Q$ one has $d_{\mathbb Q}(A)=2\max_j q_j$.
\end{theorem}
\begin{proof}
For necessity, even if $A$ is only a quotient of $C_n$, its exponent divides that of $C_n$. Each $q_j$ therefore divides some $\rho_w$ by Theorem~\ref{thm:localformula}. Apply Lemma~\ref{lem:degree-bound} and $[L_w:k_v]\leqslant d$. For a discrepancy take $n=e_0$ by Theorem~\ref{thm:homogeneous-hurewicz}. Then $m\mid e_0$, so Lemma~\ref{rem:rank} gives the lower bound on $r$ without any coprimality hypothesis.

For each $j$ put $q=q_j$ and $n=c_k(q)$. By \eqref{eq:ck} and Chebotarev choose distinct $v_j\nmid m$ with $q\mid S_n(P)$ for $P=|\kappa(v_j)|$. Over $F=k_{v_j}$ prescribe $d-qn$ split factors and the field $K=U(\sqrt[q]{\pi})$, where $U/F$ is unramified of degree $n$ and $\pi$ is a uniformiser of $F$. By Eisenstein $[K:F]=qn$. Since $q\mid S_n(P)$ we have $\mu_q\subset U$ and $\mathbb F_P^\times\subset(\mathbb F_{P^n}^\times)^q$. Hensel's lemma gives $\mathcal O_F^\times\subset U^{\times q}$. The choice of radical treats $\pi$ as well. Thus $\rho_w=q$ by the ramification index.

Apply Lemma~\ref{lem:polynomial}. Unramified factors have $\rho_w=1$. A ramified quadratic factor also has $\rho_w=1$ by Lemma~\ref{lem:degree-bound} at $q=2$. Theorem~\ref{thm:localformula} gives $T(L/k)\simeq A$. Choosing the cocharacters of Lemma~\ref{rem:rank} with $g=1$ gives $C_e(L/k)=T(L/k)$ and the asserted dimension by Proposition~\ref{prop:quotient-geometry}.
\end{proof}
Take $A=\Z/8$ and a primitive eighth root of unity $\zeta$. The group $\Gamma_k(8)$ consists of those $x$ for which $\zeta\mapsto\zeta^x$ fixes the indicated generator of $k$. Since $r(8)=5$, the least dimension is $23d_k(A)-1$.
\[
\begin{array}{lccccc}
\toprule
 k & \text{Generator} & \Gamma_k(8) & c_k(8) & d_k(A) & \min\dim X \\
\midrule
 \mathbb Q(\sqrt{2}) & \zeta+\zeta^{-1} & \{1,7\} & 2 & 16 & 367\\
 \mathbb Q(\sqrt{-2}) & \zeta-\zeta^{-1} & \{1,3\} & 4 & 32 & 735\\
 \mathbb Q(\iu) & \zeta^2 & \{1,5\} & 8 & 64 & 1471\\
\bottomrule
\end{array}
\]

For $A=0$ take affine space. The minimum in \eqref{eq:min-dim} concerns one field and the cocharacter condition \eqref{eq:lattice}. It makes no claim about arbitrary varieties or the isomorphism type of the discrepancy sheaf. Even allowing products changes the answer. For $\Z/44$ the single-field minimum over $\mathbb Q$ is $505$. Taking the product of the examples of orders $4$ and $11$ gives dimension $183+307=490$. Indeed motivic localisation preserves finite products, hence so does the fundamental group. The two ordinary commutators and the two universal strict quotients then split factorwise.

\subsection{Three generators in minimal dimension}
The formula supplies small examples in which one symbol detects several places at once. In each row below let $L=\mathbb Q(\theta)$, with $\theta$ a root of the corresponding monic polynomial
\begin{align*}
 f_6(T)&=T^6+3T^5-3T^3-2T^2+T+1,\\
 f_{12}(T)&=T^8+T^6-3T^5+3T^4+3T^3-2T^2-3T-2,\\
 f_{60}(T)&=T^{10}+26T^9-29T^8+38T^7+12T^6+33T^5\\
           &\hspace{20mm}{}-11T^4-19T^3-29T^2+11T+30.
\end{align*}
Write $g_b(T)=T^2+bT+7$. Take $\mu=(-1,0,1,0)$ in the first row and $\mu=(-1,1,0,0,0)$ in the other two.
\[
\begin{array}{cclccc}
\toprule
 m&[L:\mathbb Q]&\lambda&b&z&\dim X\\
\midrule
 6&6&(1,1,0,-2)&5&\theta&83\\
 12&8&(1,0,-3,1,1)&9&\theta+1&183\\
 60&10&(4,3,-5,-3,1)&9&\theta+1&229\\
\bottomrule
\end{array}
\]
\begin{proposition}\label{prop:explicit}
In each row, $\{g_b(\theta),z\}$ generates $T(L/\mathbb Q)=\Delta_X(\mathbb Q)\simeq\Z/m$.
\end{proposition}
\begin{proof}
The cocharacters satisfy \eqref{eq:lattice} and $e=m$ by inspection. For the indicated primes write $f_m=g_b^q h+p j$, lifting $h$ as displayed, and put $t=T\bmod(p,g_b)$. In each case $g_b$ is irreducible modulo $p$ and $h$ is square-free and prime to it. The last two columns are computed in $\mathbb F_{p^2}$, with $\ell$ the prime dividing $q$.
\[
\begin{array}{crclcc}
\toprule
 m&p&q& h & -j(t)/h(t)&\bar z^{(p^2-1)/\ell}\\
\midrule
6&2&3&1&1&t\\
6&11&2&T^2+4T+9&-3-t&-1\\
12&2&3&T^2+T&1&1+t\\
12&3&4&1&-1&-1\\
60&2&3&T^4+T^3+T&1&1+t\\
60&3&4&T^2+2T&-1&-1\\
60&19&5&1&6+14t&3+16t\\
\bottomrule
\end{array}
\]
The penultimate column consists of nonzero $q$th powers, as is checked by raising to $(p^2-1)/q$. At any root reducing to a root of $g_b$, the valuation of $g_b(\theta)$ with $v(p)=1$ is $1/q$. Thus the ramification index is at least $q$ and the residue degree at least two. By Hensel factorisation the whole block has degree $2q$, so is a field with precisely these indices. In each example a row has $2q=\deg f_m$, proving global irreducibility.

Since $g_b(\theta)^q/p=-j(\theta)/h(\theta)$ is a $q$th power by Hensel's lemma, so is $p$. As $q\mid p+1$, the local field contains $\mu_q$ and every element of $\Z_p^\times$ is a $q$th power there. Hence $\rho_w=q$. The last column shows that the tame symbol modulo $q$th powers has order $q$, since $g_b(\theta)$ is a uniformiser and $\bar z$ is not an $\ell$th power.

To exclude other primes let $A$ be the matrix of multiplication by $f_m'$ modulo $f_m$ in the ascending power basis, acting on columns. Delete the first row and either of the first two columns. Polynomial division gives the columns. The two minors have greatest common divisor $\prod_{(p,q)}p^{2q-3}$ over the rows for $m$. At every other prime the nullity is at most one. This nullity equals $\deg\gcd(\bar f_m,\bar f_m')$, so Hensel factorisation leaves at most a quadratic ramified block. Lemma~\ref{lem:degree-bound} gives $\rho_w=1$ there. The displayed orders are pairwise coprime for each $m$. Apply Theorem~\ref{thm:localformula}.
\end{proof}

\subsection{A change of the base field}
In \eqref{eq:descent} it was essential to keep $k$ fixed. Even then the map need not be injective. For $q=4$, $k=\mathbb Q$, $L=\mathbb Q(\sqrt3)$ one has $C_4(L/k)=0$ by Corollary~\ref{cor:cyclic}, whereas $C_4(L(\iu)/k)=\Z/2$ by Corollary~\ref{cor:Q} and the action on this group is trivial.

In this subsection the assertions about $\Delta_X$ use $g=1$. For any number field $k'/k$ the formula of Sections~5--6 also computes $\Delta_X(k')$, using $L\otimes_k k'$ and mixed symbols relative to $k'$. Indeed maps of ordinary sheaves are evaluated exactly at a field, and the symbols on the factors can be separated using $1$ in all other first entries. This agrees with recomputing the discrepancy for $X_{k'}$.

\begin{corollary}\label{cor:basejump}
In the minimum dimension of Theorem~\ref{thm:exactfinite} over $\mathbb Q$ one may arrange that
\[
 \Delta_X(\mathbb Q)\simeq A,\qquad \Delta_X(\mathbb Q(\iu))=0 .
\]
Conversely, put $k^+=\mathbb Q(\zeta_7+\zeta_7^{-1})$ and $k'=\mathbb Q(\zeta_7)$. For any nonzero finite abelian $7$-group $A$ there is an $X$ over $\mathbb Q$ in the same dimension for which
\[
 \Delta_X(\mathbb Q)=0,\qquad \Delta_X(k^+)\simeq A,\qquad \Delta_X(k')=0 .
\]
Both degrees in the tower are prime to $7$.
\end{corollary}
\begin{proof}
In the first construction choose the primes $p_j$ congruent to $-1$ modulo $\operatorname{lcm}(4,q_j)$. At each such prime the quadratic base change is unramified of degree two. It splits the unramified part of the prescribed block, leaving totally ramified factors of degree $q_j$ with residue degree one. As $p_j\nmid q_j$, no prime dividing $q_j$ can pass the test $q\mid S_1(P)$ of Lemma~\ref{lem:degree-bound}. Unramified factors remain unramified under any base change, and quadratic factors still have degree at most two.

For the tower write $q_j=7^{a_j}$. At each chosen $p_j\ne7$ require $p_j$ to have order six modulo $q_j$ and modulo $7$. Such classes exist by lifting a primitive sixth root modulo $7$. Choose distinct primes in these classes by Chebotarev. Use the same local blocks, an unramified quadratic extension followed by a $q_j$th root of $p_j$, and the same split padding and cocharacters. Over $\mathbb Q_{p_j}$ the block has no $\mu_7$ since $7\nmid p_j^2-1$. Over the unramified cubic completion of $k^+$ it still has residue degree two, and $p_j^3\equiv-1\bmod q_j$. It now contributes precisely $\Z/q_j$ by the construction of Theorem~\ref{thm:exactfinite}. Over the unramified degree-six completion of $k'$ the residue degree drops to one and the factor vanishes. The other places are harmless as before. In these constructions $L$ may be taken linearly disjoint from the indicated cyclotomic field, by prescribing an unramified field of the full degree at an auxiliary prime splitting completely in it.
\end{proof}

In particular a transfer for the ambient Milnor group along an extension of the base need not descend to this ordinary quotient. For odd $|A|>1$ in the first construction, restriction vanishes, whereas transfer after restriction on Milnor groups is multiplication by two.

\begin{example}\label{ex:seven}
For the pattern $0,\Z/7,0$ take
\[
 b=\sqrt[7]{3},\qquad L=\mathbb Q(\sqrt{-7},b),\qquad
 \lambda=(2,1,-3),\quad\mu=(1,0,-1).
\]
Then $[L:\mathbb Q]=14$, $e=14$, $c=5$, $g=1$ and $\dim X=97$. The middle group is generated by $\{b,\zeta_7\}$. Indeed $\mathbb Q(\sqrt{-7})$ is the quadratic subfield of $k'$ (the sum $\zeta_7+\zeta_7^2+\zeta_7^4$ has minimal polynomial $T^2+T+2$). Hence $Lk^+=k'(b)$, and over $k'$ there are two factors. The generator becomes visibly mixed there.

Only $3$ and $7$ can ramify, by the discriminants of the quadratic field and $T^7-3$. At $3$ the quadratic part is unramified of degree two, and $3$ has order six modulo $7$. Thus the preceding proof applies. The residue of $\zeta_7$ over $k^+$ has order seven in a group of order $3^6-1=7\cdot104$, so the tame symbol has order seven modulo seventh powers.

At $7$ the polynomial $(T+3)^7-3$ is Eisenstein. Its root field and $\mathbb Q_7(\zeta_7)$ are totally ramified of coprime degrees seven and six. Their compositum is totally ramified since its ramification index is divisible by both. Hence every factor at this prime has residue degree one over its base, ruling out a prime-to-seven contribution. A contribution at seven would require local degree at least $49$ by the wild estimate in Lemma~\ref{lem:degree-bound}. Thus there are no further summands.
\end{example}

\subsection{An obstruction for abelian extensions}
The freedom to choose the extension in Theorem~\ref{thm:exactfinite} matters. For an abelian extension, places above a prime have the same local order and their multiplicity is the index of a decomposition group. Quadratic reciprocity restricts these groups. Compare the study of decomposition groups under minimal tame ramification in \cite[\S3]{DK}. Here the number of ramified primes is unrestricted.

\begin{theorem}\label{thm:parity}
Suppose $L/\mathbb Q$ is abelian. For every integer $a\geqslant3$, the multiplicity of the elementary divisor $2^a$ in $T(L/\mathbb Q)$ is even. The same holds in every $C_n(L/\mathbb Q)$ and hence for $\Delta_X(\mathbb Q)$ when $g=1$.
\end{theorem}
\begin{proof}
Write $G=\operatorname{Gal}(L/\mathbb Q)$, $P=G_{(2)}$ for its Sylow $2$-subgroup, and $D_p$ for the decomposition group at $p$. First consider an odd $p$. For a power $q>1$ of two, $q\mid\rho_w$ if and only if $D_p$ has a quotient $(\Z/q)^2$. Indeed if $q\mid\rho_w$, the subfield generated by a $q$th root of $p$ is totally ramified and normal over $\mathbb Q_p$ by abelianity. It contains $\mu_q$, which is unramified, so $\mu_q\subset\mathbb Q_p$. Kummer theory gives the indicated quotient. Conversely, local reciprocity \cite[Chapter~I, Theorem~1.1]{MilneCFT} and
\[
 \mathbb Q_p^\times\simeq p^\Z\times\mu_{p-1}\times(1+p\mathbb Z_p)
\]
show that such a quotient forces $q\mid p-1$. The extension generated by the $q$th roots of all elements of $\mathbb Q_p^\times$ is then the maximal abelian extension of exponent dividing $q$, of degree $q^2$ by Kummer theory. Thus the quotient field of degree $q^2$ is exactly this extension. In particular the largest power of $2$ dividing $\rho_w$ is the smaller elementary divisor of $(D_p)_{(2)}$, taking it to be one if the rank is less than two.

At $2$ we cannot have $4\mid\rho_w$. Otherwise the abelian completion contains $\iu$ and a fourth root $\alpha$ of $5$. Since $\mathbb Q_2(\sqrt5)$ is unramified quadratic, $5$ is not a square in $\mathbb Q_2(\iu)$. Kummer theory gives an automorphism over $\mathbb Q_2(\iu)$ sending $\alpha$ to $\iu\alpha$. It cannot commute with an automorphism sending $\iu$ to $-\iu$, since the latter sends $\alpha$ to a fourth root of $5$.

Fix an integer $a\geqslant3$. A prime with $P\not\subset D_p$ contributes an even number of copies of its elementary divisor. Thus we need only treat
\[
 P\simeq\Z/2^b\oplus\Z/2^a,\qquad b\geqslant a,
\]
and count the odd primes with $P\subset D_p$. The two coordinate characters modulo two lift to characters of order eight. Write $\mathbb Q(\sqrt u,\sqrt v)$ for the biquadratic subfield they define, with $u,v$ square-free integers. Both are positive, since an element of order at most two in $\Z/8$ reduces to zero modulo two. Every odd prime dividing $uv$ is $1\bmod8$. Indeed its inertia maps onto $\Z/8$ in at least one lift, and the tame abelian inertia order divides $p-1$.

The inclusion $P\subset D_p$ is equivalent to surjectivity onto $P/2P$, by the Frattini quotient criterion, hence to local independence of $u,v$ modulo squares. At odd $p$ use the two coordinates given by valuation modulo two and the quadratic character of the unit part. For $p\mid uv$ odd, write $a_p=\operatorname{ord}_p u$, $b_p=\operatorname{ord}_p v$ and let $[t/p]$ denote the additive Legendre symbol, zero for a square. Since $[2/p]=0$, the independence indicator in $\mathbb F_2$ is the determinant
\[
 \sum_{\substack{t\mid uv\ {\rm odd\ prime}\\t\ne p}}
       (a_p b_t+b_p a_t)[t/p].
\]
It is zero outside the odd prime divisors of $uv$ among odd primes. The sum of the indicators vanishes because $[t/p]=[p/t]$ by quadratic reciprocity. This proves the assertion for $T$. Reduction modulo $n$ only discards, retains or combines multiplicities at these levels.
\end{proof}

\begin{theorem}\label{thm:abelian-realise}
Let $q>1$ be a prime power and $s\geqslant1$. The group $(\Z/q)^s$ occurs as $T(L/\mathbb Q)$ for an abelian extension if and only if $q$ is odd, $q\leqslant4$, or $s$ is even. Whenever it occurs, the least possible abelian degree is $q^2$ and the same minimum holds for realisation as $\Delta_X(\mathbb Q)$ in Section~\ref{sub:weil} with $L/\mathbb Q$ abelian.
\end{theorem}
\begin{proof}
Necessity follows from Theorem~\ref{thm:parity}. At a place with $q\mid\rho_w$, the wild bound is $q^2$ and the tame argument in the preceding proof works for every prime power prime to $p$. Thus the degree is at least $q^2$. For $q=2$ apply Corollary~\ref{cor:Q}.

We construct two cyclic fields of degree $q$ using Dirichlet characters. The first, $E$, is the degree-$q$ subfield of $\mathbb Q(\zeta_r)$ for a prime $r\equiv1\bmod q$. Choose $s$ distinct primes $p_j\ne r$ congruent to $1\bmod q$ and inert in $E$. The second field is cut out by a character $\psi$ of order $q$, unramified and trivial on Frobenius at $r$, with inertia of order $q$ at each $p_j$. We now arrange these choices together.

If $q$ is odd, require the $p_j$ to split completely in $\mathbb Q(\mu_q,\sqrt[q]r)$. This field is disjoint from $E$. Indeed its subgroup over $\mathbb Q(\mu_q)$ is cyclic of order $q$ by Eisenstein at $r$, and conjugation by complex conjugation acts by inversion. Thus this subgroup lies in the commutator subgroup, and $E$ is disjoint from $\mathbb Q(\mu_q)$ by ramification at $r$. Chebotarev gives the primes. Take for $\psi$ a product of characters of order $q$ modulo the $p_j$. Each is trivial on $r$.

For $q$ a power of two with $q\geqslant4$, take the $p_j$ congruent to $1\bmod q$ and primitive modulo $r$, using the Chinese remainder theorem and Dirichlet's theorem. Then $r$ is a nonsquare modulo every $p_j$ by quadratic reciprocity. A character of order $q$ modulo $p_j$ takes a primitive $q$th root as its value at $r$. For even $s$ choose the characters in pairs with reciprocal values at $r$ and take their product. For $q=4$ and odd $s$ take $r=5$ and pair the last character with an order-four character modulo $16$. Its value at $5$ can be chosen as either primitive fourth root, since $5$ generates the cyclic factor of order four modulo $16$.

The two fields are disjoint by ramification at $r$. In their compositum each $p_j$ has full decomposition group $(\Z/q)^2$, by inertia in the second field and inertness in the first. Thus it gives a single factor of order $q$. The decomposition group at $r$ is cyclic. The only possible further ramification is at $2$ when $q=4$ and $s$ is odd. There a group of rank at most two cannot account for the three independent square classes of $\mathbb Q_2$, so $\rho_w=1$. Theorem~\ref{thm:localformula} and Lemma~\ref{rem:rank} finish the proof.
\end{proof}

\begin{example}\label{ex:eight}
A single $\Z/8$ does occur without abelianity. Take
\[
 b=\sqrt[8]{-31},\qquad L=\mathbb Q(\iu,b),\qquad
 \lambda=(-2,-1,1,1,1),\qquad \mu=(1,-1,0,0,0).
\]
These cocharacters satisfy \eqref{eq:lattice} with $r=5$, $e=8$ and $c=-1$. Since $31$ is inert in $\mathbb Q(\iu)$, the polynomial $T^8+31$ is Eisenstein at the prime above $31$. Thus $d=[L:\mathbb Q]=2\cdot8=16$. Since $8\mid32$, every element of $\Z_{31}^\times$ is an eighth power in the unramified quadratic extension. The order $\rho_w$ is eight. At $2$, $-31\in1+32\mathbb Z_2$ is an eighth power by the $2$-adic logarithm. Thus every completion there lies in $\mathbb Q_2(\zeta_8)$, of degree four, too small to contain square roots of all elements of $\mathbb Q_2^\times$. Only $2,31$ can ramify. Hence $\Delta_X(\mathbb Q)=T(L/\mathbb Q)\simeq\Z/8$, generated by $\{b,4+\iu\}$. Indeed the residue of $4+\iu$ is a nonsquare in $\mathbb F_{31^2}$ since its norm is $17$ and $17^{15}\equiv-1\bmod31$. By Proposition~\ref{prop:quotient-geometry}, $\dim X=(5^2-2)\cdot16-1=367$, the minimum in this family by Theorem~\ref{thm:exactfinite}.
\end{example}

\section{Local and global relations in the discrepancy}\label{sec:actual}
We now compute the discrepancy for a given extension and a given pair. This requires two steps. Multiplication by $g$ can suppress a mixed symbol because there are too few roots of unity locally. The term $e'J_0$ can then impose a relation between different places. We shall see that the second step can leave a nonzero global group even when every local discrepancy vanishes.

In the local and global calculations abbreviate $K(F)=K_2^M(F)$, $K=K(L)$, $M=D_{\rm mix}(k)$ and $J=\im(K(k)\to K)$. For a finite product of fields take the sum over its factors. For a finite extension $E/F$, write $\operatorname{cor}_{E/F}\colon K_2^M(E)\to K_2^M(F)$ for the corestriction (transfer). Put
\[
 B=\frac{gK}{eK+gM},\qquad
 \Delta=\Delta_X(k)=\frac{gK+e'J}{eK+gM+e'J}.
\]
For a place $v$ of $k$ use $B_v,\Delta_v$ for the same groups over $k_v$ with $L\otimes_k k_v$ in place of $L$. In particular the base term at $v$ is the image of a \emph{single} $K(k_v)$ across the factors above $v$. By Sections~5--6 these are calculations over the new ground field, so $\Delta_v=\Delta_{X_{k_v}}(k_v)$. For products, use the split cover on each field factor with the same second entry $b\in k_v^\times$. To isolate one factor, take the first entry to be $1$ elsewhere. At archimedean places the local groups vanish, by the mixed terms on real factors and divisibility on complex ones.

Fix a prime $\ell\mid e_0$ and work on $\ell$-primary parts, equivalently after tensoring the presentations with $\Z_{(\ell)}$. Use
\[
 a=v_\ell(e_0),\qquad b=v_\ell(g),\qquad d'=v_\ell(e'),\qquad
 h_w=v_\ell(\rho_w),\qquad m_w=v_\ell(|\mu(L_w)|)
\]
at a finite place $w$ of $L$. Put
\[
 t_w=\min(a,h_w),\qquad u_w=\min(t_w,\max(m_w-b,0)),\qquad
 V_v=\bigoplus_{w\mid v} K(L_w)/\ell^{u_w}.
\]
A quotient with exponent $\ell^0$ is zero. Let $\Sigma$ consist of the finite places $v$ with $V_v\ne0$.

\begin{proposition}\label{prop:mult}
Localisation gives isomorphisms
\[
 B_{(\ell)}\xrightarrow{\sim}\bigoplus_v (B_v)_{(\ell)}
 \xrightarrow{\sim}\bigoplus_{v\in\Sigma} V_v .
\]
The coordinate of $\ell^b x$ is $x_w$ modulo $\ell^{u_w}$. All nonzero coordinates are cyclic of order $\ell^{u_w}$. If $d'\geqslant b$, these formulas hold with $B$ replaced by $\Delta$.
\end{proposition}
\begin{proof}
After localisation the two coefficients in $B$ can be replaced by $\ell^b$ and $\ell^{a+b}$. The map by $\ell^b$ from $C_{\ell^a}(L/k)$ onto $B_{(\ell)}$ starts from the direct sum with exponents $t_w$ by Theorem~\ref{thm:localformula}. Locally $K(L_w)/\ell^j$ is cyclic of order $\ell^{\min(j,m_w)}$. Indeed use norm residue and local duality with the invariants of the inverse cyclotomic twist $\Z/\ell^j(-1)$ \cite[Chapter~I, Section~2]{MilneADT}. The mixed image in the quotient modulo $\ell^a$ gives cokernel of order $\ell^{t_w}$ by first reducing to $\ell^{\min(a,m_w)}$ and applying the local pairing calculation of Lemma~\ref{lem:roots-case}. More explicitly, choose an element of $k_v^\times$ of maximal image order in $L_w^\times/(L_w^\times)^{\ell^{\min(a,m_w)}}$. Its pairing with a suitable element has that order by perfect duality, and this order kills every mixed value. Thus the local map onto $B_v$ is computed in a cyclic group modulo $\ell^{a+b}$. Multiplying by $\ell^b$ retains exactly the quotient with exponent $u_w$.

We must still show that each locally lost relation holds globally. Fix $u_w<t_w$ and put $m=m_w$. Let $E=L(\mu_{\ell^m})$ and choose a primitive root $\zeta$ of that order. Our place splits completely in $E$. At one prolongation $\widetilde w$ the root is not an $\ell$th power by maximality of $m$. The local Kummer pairing supplies $y$ such that $\{y,\zeta\}$ is nonzero modulo $\ell$ and hence generates modulo $\ell^{t_w}$. By weak approximation choose $y_0\in E^\times$ congruent to $y$ up to an $\ell^{t_w}$th power at $\widetilde w$ and to $1$ up to $\ell^{t_{w'}}$th powers at all other prolongations of all $w'$ with $t_{w'}>0$. The class
\[
 z=\operatorname{cor}_{E/L}\{y_0,\zeta\}\quad\text{in }K/\ell^{a+b}
\]
is killed by $\ell^m$. Its image in $C_{\ell^a}(L/k)$ generates the coordinate at $w$ and is zero on all other coordinates. Since $b+u_w\geqslant m$, the element $\ell^{u_w}z$ maps to zero under multiplication by $\ell^b$. These elements account for the entire kernel of coordinatewise reduction. Finally $J\subset M$, giving the last assertion.
\end{proof}

Suppose now $d'<b$ and put $c_0=b-d'$. Use the finite Galois modules $T_j=\Z/\ell^j(2)$ and the exact sequence
\begin{equation}\label{eq:indcoeff}
 0\to T_{c_0}\xrightarrow{\iota}
   \operatorname{Ind}_{L/k}T_b\longrightarrow D_\ell\to0 .
\end{equation}
The map is diagonal on the embeddings of $L$ and in each coordinate lifts a class to $T_b$ and multiplies it by $\ell^{d'}$. This is well defined and injective. It is important to multiply a lift \emph{once}, even though the twist is two. In particular the operation on symbols is restriction followed by multiplication by $\ell^{d'}$ modulo $\ell^b$.

For a field $F=k$ or $k_v$, write $L_F=L\otimes_k F$ and set
\begin{equation}\label{eq:RF}
 R(F)=\ker\!\left(K(F)/\ell^{c_0}
 \xrightarrow{\ \ell^{d'}\operatorname{res}\ } K(L_F)/\ell^b\right).
\end{equation}
By norm residue \cite{MerkurjevSuslin}, $R(F)$ is the image of the boundary
$\partial_F\colon H^1(F;D_\ell)\to H^2(F;T_{c_0})$. Indeed, on each field factor of $L_F$, Shapiro's lemma identifies the diagonal map with restriction followed by the coefficient map $\ell^{d'}$ \cite[II, Proposition~1.11, Example~1.27\textup{(b)} and Proposition~4.2]{MilneCFT}. For $v\in\Sigma$ define
\begin{equation}\label{eq:lambda-v}
 \lambda_v\colon R(k_v)\to V_v,\qquad
 \bar y\longmapsto (x_w\bmod\ell^{u_w})_{w\mid v},
 \qquad \ell^b x=\ell^{d'}\operatorname{res}(y).
\end{equation}
Here $y$ is a lift to $K(k_v)$. An $x$ exists by \eqref{eq:RF}. Two choices differ by $\ell^b$-torsion, which vanishes in the indicated reductions by $b+u_w\leqslant m_w$ whenever $u_w>0$. Changing $y$ by $\ell^{c_0}y'$ adds a base image to $x$, zero there since $u_w\leqslant h_w$. In particular one need never cancel $\ell^{d'}$ in a group with torsion.

Use $D_\ell^\vee=\Hom(D_\ell,\bar k^\times)$ for the Cartier dual. Denote by $W_\Sigma$ the classes in $H^1(k;D_\ell^\vee)$ trivial at every place outside $\Sigma$, including the archimedean places. For local tuples with entries in $H^1(k_v;D_\ell)$ orthogonality means the vanishing of the sum of the local Tate pairings with the restrictions of these classes.
\begin{theorem}\label{thm:pt}
With $V=\bigoplus_{v\in\Sigma}V_v$ and $\Lambda=\bigoplus_{v\in\Sigma}\lambda_v\partial_{k_v}$ we have
\[
 \Delta_{(\ell)}=V/\Lambda(W_\Sigma^\perp),\qquad
 \bigoplus_v(\Delta_v)_{(\ell)}=V/\im\Lambda .
\]
For a finite computation let $E$ be the Galois closure of $L(\mu_{\ell^b})/k$ and $\mathcal G=\operatorname{Gal}(E/k)$. The group $W_\Sigma$ is the subgroup of $H^1(\mathcal G;D_\ell^\vee)$ trivial on every cyclic subgroup and on the decomposition groups of ramified and infinite places outside $\Sigma$.
\end{theorem}
\begin{proof}
In $B_{(\ell)}$ the further relations are precisely the image of
$\ell^{d'}J\cap\ell^bK$, localising all groups at $\ell$. Thus they are the images of $R(k)$ under localisation followed by the maps \eqref{eq:lambda-v}. Integral lifts suffice because all finite quotients used are primary. To see the intersection assertion, subtract the already imposed terms $\ell^{a+b}K+\ell^bM$, themselves contained in $\ell^bK$. The local assertion follows in exactly the same way with all local factors above $v$ kept together.

Poitou--Tate duality \cite[Theorem~I.4.10\textup{(b)}]{MilneADT}, with the full set of places, identifies the image of $H^1(k;D_\ell)$ on $\Sigma$ with $W_\Sigma^\perp$. Indeed, extend a character of the finite local product by zero outside $\Sigma$ using local duality. It annihilates the global image precisely when this extended tuple comes from a global class for the dual module. Taking the annihilator once more proves the assertion. Apply the natural boundaries in \eqref{eq:indcoeff}.

Finally a class in $W_\Sigma$ restricts over $E$ to a homomorphism into a finite constant group, locally zero away from finitely many places. It vanishes by Chebotarev \cite[Theorem~8.31]{Milne}, so the class is inflated by the inflation--restriction sequence \cite[II, Proposition~1.34]{MilneCFT}. Every cyclic subgroup is generated up to conjugacy by a Frobenius outside the excluded finite set. At any place the local inflation from the decomposition group is injective in degree one. This proves the finite description in both directions.
\end{proof}

\subsection{A local-to-global obstruction and its sharp size}
Write $\mathcal E_X$ for the kernel of the surjective localisation map
\begin{equation}\label{eq:hasse}
 \Delta_X(k)\longrightarrow\bigoplus_v\Delta_{X_{k_v}}(k_v).
\end{equation}
Surjectivity follows from Proposition~\ref{prop:mult}. This kernel measures the failure of local relations to be realised by one base term over $k$. Since $k$ is a number field, its group $\mu(k)$ of roots of unity is finite cyclic.

\begin{theorem}\label{thm:hassebound}
The group $\mathcal E_X$ is cyclic of order dividing $|\mu(k)|$. If $L/k$ is Galois or $\iu\in L$, its order divides $|\mu(k)|/2$.
\end{theorem}
\begin{proof}
Use the notation of Theorem~\ref{thm:pt}. We can assume $d'<b$ by Proposition~\ref{prop:mult}. Let $\Sigma_0$ consist of the places in $\Sigma$ with $\lambda_v\ne0$. Then $\im\Lambda/\Lambda(W_\Sigma^\perp)$ is a quotient of the dual of the image of $W_\Sigma$ at $\Sigma_0$. Indeed local tuples supported on $\Sigma_0$ suffice to generate $\im\Lambda$, and tuples annihilating that image extend by zero to $W_\Sigma^\perp$.

Put $A_j=\Z/\ell^j(-1)$ and $\mathcal H=\operatorname{Gal}(E/L)$. Dualising \eqref{eq:indcoeff} gives
\[
 0\to D_\ell^\vee\to\operatorname{Ind}_{\mathcal H}^{\mathcal G} A_b
       \xrightarrow{\ \mathrm{sum}\ } A_{c_0}\to0,
\]
where we sum the reduced coordinates with their common twist. Restricting to $\mathcal H$ and evaluating at the identity gives the Shapiro isomorphism for the middle term \cite[II, Proposition~1.11 and Example~1.27\textup{(a)}]{MilneCFT}. Hence the kernel of
\[
 H^1(\mathcal G;D_\ell^\vee)\longrightarrow H^1(\mathcal H;A_b)
\]
is the image of the boundary on $A_{c_0}^{\mathcal G}$. This is cyclic of order dividing $|\mu(k)|$ since a unit and its inverse fix the same subgroup.

The image of $W_\Sigma$ on the right restricts trivially to every cyclic subgroup of $\mathcal H$, by this description. Such a cocycle vanishes on the kernel of the action on $A_b$. It therefore inflates from a class with the same cyclic restriction property on the cyclotomic image $U\subset(\Z/\ell^b)^\times$ of $\mathcal H$. If $U$ is cyclic this class is zero. This covers odd $\ell$ and also $\ell=2$ when $\iu\in L$.

For $\ell=2$ one has $d'\geqslant1$ since $e'$ is even. In the cyclic case just treated, take an invariant $a_0\in A_{c_0}$ whose boundary belongs to $W_\Sigma$. Put $s=v_2(|\mu(k)|)$. If $s<b$, choose $\gamma\in\mathcal G$ acting by a unit $u$ with $v_2(u-1)=s$. The boundary vanishes on $\langle\gamma\rangle$, so $a_0$ is a sum of coordinates of a $\gamma$-fixed vector. Each orbit of length $m$ contributes the reduction of
\[
 (1+u+\cdots+u^{m-1})x,\qquad (u^m-1)x=0\text{ in }A_b.
\]
This sum is killed by $u-1$ before reduction. It is therefore divisible by $2^{b-s}$, so $a_0$ has order at most $2^{\max(0,s-d')}$. For $s\geqslant b$ the same bound follows from $c_0=b-d'$. This proves the stronger divisibility in this case.

Suppose $U$ is noncyclic. Then $\ell=2$, $b\geqslant3$ and $-1\in U$, since otherwise projection modulo $\{\pm1\}$ would embed $U$ in a cyclic group. We show directly that $|W_\Sigma|\leqslant2$. Represent the projected class on $U$ by a cocycle $f$ with $f(-1)=0$, possible by cyclic triviality. Commuting any element with $-1$ gives $2f=0$. Hence $f$ is a homomorphism
\[
 U/\{\pm1\}\longrightarrow A_b[2].
\]
There are at most two such homomorphisms. Inflate $f$ to $\mathcal H$ and apply the inverse Shapiro isomorphism of \cite[II, Proposition~1.11]{MilneCFT} with coefficients in $A_b[2]$. Since $c_0<b$, reduction kills every coordinate of $\operatorname{Ind}_{\mathcal H}^{\mathcal G} A_b[2]$. Its inclusion in $D_2^\vee$ thus gives a class $z$ lifting the projection by naturality.

For a subgroup $J\subset\mathcal G$, group the coordinates by $J$-orbits on $\mathcal G/\mathcal H$. Each summand is induced from the stabiliser of a representative $x\mathcal H$. By the same evaluation formula, its class on the stabiliser sends $t$ to $f(\chi(x^{-1}tx))$, where $\chi$ denotes the action on $A_b$. Indeed this coordinate is the translate of the identity coordinate by $x$, and $A_b[2]$ has trivial action.

Choose $h\in\mathcal H$ acting by $-1$. On an orbit of $\langle h\rangle$ of length $m$ on the embeddings, the stabiliser generator $h^m$ acts by $(-1)^m$. The formula gives zero since $f(\pm1)=0$. Thus $z$ restricts to zero on $\langle h\rangle$. On the same orbit the coordinates of an $h$-fixed vector alternate between $x$ and $-x$. Their sum is zero if $m$ is even and killed by two otherwise, hence reduces to zero in $A_{c_0}$. The boundary on $A_{c_0}^{\langle h\rangle}$ is therefore injective. The original class and $z$ differ by a global boundary and both restrict to zero on $\langle h\rangle$. They coincide. This proves the bound without normality.

At a place $v\in\Sigma_0$ some $w$ has $m_w\geqslant b+u_w>b$. If every $w'$ over $v$ has $m_{w'}\geqslant b$, all local stabilisers act trivially on $A_b$. The same orbit calculation gives zero restriction of $z$ to the decomposition group. This holds at every such $v$ when $L/k$ is Galois. The description using $\Sigma_0$ now gives the stronger bound.
\end{proof}

We next bound the degree of a field extension supporting a nonzero local relation.

\begin{lemma}\label{lem:forcesdegree}
If $\im\lambda_v$ contains an element of order $\ell^j>1$, then $\ell^{2j}$ divides $[L_{w'}:k_v]$ for \emph{every} $w'$ over $v$. In particular $\ell^{2j}$ divides $[L:k]$.
\end{lemma}
\begin{proof}
Take a representative $y$ as in \eqref{eq:lambda-v}, with a coordinate of order $\ell^j$ at $w$. Put $F=k_v$, $K'=L_w$, $m=m_w$, $u=u_w$, $s=v_\ell(|\mu(F)|)$ and $J'=F(\mu_{\ell^m})$. Write $z$ for the divisibility of $y$ by $\ell$ in the cyclic quotient $K(F)/\ell^s$, so $0\leqslant z<s$. This notation is legitimate since every quotient $K(F)/\ell^i$ stabilises at $i=s$, and a zero class there has zero image. By the power condition on $F^\times$ we have $m\geqslant s+u$, using a root of unity of order $\ell^s$.

We claim $\ell^u\strongmid[K':J']$. We may assume $u>0$. In the tame case $J'/F$ is unramified and a root of a uniformiser suffices. In residue characteristic $\ell$, the index formula in the proof of Lemma~\ref{lem:degree-bound} gives $|F^\times/F^{\times\ell^u}|\geqslant\ell^{2u+1}$ since $s>0$. For cyclic $J'/F$ the kernel on passage to $J'$ has order at most $\ell^u$ by the same cyclic argument. In general the bound is $2\ell^u$ since the cyclotomic group has a cyclic subgroup of index at most two. Thus the image is an $\ell$-group of order at least $\ell^u$. By Kummer theory \cite[VII, Theorem~A.3]{MilneCFT} its order divides $[K':J']$ since $K'$ contains the required roots.

The image of $y$ in $K(J')/\ell^m$ is divisible by $\ell^{m-s+z}$ by cyclicity. Restriction to $K'$ multiplies the invariant by $[K':J']$ at this level. On the other hand $\ell^b x_w$ has divisibility exactly $b+u-j$ modulo $\ell^m$ since $b+u\leqslant m$. Thus
\[
 d'+m-s+z+u\ \leqslant\ b+u-j .
\]
Using $m\geqslant s+u$ and $m\geqslant b+u$ in turn gives
\[
 b-d'-z\geqslant u+j,\qquad s-d'-z\geqslant u+j .
\]
For any $w'\mid v$ apply corestriction to the defining equality in \eqref{eq:lambda-v}. It gives $\ell^{d'}[L_{w'}:F]y\in\ell^b K(F)$. In the cyclic quotient at level $s$ this forces
$v_\ell([L_{w'}:F])\geqslant\min(b,s)-d'-z\geqslant2j$, as required.
\end{proof}

\subsection{A class invisible at every completion}
The construction uses two places. A single symbol will both detect their local degrees and generate the global relation between them. We first choose the cocharacters independently of the field.

\smallskip\noindent\textbf{Choice of cocharacters.}
For $n>1$ use size four if $n$ is odd and five otherwise. We need a saturated pair with
\[
 n^3\mid e/2,\qquad c\equiv 2n^2\bmod n^4,\qquad \gcd(e'/2,n)=1.
\]
Take
\[
 \lambda=(1,s,t,u,-1-s-t-u),\qquad
 \mu=(0,m,1,0,-m-1),
\]
deleting the fourth coordinate when $n$ is odd, in which case $u=0$. The first and third rows give a unit minor. Put $Q=e/2$. At each odd prime dividing $n$, take $u=0$ and a nonsingular zero of $Q$ as in Lemma~\ref{lem:cocharacters}, interchanging $s,t$ to make $Q_s=1+2s+t+u$ a unit. When $n$ is even, use $(s,t,u)=(1,1,1)$ modulo two, where $Q=10$ and $Q_s=5$. Lift in $s$ and combine modulo $n^3$. Now solve $c=Q_s m+Q_t\equiv2n^2\bmod n^4$. The integer $e'/2=m^2+m+1$ is odd. At each odd prime dividing $n$ the sum-zero lattice on the four active coordinates has determinant four. Modulo this prime the plane orthogonal to $\lambda$ has radical exactly the line of $\lambda$. Thus the independent vector $\mu$ in this plane has nonzero norm.

\begin{theorem}\label{thm:invisible}
Let $n>1$. For a class of order $n$ to occur in $\mathcal E_X$ it is necessary that $\mu_n\subset k$ and $n^2\strongmid [L:k]$. For a fixed number field $k$, such a kernel element occurs with $L/k$ Galois if and only if $\mu_{2n}\subset k$. Over every such $k$ the smallest possible dimension, even allowing nonnormal extensions, is
\[
 \begin{cases}
 14n^2-1& n\text{ odd},\\
 23n^2-1& n\text{ even}.
 \end{cases}
\]
In both cases the minimum is attained with $L/k$ abelian and
\[
 T(L/k)\simeq(\Z/n)^2,\qquad
 \Delta_X(k)\simeq\Z/n,\qquad
 \Delta_{X_{k_v}}(k_v)=0\quad\text{for every }v .
\]
\end{theorem}
\begin{proof}
The roots of unity are necessary by Theorem~\ref{thm:hassebound}. Each primary kernel is a quotient of the sum of the images of $\lambda_v$ by Theorem~\ref{thm:pt}, so Lemma~\ref{lem:forcesdegree} gives $n^2\strongmid[L:k]$. Size three is excluded by $\gcd(g,e_0)=1$ in Lemma~\ref{rem:rank}. At size four its proof gives $v_2(e)\leqslant2$, whereas a nonzero $2$-primary kernel requires $a\geqslant1$ and $b>d'\geqslant1$. The dimension formula of Proposition~\ref{prop:quotient-geometry} gives the lower bounds.

\smallskip\noindent\emph{Two places.}
Suppose $\mu_{2n}\subset k$. As in Lemma~\ref{lem:bound}, choose totally positive generators $\alpha,\beta$ of distinct primes $v,v'$ away from $2n$, both congruent to $1$ modulo $2n^3$ and sufficiently close to $1$ above $n$ to be local $n$th powers there. Require also that $\beta$ generate $\kappa(v)^\times$ after reduction. Their absolute norms are $1$ modulo $2n^3$ by the determinant formula, so both completions contain $\mu_{2n^3}$. Put
\[
 L=k(\sqrt[n]{\alpha},\sqrt[n]{\beta}),\qquad \xi=\{\alpha,\beta\}\in K(k).
\]
Modulo $n$ the tame symbol gives $\xi$ order $n$ at $v$. It vanishes away from $v,v'$ by the congruences and the vanishing of tame symbols of units. Brauer reciprocity \cite[Theorem~1.5.36]{Poonen} gives order $n$ also at $v'$. Thus at each marked place one radical gives the unramified extension of degree $n$ and the other is a root of a uniformiser. In particular $L/k$ is abelian of degree $n^2$. For $z\in\{v,v'\}$, each element of $\mathcal O_{k_z}^\times$ acquires an $n$th root in the unramified step since $n\mid S_n(|\kappa(z)|)$. The ramification index bounds $\rho_w$ by $n$, with equality at both places. Elsewhere $L/k$ is unramified. Hence $T(L/k)\simeq(\Z/n)^2$ by Theorem~\ref{thm:localformula}.

\smallskip\noindent\emph{Two local quotients.}
Use the pair above. For $q=\ell^j\Vert n$ we have $d'=v_\ell(2)$, $b=2j+d'$, $a\geqslant j$ and $c_0=2j$. The two marked coordinates of $B_{(\ell)}$ have order $q$ by Proposition~\ref{prop:mult}. At each marked place $R(k_v)=K(k_v)/q^2$. In fact, fix a primitive $q$th root in $k$ and extend it locally through level $\ell^{b+j}$. In Brauer numerators, restriction and multiplication by $\ell^{d'}$ multiply by $\ell^{d'}n^2=\ell^b(n/q)^2$. Thus \eqref{eq:lambda-v} reduces the numerator modulo $q$ and multiplies it by the same unit $(n/q)^2$ at both places. Both local discrepancies vanish.

\smallskip\noindent\emph{One global relation.}
The key point is that $\xi$ itself belongs to $R(k)$ modulo $q^2$, since
\[
 \operatorname{res}_{L/k}\xi=n^2\{\sqrt[n]{\alpha},\sqrt[n]{\beta}\}.
\]
Its two numerators modulo $q$ are opposite generators. It remains to exclude any further relation.

Every $y\in R(k)$ reduces to zero modulo $q$ away from the two places. Above $n$ this follows from splitting and $\mu_{\ell^{j+d'}}\subset k$, and at a real place $n$ is odd. At any other unmarked finite place put $s=v_\ell(|\mu(k_v)|)$ and $r=v_\ell([L_w:k_v])\leqslant j$. By the tame symbol, unramified restriction is inclusion of residue units, of index with valuation $r$ by the geometric sum formula since $s\geqslant j+d'$. A numerator of valuation $z<j$ would give
\[
 z+r+d'<\min(s+r,b),
\]
contrary to \eqref{eq:RF}. Hence reciprocity modulo $q$ puts every relation on the antidiagonal. Dividing by this one cyclic subgroup and combining the primary parts proves the assertion.
\end{proof}

For example, for $n=3$ one may use $k=\mathbb Q(\zeta_3)$ and
$\lambda=(5,-4,-3,2)$, $\mu=(1,-1,0,0)$.
Here $(e,c,e')=(54,9,2)$ and the minors include $3$ and $-2$ up to sign. The resulting dimension is $125$.
\begin{example}\label{ex:invisible}
Here is an example of dimension $91$ over the Gaussian field. Take
\[
 k=\mathbb Q(\iu),\qquad
 \alpha=-7+8\iu,\quad\beta=9+16\iu,\qquad
 L=k(\sqrt{\alpha},\sqrt{\beta}).
\]
Both generators are $1$ modulo $8$, hence squares at the dyadic place by Hensel's lemma. Their norms are the primes $113$ and $337$, both $1$ modulo $16$. At the first prime $\beta$ reduces to $23$. At the second $\alpha$ reduces to $157$. Repeated squaring gives
\[
 23^{56}\equiv-1\bmod 113,\qquad 157^{168}\equiv-1\bmod 337 .
\]
Thus the two local degrees are four and the unit in each case gives the unramified quadratic step. Take
$\lambda=(5,-3,1,2,-5)$ and $\mu=(1,-1,0,0,0)$.
A minor is a unit and $(e,c,e')=(64,8,2)$. Each marked coordinate of $B$ is $\Z/2$. The global base image in $B$ is generated by $(1,1)$ by the computation above. Either coordinate represents a nonzero class in $\Delta_X(k)$ that vanishes over every completion.
\end{example}
\subsection{Sharp dimensions for abelian extensions}
The parity constraint of Theorem~\ref{thm:parity} concerns the mixed quotient. When the two coefficients have a common factor, multiplication by that factor can erase just one local summand. The cost in matrix size is exactly one.

\begin{theorem}\label{thm:abelian-unrestricted}
Let $q>1$ be a prime power and $s\geqslant1$. In the family of Section~\ref{sub:weil} with $L/\mathbb Q$ abelian, the least degree realising $\Delta_X(\mathbb Q)\simeq(\Z/q)^s$ is $q^2$. The least dimension is
\[
 \begin{cases}
 34q^2-1 & q=2^a,\ a\geqslant3,\ s\text{ odd},\\
 (r(q)^2-2)q^2-1 & \text{otherwise}.
 \end{cases}
\]
Both minima are attained simultaneously.
\end{theorem}
\begin{proof}
Theorems~\ref{thm:homogeneous-hurewicz} and~\ref{thm:abelian-realise} give the degree bound, and Lemma~\ref{rem:rank} gives the size bound $r(q)$. Outside the first case the construction of Theorem~\ref{thm:abelian-realise} attains both.

Suppose $s$ is odd and $q=2^a$ for an integer $a\geqslant3$. A local order divisible by $q$ must occur at an odd prime, by Theorem~\ref{thm:parity} and its proof. There the decomposition group surjects onto $(\Z/q)^2$, so $q^2\strongmid[L:\mathbb Q]$. Since $r\geqslant5$, a degree at least $2q^2$ already gives dimension at least $46q^2-1$. It remains to exclude size five in degree $q^2$.

In this degree the Galois group is $(\Z/q)^2$. Call an odd prime full if its decomposition group is the whole group. Precisely these primes give local orders divisible by $q$, and each gives a single factor of order $q$. Their number is even by Theorem~\ref{thm:parity}. By Theorems~\ref{thm:pt} and~\ref{thm:hassebound} localisation is an isomorphism here, since $L/\mathbb Q$ is Galois and $|\mu(\mathbb Q)|=2$. Each local group is a direct summand of $(\Z/q)^s$, hence is free over $\Z/q$. By Proposition~\ref{prop:mult} places that are not full contribute nothing, since their local mixed groups have $2$-primary exponent less than $q$.

At a full prime $p$, put $t=v_2(p-1)\geqslant a$, $b=v_2(g)$ and $d'=v_2(e')$. The local discrepancy is cyclic of order
\[
 2^{\max(0,\min\{a,t+a-b,2a+d'-b\})}.
\]
Indeed the tame symbol identifies the primary quotient at sufficiently high finite level with the Sylow $2$-subgroup of $\mathbb F_{p^q}^\times$, of order $2^{t+a}$ since the residue degree is $q$. Restriction from the base has image $2^{2a}$ times this group. Inclusion of residue units has index with valuation $a$, and the tame symbol under restriction acquires the ramification factor $q$. The mixed subgroup is $2^a$ times the group. As $q\mid e_0$, the denominator of the discrepancy is the sum of the multiples by $2^{b+a}$ and $2^{2a+d'}$, while its numerator is the sum of those by $2^b$ and $2^{2a+d'}$. This gives the formula.

In size five, if $b\geqslant2$ then $\lambda$ has four odd entries since $4\mid e$ and $\lambda$ is primitive. Modulo two, orthogonality forces $\mu$ to vanish at the remaining entry. Independence and the sum-zero condition force exactly two odd entries in $\mu$, so $d'=1$. A factor of order $q$ now requires $b\leqslant a+1$, which also holds if $b<2$. The formula then gives order at least $2^{a-1}$ at every full prime. Freeness forces order $q$ at each, contradicting odd $s$.

For attainment use the two cyclic fields of Theorem~\ref{thm:abelian-realise} with $s+1$ marked primes $p_0,\ldots,p_s$. Keep primitivity modulo the conductor prime of the first field and impose
\[
 v_2(p_0-1)=a,\qquad p_j\equiv1\bmod q^2\quad(1\leqslant j\leqslant s).
\]
These conditions are compatible by the Chinese remainder theorem and Dirichlet's theorem. The reciprocal pairing of characters still works, so $T(L/\mathbb Q)\simeq(\Z/q)^{s+1}$.

In size six take the first two rows of the matrix $(\lambda,\mu)$ to be the identity. Start modulo two with columns
\[
 (1,0,1,1,1,0),\qquad (0,1,1,1,0,1).
\]
Preserving the zero column sums and the first two rows, lift to satisfy
\[
 (e/2,c,e'/2)\equiv (0,q^2,0)\pmod {q^3}.
\]
Indeed the two dot products with the last four entries of the columns are independent on the sum-zero subspace modulo two. The restricted vectors $(1,1,1,0)$ and $(1,1,0,1)$ are independent modulo the all-ones vector. Thus the differential on variations $(x,y)$ of the columns,
\[
 (x,y)\longmapsto(\lambda\cdot x,\mu\cdot x+\lambda\cdot y,\mu\cdot y),
\]
is onto modulo two. The half-norm is an integral polynomial in sum-zero coordinates, so successive binary lifts apply. Lift the free coordinates to integers and impose the column sums exactly. The fixed minor gives saturation. Now $b=2a$, $q\mid e_0$ and $d'\geqslant2a$. The local formula kills the factor at $p_0$ and retains the other $s$, as required.
\end{proof}

For $q=8$ and $s=1$ take conductor prime $17$, $p_0=41$ and $p_1=193$. The residues $7,6$ modulo $17$ both have order $16$. One explicit pair is
\[
 \lambda=(-16,-9,3,6,7,9),\qquad
 \mu=(1,-6,4,-1,-1,3).
\]
The minor in rows four and five is $1$ and $(e,c,e')=(512,64,64)$. Thus $T(L/\mathbb Q)\simeq(\Z/8)^2$ gives a single $\Z/8$ in the discrepancy, in the least dimension $2175$ for abelian extensions.

\subsection{The half-order bound for arbitrary extensions}
Fix an embedding in $\C$ and put $k_{\rm cyc}=k\cap\mathbb Q(\mu_{2^\infty})$. We determine which extension degrees permit failure of the half-order bound.

\begin{theorem}\label{thm:half}
Let $k$ be a number field and $d$ a positive integer. In the family of Section~\ref{sub:weil} there exist a field extension $L/k$ of degree $d$ and a saturated pair for which
\[
                |\mathcal E_X|\strongnmid |\mu(k)|/2
\]
if and only if $k_{\rm cyc}$ is totally real and strictly larger than $\mathbb Q$, and
\[
               d=2^r h,\qquad r\geqslant2,\quad h\geqslant3\ \text{odd}.
\]
For each such degree the least dimension is $23d-1$. It is attained with $\Delta_X(k)=\mathcal E_X\simeq\Z/2$. In degree twelve one can also require $T(L/k)\simeq\Z/2$ and normal closure of group $\mathfrak S_{12}$.
\end{theorem}
\begin{proof}
\emph{The character at a contributing place.}
Only the noncyclic case of Theorem~\ref{thm:hassebound} can give a failure. Write $\chi$ for the inverse $2$-adic cyclotomic character. Both $\chi(G_k)$ and $\chi(G_L)$ contain $-1$, where $G_D$ denotes the absolute Galois group of a field $D$. Indeed otherwise projection modulo $\{\pm1\}$ would embed the group in $1+4\Z_2$, with all finite images cyclic. By the $2$-adic logarithm these two images are
\[
 \{\pm1\}(1+2^\nu\Z_2),\qquad \{\pm1\}(1+2^t\Z_2),
 \qquad 2\leqslant\nu\leqslant t<b .
\]
In particular $k_{\rm cyc}=\mathbb Q(\zeta_{2^\nu}+\zeta_{2^\nu}^{-1})$. Put
\[
 B=k(\zeta_{2^t}+\zeta_{2^t}^{-1})\subset L,\qquad
 [B:k]=2^{t-\nu},\qquad N=[L:B],\qquad \delta=v_2(N).
\]

By Theorem~\ref{thm:pt}, the character of the local product given by the nonzero class in $W_\Sigma$ must vanish on $\ker\Lambda$. Indeed otherwise $\ker\Lambda+W_\Sigma^\perp$ would be the entire local product, since $|W_\Sigma|\leqslant2$. Choose a tuple supported at one $v$ on which the character is nonzero. Its boundary $y\in R(k_v)$ has nonzero $\lambda_v(y)$. Use the notation of Lemma~\ref{lem:forcesdegree}, in particular $z$ for the divisibility of a lift of $y$ and $2^j$ for the order of a nonzero coordinate. Then
\[
           3\leqslant d'+z+u+j\leqslant s,\qquad m_w\geqslant b+u.
\]
Some other factor has $m_{w'}<b$ by Theorem~\ref{thm:hassebound}. For $F=k_v$ we have $\chi(G_F)=1+2^s\Z_2$ by the logarithm. If $s>t$, the order-two character $f$ in that proof vanishes on every local stabiliser, giving zero restriction. Thus $\nu\leqslant s\leqslant t$.

\emph{Counting the embeddings.}
Every completion $B_p$ over $v$ is $F(\mu_{2^t})$ since $\iu\in F$. There are $2^{s-\nu}$ such $p$, each of degree $q=2^{t-s}$. On $G_{B_p}$ the character $f$ is the coboundary of $x=2^{b-t-1}$ in $A_b$, since $(\chi-1)x$ detects the nontrivial step modulo $2^{t+1}$. Choose a topological generator $\gamma$ of $1+2^s\Z_2$. On each orbit of embeddings of $B_p$ use the vector
\[
                   (x,\gamma x,\ldots,\gamma^{q-1}x).
\]
Index the entries by successive powers of a lift of $\gamma$. Its coboundary has values in $A_b[2]$ and evaluation on the stabiliser of the first coordinate gives $f$. Repeat each entry on the $N$ embeddings of $L$ above it. By the orbit formula in Theorem~\ref{thm:hassebound} this represents the required local class, already with coefficients in the permutation module on $A_b[2]$ before inclusion in $D_2^\vee$. Hence in $D_2^\vee$ the class is the boundary of the sum
\[
       a_v=N\,2^{s-\nu}(1+\gamma+\cdots+\gamma^{q-1})\,x
                   \pmod {2^{c_0}} .
\]
The geometric sum has valuation $t-s$ by successive doubling. By compatibility of the two connecting maps with cup products the local pairing is, up to sign, that of $a_v$ with $y$. This follows also by taking the coboundary of the cup product of lifts. As $y$ is divisible by $2^z$, the element $2^z a_v$ is nonzero. Consequently
\[
          \delta+b-\nu-1+z<c_0=b-d',\qquad \delta\leqslant\nu-d'-z .
\]

In the other direction, restriction of the chosen lift to $K(B_p)/2^t$ has divisibility exactly $t-s+z$. Indeed by local duality \cite[Chapter~I, Section~2]{MilneADT}, restriction is dual to trace on $A_t$. The same geometric sum maps a generator onto a generator of $A_t^{G_F}$, so restriction is injective at level $t$. Reduce \eqref{eq:lambda-v} modulo $2^t$ and corestrict from every $L_{w''}$ above $B_p$ to $B_p$. We obtain
\[
  2^{s-d'-z}\strongmid [L_{w''}:B_p],\qquad
  s-d'-z\leqslant \delta\leqslant\nu-d'-z .
\]
Here the local degrees over a fixed $p$ sum to $N$. In particular the lower bound uses every factor over that place, while the upper bound used all embeddings at once. Thus $s=\nu\geqslant3$ and $\delta=s-d'-z\geqslant2$. There is just one $p$, with at least two factors above it, and every degree over $B_p$ is divisible by $2^\delta$. The odd integer $N/2^\delta$ is therefore at least three. It is also the odd part of $d$. Finally $v_2(e)=a+b\geqslant5$, excluding sizes three and four by the proof of Lemma~\ref{rem:rank}. Proposition~\ref{prop:quotient-geometry} gives the dimension bound.

\emph{A construction in degree $4h$.}
Start over a base of level $t=\nu\geqslant3$. Put $N=4h$. Choose an even integer $n$ with $n^2+3n+6\equiv0\bmod 2^{t+1}$ by lifting the simple root $0$ modulo two. Set
\[
 \lambda=(1+2^t,1-2^t,1,n,-3-n),\qquad
 \mu=(1,-1,0,0,0).
\]
The minor on rows one and three is $-1$. We have $e/2=2^{2t}+n^2+3n+6$, $c=2^{t+1}$ and $e'=2$. Thus $a\geqslant1$, $b=t+1$ and $c_0=t$.

Choose an odd place $v$ with residue cardinality $P\equiv1+2^t\bmod 2^{t+1}$ by Chebotarev \cite[Theorem~8.31]{Milne}. Put $F=k_v$, choose a uniformiser $\pi$, and let $U/F$ be unramified of degree four. Use Lemma~\ref{lem:polynomial} to prescribe
\[
       L\otimes_k F=U(\sqrt\pi)\times \prod_{j=1}^{h-2}F(\sqrt[4]\pi)
\]
and at each dyadic place $N/2$ copies of the quadratic algebra obtained from $k(\iu)$. Take the normal closure to have group $\mathfrak S_N$. At all remaining finite places the factors are unramified or ramified quadratic. The displayed factors have $m_w=t+2,t$ and $\rho_w=2,1$, respectively. In the first factor the ramification index is two and every element of $\mathcal O_F^\times$ is already a square in $U$. In the others the residue field is unchanged. Elsewhere $\rho_w=1$ by Lemma~\ref{lem:degree-bound} and the valuation condition. Thus $T(L/k)\simeq V_v\simeq\Z/2$ and $\Sigma=\{v\}$.

On the cyclic $2$-primary quotients the tame symbol computes restriction by the ramification index times the residue field inclusion. The latter has multiplier $(P^m-1)/(P-1)$ up to a unit for residue degree $m$. Thus the two kinds of restriction raise divisibility by three and two, respectively, up to the indicated root levels. In \eqref{eq:RF} twice the restriction must vanish modulo $2^{t+1}$ in every factor. Hence
\[
 R(F)=2^{t-3}\bigl(K(F)/2^t\bigr),\qquad
 \ker\lambda_v=2R(F).
\]
For a generator of $R(F)$ twice the restriction has divisibility exactly $t+1$ in the first factor, whose root level is $t+2$. All local discrepancies vanish.

\emph{The global relation.}
On the $N$ embeddings take the constant vector cocycle with common value zero if $\chi=\pm1$ and $2^t$ if $\chi=\pm(1+2^t)$ modulo $2^{t+1}$. It takes values in $D_2^\vee$. We check that its class belongs to $W_\Sigma$.

At infinity it vanishes. At a dyadic place the vector $(1,-1)$ on each pair has this coboundary, since the coordinates interchange exactly for $\chi\equiv-1\bmod4$. At another odd place the twist is unramified. For Frobenius action $\pm1$ there is nothing to prove. For $-1-2^t$ the constant vector $2^{t-1}$ has sum zero modulo $2^t$ and the required coboundary. For $1+2^t$ the constant vector $1$ has the right coboundary but sum $N$. Subtract an invariant vector with this sum modulo $2^t$. On a ramified quadratic orbit one can take the constant $N/2$ and zero elsewhere. If all factors are unramified there is an orbit of length $m$ with $v_2(m)\leqslant2$. Solve $mx\equiv N\bmod 2^t$ and use the successive entries $x,\chi x,\ldots,\chi^{m-1}x$ there. The sum is correct, and $(\chi^m-1)x=0$ since $x$ is even when $m$ is odd. In both cases the corrected vector is inertia invariant.

At $v$ the constant vector $1$ identifies the local class with the boundary of $N\in A_t^{G_F}$. Its pairing with $\xi\in H^1(F;D_2)$ equals, up to sign, that of $N$ with $\partial_F\xi$. The latter boundary ranges over the cyclic group $R(F)$ of order eight. Since $v_2(N)=2$, the annihilator is exactly $\ker(\lambda_v\partial_F)$. The single character just found already forces $W_\Sigma^\perp\subseteq\ker\Lambda$. Theorem~\ref{thm:pt} gives $\Lambda(W_\Sigma^\perp)=0$ and $\Delta_X(k)\simeq\Z/2$.

\emph{Increasing the power of two in the degree.}
Return to $k$ of level $\nu\geqslant3$. Set $t=\nu+r-2$ and take $B$ as above. Choose $v$ of residue cardinality $P\equiv1+2^\nu\bmod 2^{\nu+1}$. It is inert in $B/k$ and $P^{2^{t-\nu}}\equiv1+2^t\bmod 2^{t+1}$. Perform the degree-$4h$ construction over $B$ at this unique place, using the same uniformiser from $F$. View the resulting $L$ over $k$ with the same pair. The presentation of $\Delta$ gives a surjection
\[
        \Delta_{L/k}\longrightarrow\Delta_{L/B}\simeq\Z/2,
\]
where the subscripts indicate the two constructions. Indeed both mixed symbols and the base term in the denominator increase, and the quotient is generated by $gK(L)$.

At $v$ only the first factor contributes to $V_v$, still with order two. The others have root level $t$. Restriction from $F$ to $B_p$ raises divisibility by $t-\nu$, so a class of divisibility $\nu-3$ supplies the same local relation. At any other finite place let $F$ denote the corresponding completion of $k$. If $B_p=F$, the preceding calculation applies. If $B_p\ne F$, an unramified factor over $B_p$ at an odd place contributes nothing by valuation. A ramified quadratic factor there, or a dyadic factor of $B_p(\iu)$, has root level exactly $t$. Indeed the local cyclotomic image modulo signs is generated topologically by $1+2^j$ for some $\nu\leqslant j<t$. Raising a lift to the even power $2^{t-j}$ gives a unit of level exactly $t$ in the image over $B_p(\iu)$. At an odd place the residue cardinality of $B_p$ is $1+2^t$ modulo $2^{t+1}$, unchanged in a ramified quadratic extension. Thus $m_w\leqslant b$ in these cases. No odd primary part occurs since every ramification index is a power of two. Proposition~\ref{prop:mult} now gives the upper bound two and all local discrepancies vanish.
\end{proof}

Over $\mathbb Q(\sqrt2)$ take $t=3$, $n=2$ and either place over $41$. Then $\lambda=(9,-7,1,2,-5)$ and $(e,c,e')=(160,16,2)$. At the minimal degree twelve the two local degrees eight and four are forced. Indeed every degree is divisible by four and the factor with $m_w\geqslant b+u$ has degree divisible by eight by Lemma~\ref{lem:forcesdegree} and $[F(\mu_{2^{m_w}}):F]=2^{m_w-s}$.

\section{Second homology of quasi-trivial tori}
The comparisons with $\Delta_X$ for the family of Section~\ref{sub:weil} assume $g=1$.
Write $\ell_Z\colon\mathbf H_2^{\Nis}(Z)\to\mathbf H_2^{\A^1}(Z)$ for comparison by localisation of integral chains.

\subsection{A shorter counterexample and a quotient}
There is an elementary group sheaf $G_\beta$ on $\mathcal K\times P\times\Gm$ with law
\begin{equation}\label{eq:heis}
 (z,a,b)(z',a',b')=(z+z'+\{a,b'\},aa',bb').
\end{equation}
Bilinearity gives associativity. This central extension of $S$ by $\mathcal K$ is strong. Its commutator is precisely $D_{\rm mix}$ by taking pairs supported on the two factors in turn. The proof of Theorem~\ref{thm:homogeneous-hurewicz} applies to $\B G_\beta$ with discrepancy $T_{\rm mix}$. This gives a classifying-space counterexample without the covering calculation of Section~5.

\begin{proposition}\label{thm:comparison}
There are ordinary epimorphisms $\coker(\ell_{\B S})\to T_{\rm mix}\to\Delta_X$.
\end{proposition}
\begin{proof}
Classify \eqref{eq:heis} by $\kappa\colon\B S\to K(\mathcal K,2)$. Ordinary and motivic Hurewicz identify the two second homology sheaves of the target with $\mathcal K$ and their comparison with the identity by the chain unit. The ordinary image of $\kappa_*$ is $D_{\rm mix}$. Indeed at a point $\mathbf H_2^{\Nis}(\B S)=\bigwedge^2 S$ and the bar cycle $[s|s']-[s'|s]$ pairs with the cocycle to give the commutator. The motivic image is strict by exactness of $\HI(k)$. It contains $D_{\rm mix}$ by naturality, so is all of $\mathcal K$ by Corollary~\ref{thm:mixed-density} applied to the strict cokernel. Pass to cokernels and use $D_{\rm mix}\subseteq D$.
\end{proof}

\subsection{Maps from a quasi-trivial torus}
For a finite \'etale $k$-algebra $A$ put $P_A=\Res_{A/k}\Gm$. Write $M_A$ for the restriction of $M$ to $\Sm_A$ and $(P_A)_A=P_A\times_k\Spec A$ for the base change of $P_A$ to $A$. Regard $A\otimes_k A$ as an $A$-algebra via the second tensor factor. Multiplication is the first projection in the canonical decomposition $A\otimes_k A\simeq A\times R$. Thus
\[
 (P_A)_A\simeq\mathbb G_{m,A}\times_A\Res_{R/A}\mathbb G_{m,R}.
\]
We call the copy of $\mathbb G_{m,A}$ embedded by $u\mapsto(u,1)$ the \emph{distinguished factor}.

\begin{lemma}\label{lem:torusadj}
For strict $M$, restriction to this factor gives a bijection of groups of homomorphisms
\[
 \Hom_k(P_A,M)\xrightarrow{\sim}\Hom_A(\mathbb G_{m,A},M_A).
\]
\end{lemma}
\begin{proof}
It suffices to take $A=L$ a field. Let $V$ be the affine space underlying $L$ and $D_0=V-P_L$ reduced. In $V_L$ let $H_0$ be the hyperplane $t=0$ in the distinguished coordinate. The finite map $H_0\to D_0$ is the normalisation. Over a separable closure it is the disjoint union of the coordinate hyperplanes mapping to their union. The source is integral, being affine space over $L$. In particular the generic point of $D_0$ lifts with identical residue field. The relative canonical line for $H_0\to V$ is trivialised by $t$ and the \'etale map $V_L\to V$.

By the Rost--Schmid resolution \cite[Definition~6.1, Lemma~6.9 and Theorem~6.10]{Bach} a section on $P_L$ vanishing at $1$ is determined by its residue at $D_0$. A section with zero residue extends to $V$, where all sections are constant. For a homomorphism $\varphi\colon\mathbb G_{m,L}\to M_L$, prescribe the residue of $\varphi(t)$ at $t=0$ on $H_0$ as the residue at $D_0$ via the generic identification. The resulting degree-one cochain supported on $D_0$ is closed. Indeed the differential takes residues on the normalisation with the relative canonical twist and then sums transfers. In the indicated trivialisation the residue is the constant section from $M_{-1}(L)$ defined by $\varphi$. It extends over all of $H_0$, so every branch residue vanishes, including over self-intersections. Since $H^1_{\Nis}(V;M)=0$, the cochain has a primitive. This primitive is unramified on $P_L$. Subtracting its value at $1$ gives a unique normalised section $u$ there.

Over $L$ write $(P_L)_L=\mathbb G_{m,L}\times P'$ with coordinates $(t,z)$. The difference $u_L(t,z)-\varphi(t)$ has zero residue at $t=0$ by construction and smooth pullback of residues. It extends to $\A^1_L\times P'$ and hence equals a function $v(z)$ independent of $t$, with $v(1)=0$. The defect $u(xy)-u(x)-u(y)$ on $P_L^2$ extends over $V^2$. Its only boundary divisors are $D_0\times V$ and $V\times D_0$. After the distinguished lift the defect is independent of both distinguished coordinates since $\varphi$ is a homomorphism. Thus both residues vanish already over $k$ as the generic lifts preserve residue fields. The extension is constant and vanishes at the identity. Conversely a homomorphism restricts over $L$ to a sum on the two factors. Its residue is determined by its distinguished restriction, giving uniqueness.
\end{proof}

For group sheaves $U,W$ write $\operatorname{Bil}(U,W;M)$ for the group of biadditive maps. The internal sheaf $\underline{\Hom}(U,M)$ of group homomorphisms is strict. Indeed the sheaf of set maps is the fundamental group at zero of the local internal mapping space from $U$ to $\B M$ \cite[Theorem~1.6]{Bach}. Locality follows since products with $U$ preserve motivic equivalences, first on the generating projections and then by colimits. This group is strong abelian, hence strict. The homomorphism condition is a kernel between such sheaves. Restriction to a finite separable extension commutes with these constructions by evaluation on smooth test schemes. Applying Lemma~\ref{lem:torusadj} twice gives
\begin{equation}\label{eq:two-res}
 \operatorname{Bil}_k(P_A,P_B;M)\cong
 \operatorname{Bil}_{A\otimes_k B}(\Gm,\Gm;M_{A\otimes_k B}).
\end{equation}
This is restriction to the two distinguished coordinates. The selecting idempotents restrict on each component after finite separable base change.

\begin{proposition}\label{prop:mixuniv}
The mixed symbol induces a natural bijection for strict $M$
\[
 \Hom_k(\mathcal K,M)\xrightarrow{\sim}\operatorname{Bil}_k(P,\Gm;M).
\]
\end{proposition}
\begin{proof}
Injectivity is Corollary~\ref{thm:mixed-density}. Given a pairing on the right let $b$ be its distinguished restriction over $L$. In \eqref{eq:two-res} with $A=B=L$ choose $b$ on the diagonal component of $L\otimes_kL$ and zero elsewhere. Let $F\colon P\times P\to M$ be the corresponding pairing. Restricting the second variable along the diagonal $\Gm\hookrightarrow P$ recovers the original pairing. Indeed over $L$,
\[
 F_L((t,z),(u,w))=b(t,u)+F'(z,w).
\]
The crossed terms vanish by \eqref{eq:two-res} over $L$ since the corresponding coordinate pairs lie off the diagonal. Now apply \eqref{eq:two-res} with $B=k$.

To prove the Steinberg relation for $F$, first consider a biadditive pairing $\Gm\times\Gm\to M$. It vanishes when either entry is $1$, so it induces a map $\Z[\Gm\wedge\Gm]\to M$. Since $M$ is strict, this map factors through Bachmann's symbol sheaf $K_2^{\prime\mathrm{MW}}$, in which $[a][1-a]=0$ \cite[Theorem~3.15 and Lemma~3.6]{Bach}.

Now consider $F(a,1-a)$ on $V\setminus(D_0\cup(1-D_0))$. On the distinguished lifts of both boundary divisors the only term involving $t$ is $b(t,1-t)$, which vanishes by the split case. Thus both residues vanish as in Lemma~\ref{lem:torusadj}. The section extends to $V$ and is constant. Its value at $a=2$ is zero by the split case applied to the restriction of $F$ to the two base copies of $\Gm$.

To factor through Milnor symbols, work over a function field $K$ with $L\otimes_k K=\prod_j K_j$. A bilinear Steinberg pairing on its units has zero crossed terms. Vary two coordinates $i,j$ of $a$ independently, keeping all entries different from $0,1$. The alternating sum of the four identities from $x,x'$ and $y,y'$ gives
\[
 F_{ij}(x/x',(1-y)/(1-y'))+F_{ji}(y/y',(1-x)/(1-x'))=0 .
\]
Keep $y/y'=2$ and subtract the identities for two different $y'$. Ratios of values of $(1-2y')/(1-y')$ exhaust $K_j^\times$, since allowable values are cofinite in an infinite field. Also $x/x'$ is arbitrary. Thus $F_{ij}=0$. The field presentation applies factorwise. Local generation gives an epimorphism $\Z[P\times P]\to\mathcal K$. Its kernel maps to zero under $F$ since this can be checked generically by unramifiedness of $M$. The induced homomorphism is the required one.
\end{proof}

\begin{theorem}\label{thm:cross}
The mixed map $P\otimes_\Z\Gm\to\mathcal K$ is a natural direct summand of $\ell_{\B S}$. Thus $T_{\rm mix}$ is a direct summand of its cokernel and $\Delta_X$ a direct summand of the cokernel modulo $e$. In the biquadratic case $\Delta_X$ itself is a summand before reduction.
\end{theorem}
\begin{proof}
The reduced chains of a product split by the wedge inclusion and projections into the reduced factors and the reduced chains of their smash product. Derived localisation preserves the splitting. The mixed term comes from $Z=\B P\wedge\B\Gm$, simplicially simply connected with $\mathbf H_2^{\Nis}(Z)=P\otimes_\Z\Gm$ by connectivity and K\"unneth at points.

Its motivic localisation is still simply connected. It is connected, and maps into any local pointed connected $1$-type are trivial by adjunction. Apply this to the first Postnikov map. For strict $M$, the two degree-two Hurewicz theorems and Postnikov adjunction give
\[
 \Hom(\mathbf H_2^{\A^1}(Z),M)\cong[Z,K(M,2)]_*
 \cong\Hom(P\otimes_\Z\Gm,M).
\]
These identifications come from comparison since $K(M,2)$ is local. Proposition~\ref{prop:mixuniv} and Yoneda identify the mixed map. Take cokernels and use $D=D_{\rm mix}+e\mathcal K$ and Proposition~\ref{prop:small}.
\end{proof}
\subsection{The full comparison for a quasi-trivial torus}
Write $\mathcal K_A=(p_A)_*\mathbf K_2^M$ for $p_A\colon\Spec A\to\Spec k$. Allow the zero algebra with zero associated sheaves. These sheaves are strict by finite \'etale pushforward. For two algebras $A,B$ let $\iota_1,\iota_2$ be their maps to $A\otimes_k B$.

\begin{corollary}\label{cor:twotori}
For strict $M$ the symbol $\{\iota_1 a,\iota_2 b\}$ induces a bijection
\[
 \Hom_k(\mathcal K_{A\otimes_k B},M)
 \xrightarrow{\sim}\operatorname{Bil}_k(P_A,P_B;M).
\]
\end{corollary}
\begin{proof}
Put $R=A\otimes_k B$. Apply Proposition~\ref{prop:mixuniv} to each field factor of $R$ and use \eqref{eq:two-res} for $R,k$. This gives the same group of split pairings over $R$ as \eqref{eq:two-res} for $A,B$. The two bijections agree with the symbol in the statement. Indeed, after restriction to $R$ the two distinguished units are supported on the two distinguished coordinates. Their images meet only on the factor of $R\otimes_k R$ selected by multiplication, where the symbol is the usual one. This calculation uses idempotents over $R$ and does not require descent of sections of $M$ from a splitting field.
\end{proof}

\begin{lemma}\label{lem:chainreflect}
Suppose the ordinary first homology sheaf of a simplicially connected space $Z$ is strict. Then $\ell_Z$ is initial among homomorphisms from $\mathbf H_2^{\Nis}(Z)$ to strict sheaves.
\end{lemma}
\begin{proof}
Use homological indexing. The truncation below degree two of reduced integral chains $C$ is $\mathbf H_1^{\Nis}(Z)[1]$, already local. Localising the truncation triangle thus identifies $\mathbf H_2^{\A^1}(Z)$ with $H_2(L\tau_{\geqslant2}C)$, where $L$ denotes chain localisation. By stable connectivity for complexes \cite[Remark~8]{MorelStable}, $L\tau_{\geqslant2}C$ is concentrated in degrees at least two in homology, with strict homology sheaves. For strict $M$, maps from this complex into $M[2]$ are therefore homomorphisms from its second homology to $M$. By adjunction they are also maps from $\tau_{\geqslant2}C$ to $M[2]$, hence homomorphisms from $\mathbf H_2^{\Nis}(Z)$ to $M$. The induced bijection is precomposition with the comparison map.
\end{proof}

In the decomposition $A\otimes_k A\simeq A\times R$ above, let $\sigma$ denote the involution on $R$ induced by interchanging the two tensor factors. Denote the two maps $A\to R$ by $j_1,j_2$. In $\mathcal K_A$ let $U_A$ be the image of $a\mapsto\{a,-1\}$. This is strict since $P_A$ is strict.

\begin{theorem}\label{thm:fulltorus}
The comparison for $\B P_A$ identifies with
\begin{align*}
 \bigwedge{}^2 P_A&\longrightarrow
   (\mathcal K_A/U_A)\oplus\big(\mathcal K_R/(1-\sigma)\mathcal K_R\big),\\
 a\wedge b&\longmapsto\big(\{a,b\},\{j_1a,j_2b\}\big).
\end{align*}
In particular $\ell_{\B\Gm}$ is epic with target $\mathbf K_2^M/\{\Gm,-1\}$.
\end{theorem}
\begin{proof}
The source is ordinary second homology by the abelian group calculation at stalks. By Lemma~\ref{lem:chainreflect} we have to represent alternating pairings with strict target. Corollary~\ref{cor:twotori} represents all pairings by $\mathcal K_A\oplus\mathcal K_R$. Transposition of the variables acts by minus the interchange on the symbol, by anticommutativity. Thus skew symmetry imposes exactly the coinvariants on the second summand, with no condition on the first. Both quotients in the statement are ordinary strict quotients by exactness in $\HI(k)$.

We check the diagonal separately, since skew symmetry alone does not imply alternation at two. The off-diagonal symbol in coinvariants is skew symmetric, so its value on $(a,a)$ is a homomorphism in $a$. By Lemma~\ref{lem:torusadj} it suffices to test this homomorphism on the distinguished factor over $A$. There the two entries are supported on disjoint idempotents in $R\otimes_k A$ because distinct coordinates cannot both be distinguished. Hence the value is zero. On the diagonal factor $\{a,a\}=\{a,-1\}$ by the Milnor relation, checked on fields. This imposes exactly $U_A$ and proves the formula.
\end{proof}

\begin{corollary}\label{cor:splitcriterion}
For a quasi-trivial torus $P_A$ the comparison $\ell_{\B P_A}$ is epic if and only if the torus is split. The same criterion holds rationally. For a field factor $L/k$ of degree greater than one its cokernel for $\B P_L$, evaluated at $k(s,t)$, contains a direct summand $\bigoplus_{a\in k}\Z$.
Nevertheless $\mathscr S(\coker\ell_{\B P_A})=*$ for every $A$.
\end{corollary}
\begin{proof}
In the split case the assertion follows from generation by unit symbols on each copy of $\mathbf K_2^M$. For the converse a field factor is a retract, so take $A=L$. Choose any field factor $D$ of the nonzero algebra $R$. For each $a\in k$ on $L(s,t)$ use the successive residues at $s=a$ and $t=0$, with orientation sending $\{s-a,t\}$ to $1$. They vanish on $U_L$. On the second target summand use the same residues on $D(s,t)$, adding those on $\sigma D$ if it is distinct. This descends to coinvariants because the chosen parameters are defined over $k$. Write $m=1$ or $2$ for the number of factors used.

Take the second functional minus $m$ times the first. On a symbol from $x\wedge y$ the two embeddings of $L$ in $D$ preserve the two successive valuations of every nonzero rational function. Indeed one first takes the order at $s=a$ and then the order at $t=0$ of its leading coefficient. The double residue of a symbol is the determinant of these two valuation vectors, with the indicated orientation. Thus the difference vanishes on the source. Only finitely many $a$ contribute to a given element. The resulting homomorphism on the cokernel to $\bigoplus_{a\in k}\Z$ is split by placing $\{s-a,t\}$ in the single factor $D$ of the second summand before passing to coinvariants. Evaluation at this function field is exact, so this proves the asserted obstruction for sheaves as well.

For the path assertion use the quotient of $\mathcal K_{A\otimes_k A}$ given by Theorem~\ref{thm:fulltorus}. After base change to $A\otimes_k A$ the symbol on the distinguished factor is obtained by taking the two entries supported on the respective distinguished factors of $A$. Their supports meet only at the selected ordered pair, as in Corollary~\ref{cor:twotori}. Its image therefore lies in the comparison image. Apply Theorem~\ref{thm:paths}.
\end{proof}

For $S=P\times\Gm$ the formulas above and Theorem~\ref{thm:cross} account for all three terms. In particular, even when the mixed cokernel is of finite exponent, the whole cokernel can have infinite rational rank on a function field. A quadratic field factor already suffices by Proposition~\ref{prop:small}.

\begin{corollary}\label{cor:two-step}
Let $C=P_A\amalg_{\mathbf S_k}P_B$ and $W=C/\Gamma_3 C$. Put $M=\mathcal K_{A\otimes_k B}$ and let $\beta\colon P_A\otimes P_B\to M$ be the symbol of Corollary~\ref{cor:twotori}. Then $W$ is $M\times P_A\times P_B$ with law \eqref{eq:heis} using $\beta$ in the cross term. In particular
\[
 [W,W]_{\mathbf S_k}=M,\qquad [W,W]=\im\beta,\qquad
 \Delta_{\B W}\cong\coker\beta .
\]
For $B=A$ the two commutators agree if and only if $P_A$ is split, even if equality is tested after tensoring with $\mathbb Q$.
\end{corollary}
\begin{proof}
The indicated group $E$ is strong by extension closure and has a central series with strict factors. By Section~\ref{sec:quotient} the two inclusions therefore induce $W\to E$. Conversely let $i,j$ denote the two maps into $W$. The pairing $[i(a),j(b)]$ is biadditive with values in the strict central subgroup $\Gamma_2 C/\Gamma_3 C$. It induces $u\colon M\to\Gamma_2 C/\Gamma_3 C$ by Corollary~\ref{cor:twotori}. The map $(z,a,b)\mapsto u(z)j(b)i(a)$ is a homomorphism by the commutator identity. The composite on $W$ fixes both maps and hence is the identity by the coproduct property and epimorphy of $C\to W$. The composite on $E$ fixes the two factors and fixes $M$ by uniqueness in Corollary~\ref{cor:twotori}, since it fixes the cross commutators. The law gives the ordinary commutator. Every map to a strict sheaf kills $M$ by the same uniqueness, so projection to $P_A\times P_B$ is internal abelianisation.

For $B=A$ the quotient of $M$ in Theorem~\ref{thm:fulltorus} takes $\beta(a,b)$ to $\ell_{\B P_A}(a\wedge b)$. Hence there are ordinary epimorphisms
\[
 \Delta_{\B C}\twoheadrightarrow\Delta_{\B W}
 \twoheadrightarrow\coker\ell_{\B P_A},
\]
the first since $C_{\rm ab}\to W_{\rm ab}$ is epic and the internal abelianisations agree. Apply Corollary~\ref{cor:splitcriterion}. Conversely, for split $P_A$ each coordinate of $M$ is generated by symbols supported on the corresponding pair of factors.
\end{proof}

\subsection{One ninefold and all finite abelian groups}\label{sec:nine}
We work in characteristic zero and compute the two discrepancies of Theorem~\ref{thm:small}. Let $L/k$ be a quadratic \'etale algebra with involution $\sigma$ and put $p\colon\Spec L\to\Spec k$. Write $P=P_L$, $K=\mathbf K_2^M$ and $\mathcal K=\mathcal K_L=p_*\mathbf K_2^M$. Thus $\mathcal K(U)=\mathbf K_2^M(U_L)$ for $U_L=U\times_k\Spec L$. The transfer $\tau\colon\mathcal K\to K$ is induced by restriction of scalars on projective modules, using the local identification of Milnor and Quillen $K$-theory in degree two. We use the projection formula and the compatibility of transfer with tame symbols. The latter follows by applying the same exact functor to the localisation sequence, with the norm on the residue fields \cite[Chapters~III, \S6 and~V, \S6]{Weibel}. Define ordinary subsheaves
\[
 T=\im\tau,\qquad
 D=\big\langle\tau\{a,b/\sigma b\} : a,b\in P\big\rangle\subset T .
\]
The image $T$ is strict. We make no invariance assumption on $T/D$.

\begin{theorem}\label{thm:nineformula}
The projection $Z_2\to Z_1$ is a Zariski locally trivial $\mathrm{SL}_2$-torsor. It induces the last isomorphism in
\[
 \Delta_{Z_2}\simeq T/(D+T[2]),\qquad
 \Delta_{Z_1}\simeq T/(D+3T),\qquad
 \Delta_{Z_2}/3\xrightarrow{\ \sim\ }\Delta_{Z_1}.
\]
For both varieties $\mathscr S(\Delta_{Z_j})=*$ and a single application of $\mathscr S$ to the ordinary abelianisation gives first motivic homology.
\end{theorem}
\begin{proof}
The left action on the second factor gives the torsor, trivial over a local section of $\mathrm{SL}_3\to Z_1$. The fundamental groups of $Z_1$ and $Z_2$ are central extensions of $P$ by $K$ and by $K\oplus M$, respectively, where $M=\mathbf K_2^{\mathrm{MW}}$. Indeed apply the argument of Proposition~\ref{prop:fundamental-extension} with the multiplicative torsors corresponding to the identity on each fundamental sheaf \cite[Theorem~1 and Proposition~5.7]{MS}. For the second factor use the identification $\hpi_1^{\A^1}(\mathrm{SL}_2)=M$. The map of extensions forgets that factor.

We check the coefficient of its commutator. On the coroot torus of $\mathrm{SL}_2$ the pairing is $b[u][v]$ for a form $b\in\mathbf{GW}(k)$ by double contraction \cite[Chapter~3]{Morel}. Biadditivity gives $b\eta=0$ by taking the difference in one entry and contracting three times. Hence $b$ has Witt class zero, so $b$ is an integral multiple of the hyperbolic plane $h$. Inclusion as the upper block of $\mathrm{SL}_3$ induces an integer multiple of the Milnor projection $M\to K$, again by double contraction and the universal symbol. The resulting pairing is $2\{u,v\}$ by \eqref{eq:bd}. Thus up to orientation $b=h$. The subgroup $hM$ identifies by Milnor projection with $2K$. Indeed $h\eta=0$ and the Witt coordinate vanishes, so this follows from the Milnor--Witt pullback square \cite[Theorem~5.4]{GSZ}. We may check injectivity on fields since $hM$ is strict.

Put $t(a,b)=\tau\{a,b\}$ and $m(a,b)=\{Na,Nb\}$. In the coordinates $K\oplus 2K$ the commutator is
\begin{equation}\label{eq:ninebr}
              (t(a,b)+m(a,b),\,2m(a,b)),\qquad
              m(a,b)=t(a,b)+t(a,\sigma b).
\end{equation}
The second identity is the projection formula. To check the first it suffices by \eqref{eq:two-res} to test both distinguished pairs over $L$. The coefficients of the first coordinate are $2$ on the diagonal and $1$ off it by the dot products of $(1,0,-1),(0,1,-1)$ in \eqref{eq:bd}. The second coordinate was just computed. Omit it for $Z_1$.

The ordinary commutators therefore lie in the strict central subgroups $T$ and $T\oplus2T$, respectively. We first calculate their cokernels inside these subgroups.

For $Z_2$ the ordinary subgroup contains $D\oplus2D$. Taking $b/\sigma b$ proves this for the first summand. For the second, work at a Nisnevich stalk with local ring $R$. By biadditivity we may assume that $1,a$ form an $R$-basis of the quadratic algebra and $b=x(1-ca)$ with $x,c\in R^\times$. Indeed factor $a$ into two units each forming such a basis with $1$. For each factor express $b$ as a product of two units both of whose coordinates in that basis are units. These choices amount to intersecting dense opens on the residue torus, which is rational over an infinite field, and then lifting units. By the projection formula the generator of $D$ is then
\[
 t(a,b/\sigma b)
 =t\big(ca,(1-ca)/\sigma(1-ca)\big)=-m(ca,1-ca).
\]
Here $t(ca,1-ca)=0$ by Steinberg. Applying \eqref{eq:ninebr} to this pair and subtracting the first coordinate proves the inclusion.

Write $V=T/D$ and let $J$ be the image of $T[2]$ in $V$. Modulo $D\oplus2D$ the target is $V\oplus V/J$ by sending $(x,2y)$ to $(\bar x,\bar y)$. The relations are precisely $(3v,2v)$, since $m\equiv2t$ modulo $D$ and the transfers of symbols generate $T$. The unimodular column $(3,2)$ has cokernel map $(x,y)\mapsto3y-2x$ on two copies of $V$. Imposing the extra relations $(0,J)$ gives $V/J$ since $3J=J$. In the first coordinate alone the quotient is $V/3V$, and $3y-2x\equiv x\bmod3V$. This gives the three formulas for the cokernels.

Both cokernels are quotients of $\mathcal K$ by transfer followed by projection, and both vanish over $L$. Indeed on a split quadratic algebra one has $T=D=K$, by taking $a$ supported on one factor and prescribing the corresponding entry of $b/\sigma b$. Thus Theorem~\ref{thm:paths} joins their sections locally to zero. Every map from the fundamental group to a strict sheaf kills the indicated central subgroup, since it kills the ordinary commutators and is constant on these paths. Conversely the quotient by that central subgroup is abelian and is an extension of $P$ by $K/T$ or by $(K/T)\oplus(M/2T)$, respectively. Here $2T$ is embedded in $hM$ by the inverse of the identification with $2K$. The kernels are strict by exactness in $\HI(k)$, so the quotients are strict by extension closure. This step does not use the general quotient theorem. This identifies the two internal commutators and proves the assertions on paths as in Theorem~\ref{thm:homogeneous-hurewicz}.
\end{proof}

\begin{theorem}\label{thm:fixednine}
Let $L$ be any quadratic number field and take the varieties of Theorem~\ref{thm:small} over $\mathbb Q$. Write $S_L$ for the odd primes inert or ramified in $L$. Tame symbols give isomorphisms
\[
 \Delta_{Z_2}(\mathbb Q)\cong\bigoplus_{p\in S_L}\mathbb F_p^\times/\{1,-1\},
 \qquad
 \Delta_{Z_1}(\mathbb Q)\cong\bigoplus_{p\in S_L}
              \mathbb F_p^\times/(\mathbb F_p^\times)^3 .
\]
Every finite abelian group occurs as a direct summand of the first group if and only if at least two distinct primes ramify in $L$.
\end{theorem}
\begin{proof}
\emph{The transfer and the signs.}
The image $T(\mathbb Q)$ contains twice $K_2^M(\mathbb Q)$. Modulo two it is the kernel of cup product with the quadratic character. Indeed the permutation module on two letters, with constant submodule and quotient $\mathbb F_2$, has this connecting map. Apply Shapiro's lemma \cite[II, Proposition~1.11]{MilneCFT} and norm residue with transfers \cite[Chapter~VI, Corollary~4.1.1]{Weibel} in degrees two and three. Restriction in degree three to the real place is injective \cite[Theorem~I.4.10\textup{(c)}]{MilneADT}. Hence $T(\mathbb Q)$ is the whole group for real $L$, and the kernel of the real sign for imaginary $L$. By the tame symbol calculation \cite[Chapter~III, Application~6.5.1]{Weibel} the sign and finite residues together give
\[
         K_2^M(\mathbb Q)\ \cong\ \Z/2\oplus\bigoplus_p\mathbb F_p^\times .
\]
Thus in either case division of $T$ by $T[2]$ leaves precisely the residue groups modulo signs. At a nonsplit prime $b/\sigma b$ is a unit. Its residue has norm one in the inert case and is a sign in the ramified case since conjugation acts trivially on the residue field. The tame symbol formula therefore kills $D$ in these factors.

\emph{Removing a split prime.}
Fix an odd split prime $p$, a place $w$ over it and a prime $\ell\mid (p-1)/2$. Put $m=\ell$ for odd $\ell$ and $m=4$ for $\ell=2$. First suppose $\mu_m\not\subset L$. Choose an auxiliary rational prime $q$ away from $p\ell$ split in $L$ with $q\not\equiv1\bmod m$. Indeed apply Chebotarev in $L(\mu_m)/\mathbb Q$ to a nontrivial element over $L$. Fix a place $\mathfrak q$ over $q$.

Choose an integral $b$ with order one at $w$, zero at $\sigma w$, and a unit above $q\ell$. Given $\xi\in\mathbb F_p^\times$ choose an integral $a$ with
\[
 a\equiv\xi\bmod w,\quad a\equiv1\bmod\sigma w,\quad
 a\equiv1\bmod m\mathcal O_L,\qquad
 (a)=\mathfrak q\mathfrak u
\]
for a prime $\mathfrak u$ away from $pq\ell N b$. Require also $a\equiv1$ at every place over the other prime divisors of $N b$, and total positivity at the real places. To do this choose a totally positive representative $a_0$ of the congruences and take $\mathfrak u$ in the narrow ray class of $(a_0)\mathfrak q^{-1}$ for their modulus \cite[Chapter~V, Theorem~3.6]{MilneCFT}, \cite[Theorem~8.31]{Milne}. Then $a/a_0$ can be taken totally positive and congruent to one at the modulus.

The residue of $t(a,b/\sigma b)$ at $p$ is $\xi$ up to inversion. All other residues vanish except possibly at $q$ and below $\mathfrak u$. Both corresponding factors modulo signs have order prime to $\ell$, since
\[
                 q\,\mathrm N\mathfrak u=N a\equiv1\bmod m .
\]
Indeed $\mathrm N\mathfrak u$ is a power of the underlying rational prime, so the latter cannot be one modulo $m$. This kills the entire $\ell$-part at $p$ in the quotient. Using the auxiliary factor $\mathfrak q$ avoids requiring a principal prime with a prescribed nontrivial cyclotomic image.

\emph{The two exceptional fields.}
It remains to treat the Gaussian and Eisenstein fields. Both rings are norm Euclidean by rounding in the standard basis, with squared error at most $1/2$ and $3/4$, respectively. Generate $w$ by $\pi$. If $0<N b<p$, the relation $t(\pi,b/\sigma b)$ has residue $b/\sigma b$ up to inversion at $w$ and no support above larger rational primes. Distinct projective classes of the two coordinates of $b$ modulo $p$ give distinct ratios, by the two distinct embeddings at $p$.

Let $B(n)$ count ordered pairs of coprime integers in $[1,n]\times[1,n]$. We use
\[
              2B(n)+2\ \geqslant\ (n+1)^2-1 .
\]
For $1\leqslant n\leqslant24$ the minimum differences $2B(n)+2-(n+1)^2$ on the four consecutive blocks of six are $-1,7,31,71$, by $B(n)=2\sum_{j=1}^n\varphi(j)-1$. For $n\geqslant25$, excluding pairs with a common prime factor gives $B(n)\geqslant n^2(1-\sum_{q\ \mathrm{prime}}q^{-2})>0.54n^2$. Indeed, the sum through $37$ is less than $0.447$, and the remaining primes are odd, so the tail is at most $\sum_{j\geqslant20}(2j+1)^{-2}<\tfrac14\sum_{j\geqslant20}(1/j-1/(j+1))=1/80$.

In the Eisenstein case take $n=\lfloor\sqrt p\rfloor$, $b=x+y\omega$ with $\omega$ a primitive cube root, the coprime pairs above and the two coordinate vectors. The norm $x^2-xy+y^2$ and absolute determinants are at most $n^2$. This gives $B(n)+2>(p-1)/2$ ratios. In the Gaussian case take $n=\lfloor\sqrt{p/2}\rfloor$, $b=\pm x+y\iu$ and the two coordinate vectors. Norms and absolute determinants are at most $2n^2$. The $2B(n)+2$ ratios again exceed $(p-1)/2$ except possibly for $p=2(n+1)^2-1$. Then add $(n+1,1)$, whose norm and absolute determinants with all preceding vectors are still less than $p$. Since no proper subgroup contains more than half the elements, induction removes all split primes in both fields.

\emph{The abstract group.}
This proves the first formula. Reduce modulo three for the second. If at least two primes ramify, $L$ is disjoint from each prime-power cyclotomic field. Given a prime $\ell$ and $a\geqslant1$, choose inert primes satisfying
\[
  p\equiv1+\ell^a\bmod\ell^{a+1}\quad(\ell\ne2),\qquad
  p\equiv1+2^{a+1}\bmod2^{a+2}\quad(\ell=2)
\]
by Chebotarev, using the corresponding condition in each case. Then the $\ell$-part of $(p-1)/2$ is exactly $\ell^a$. Each order occurs infinitely often, so one may choose separate primes for the elementary divisors.

Conversely if only an odd prime $\ell$ ramifies, the quadratic discriminant is $\pm\ell$. All $p\equiv1\bmod\ell$ split by quadratic reciprocity and the ramified prime contributes no $\ell$-torsion. If $2$ is the only ramified prime, the discriminant is $-4$ or $\pm8$. Every $p\equiv1\bmod8$ splits, so no element has order four.
\end{proof}

\begin{corollary}\label{cor:localnine}
For the two varieties of Theorem~\ref{thm:fixednine}, localisation induces isomorphisms
\[
 \Delta_{Z_j}(\mathbb Q)\xrightarrow{\ \sim\ }
    \bigoplus_v\Delta_{(Z_j)_{\mathbb Q_v}}(\mathbb Q_v)
       \qquad(j=1,2).
\]
At every odd nonsplit prime the local term is the corresponding residue quotient. All other terms vanish. The set of places with nonzero local term for $Z_2$ determines $L$.
\end{corollary}
\begin{proof}
Use Theorem~\ref{thm:nineformula}, whose maps commute with extension of fields by their symbol descriptions. At a split place we have $T=D=K$ by taking the first entry supported on one factor and prescribing the ratio in the second entry there. At a nonsplit finite place put $F=\mathbb Q_p$ and $E=L\otimes F$. Again $T(F)=K_2^M(F)$ by the mod two argument of Theorem~\ref{thm:fixednine}, now using cohomological dimension two.

We claim that $D(F)$ contains $mK_2^M(F)$ for some positive integer $m$. For $\alpha\in E-F$ the calculation with $ca=\alpha$ in Theorem~\ref{thm:nineformula} puts
$\{N\alpha,N(1-\alpha)\}$ in $D(F)$. Such pairs contain an open rectangle about $(x,y)=(N\alpha,N(1-\alpha))$. Indeed the discriminant $(1+x-y)^2-4x$ stays in the square class defining $E$. Choose $\alpha$ with positive valuation. Taking ratios in the second entry, then in the first, gives
\[
 \{x,U\}\subset D(F),\qquad \{U,U\}\subset D(F)
\]
for a sufficiently small open subgroup $U$ of the units. The subgroup generated by $x$ and $U$ has finite index $b$ in $F^\times$. Since $2\{x,x\}=0$, one may take $m=2b^2$.

By norm residue and local duality \cite[Chapter~I, \S2]{MilneADT}, the order of $K_2^M(F)/m$ is $\gcd(m,|\mu(F)|)$, using the invariants of $\Z/m(-1)$. At odd $p$ the tame symbol is onto a cyclic group of order $p-1=|\mu(F)|$, so it is an isomorphism modulo $m$. The class $\{p,-1\}$ supplies the sign. At a nonsplit odd prime $D(F)$ has at most signs as residues, so the quotient by $D(F)+K_2^M(F)[2]$ is exactly $\mathbb F_p^\times/\{1,-1\}$. At $p=3$ this already gives zero. At $p=2$ the finite quotient has order at most two and is generated by $\{-1,-1\}$, nonzero modulo two since $-1$ is not a sum of two squares in $\mathbb Q_2$ (reduce a primitive solution of $x^2+y^2+z^2=0$ modulo four). Thus two-torsion again exhausts the quotient.

At a nonsplit real place the same open rectangle argument gives $\{U,U\}\subset D$ for a neighbourhood $U$ of one in the positive reals. Taking roots shows that $D$ contains all symbols of positives, hence $2K_2^M(\mathbb R)$. Since $K_2^M(\mathbb C)$ is divisible, $T$ lies in this subgroup. Thus the real term vanishes too.

The global isomorphism for $Z_2$ follows from the tame symbols of Theorem~\ref{thm:fixednine}. Reduce modulo three for $Z_1$. Finally at every $p\geqslant5$ vanishing for $Z_2$ is equivalent to splitting. Two different quadratic fields have different splitting behaviour at infinitely many primes by Chebotarev.
\end{proof}

\begin{example}\label{ex:120}
For $L=\mathbb Q(\sqrt3)$ the only contributing primes are $p\equiv5,7\bmod12$ by quadratic reciprocity. The single symbol $\{17\cdot31,3\}$ represents a generator of a direct summand of order $120$ in the ninefold formula. Away from $2,3$ its only nontrivial residues are $3$ up to inversion at $17$ and at $31$. The orders before dividing by signs are $16$ and $30$, respectively. The two residue factors thus have coprime orders $8$ and $15$. Projection to the sixfold leaves a class of order three.
\end{example}

\subsection{The signs lost under transfer}

We now compare the two degrees of homology for the \emph{same} quadratic extension. Retain $P$, $T$ and $D$ from Section~\ref{sec:nine}. Put $\mathcal C=\coker\ell_{\B P}$, with cokernel in ordinary abelian sheaves.

\begin{theorem}\label{thm:signbridge}
For a quadratic field extension in characteristic zero, transfer induces
\[
 \mathcal C\simeq T/D,\qquad
 0\longrightarrow T[2]/(T[2]\cap D)\longrightarrow
 \mathcal C\longrightarrow\Delta_{Z_2}\longrightarrow0,
 \qquad\mathcal C/3\simeq\Delta_{Z_1}.
\]
For every quadratic number field $L$, tame symbols identify this epimorphism on rational points with
\[
 \bigoplus_{p\ {\rm inert}}\mathbb F_p^\times
 \ \oplus\!
 \bigoplus_{p\ {\rm ramified}}\mathbb F_p^\times/\{\pm1\}
 \ \longrightarrow\
 \bigoplus_{p\ {\rm nonsplit}}\mathbb F_p^\times/\{\pm1\},
\]
where $p$ runs over odd primes. The source, like the target, is the direct sum of the corresponding groups over the completions.
\end{theorem}
\begin{proof}
Set $D'=\langle\{a,b/\sigma b\} : a,b\in P\rangle\subset\mathcal K$. A nonzero trace-zero element of $L$ shows that $U_L\subset D'$. Expanding the difference of a symbol and its conjugate gives $(1-\sigma)\mathcal K\subset D'$.

In Theorem~\ref{thm:fulltorus} the target is $(\mathcal K/U_L)\oplus\mathcal K_\sigma$, with coinvariants in the second factor. For $b$ from the base the two coordinates are represented by the same symbol. By Proposition~\ref{prop:small} these symbols generate $\mathcal K$ locally. Dividing by their diagonal image gives $\mathcal K/(U_L+(1-\sigma)\mathcal K)$ by subtraction. The remaining differences are exactly the generators of $D'$. Thus $\mathcal C=\mathcal K/D'$.

Hilbert's Theorem~90 for $K_2$ \cite[Chapter~III, Theorem~6.6]{Weibel} gives $\ker\tau=(1-\sigma)\mathcal K$ over fields, with the split case immediate. This is an equality of sheaves since both sides are strict. No such inference is needed for $D'$. Now $\tau D'=D$, so transfer gives the asserted identification. Apply Theorem~\ref{thm:nineformula} and use that the image of $T[2]$ is killed by two.

\emph{Which signs survive?}
Use the coordinates of Theorem~\ref{thm:fixednine}. At an inert prime the tame symbol kills $D$ even before division by signs. At an odd ramified prime it takes values in the signs. It remains to put into $D$ the full split factors, the ramified signs and, for real $L$, the real sign. The theorem just cited puts these subgroups in $D+T[2]$. Consequently $D$ contains twice each split factor, in particular the signs at split $p\equiv1\bmod4$. For $L=\mathbb Q(\iu)$ this already suffices.

For other $L$ use $\{Na,-1\}\in D$, obtained by taking $b$ of trace zero. The sign at an odd prime is represented by $\{p,-1\}$ and the real sign by $\{-1,-1\}$. Choose any product of the signs still needed, with an even number of signs from primes $3\bmod4$ and the real place together. Put one degree-one prime of $L$ above each chosen finite prime into an ideal $\mathfrak a$. Choose $a$ with
\[
 (a)=\mathfrak a\mathfrak u,\qquad a\equiv1\bmod4\mathcal O_L
\]
and $Na$ negative exactly when the real sign is chosen. Here $\mathfrak u$ is an auxiliary prime away from twice the discriminant and the chosen primes. This is the same narrow ray class argument as in Theorem~\ref{thm:fixednine}, starting with a representative of the prescribed signs and congruence and dividing its principal ideal by $\mathfrak a$. Since $Na\equiv1\bmod4$, the absolute norm of $\mathfrak u$ is $1\bmod4$. Thus $\mathfrak u$ contributes either no sign or an already removed split sign. The symbol $\{Na,-1\}$ proves that the chosen product is in $D$.

\emph{The last parity.}
In $\mathbb Q_2^\times/\mathbb Q_2^{\times2}$ the local norm classes form a subspace of dimension at least two. The quadratic Hilbert pairing is nondegenerate on this three-dimensional space \cite[III, Theorem~4.4]{MilneCFT}. Hence two norm classes pair to $-1$.

Realise them as $Na,Nb$ with $a,b$ totally positive and supported away from two only at split primes $3\bmod4$. Here are the details for $a$. Approximate a local preimage by a totally positive element $a_0$ and write $(a_0)=\mathfrak d\mathfrak c$ with $\mathfrak d$ supported over two and $\mathfrak c$ prime to two. If the odd part of $Na_0$ is $1\bmod4$, let $\mathfrak q$ lie over a split prime $3\bmod4$, available by Chebotarev since $L\ne\mathbb Q(\iu)$. Otherwise take $\mathfrak q=(1)$. In the narrow ray class of $\mathfrak c\mathfrak q^{-1}$ modulo $8\mathcal O_L$ choose a prime $\mathfrak u$ away from two and the discriminant. Then $(a)=\mathfrak d\mathfrak q\mathfrak u$ with $a/a_0$ totally positive and congruent to one at this modulus. This preserves the norm square class at two. The absolute norm of $\mathfrak u$ is $3\bmod4$ by construction, so its underlying prime splits.

Now
\[
 t(a,b/\sigma b)=2t(a,b)-\{Na,Nb\}\ \in D
\]
has nontrivial Hilbert symbol at two. Its real sign is trivial and its odd residues are supported at split primes $3\bmod4$. Each such factor is the product of its odd part, already in $D$, and its sign. Each sign has Hilbert symbol $-1$ at two, since an odd unit which is a sum of two squares in $\mathbb Q_2$ is $1\bmod4$. Thus this relation removes an odd number of signs. Together with the even products this removes every remaining sign, proving the global formula.

For the local assertion use Corollary~\ref{cor:localnine} and its proof. At an odd ramified prime a uniformiser upstairs supplies the sign via $\{Na,-1\}$. At a nonsplit dyadic place the quotient modulo $m$ in that proof has order two. The local norm classes pairing to $-1$ give a generator in $D$ by the displayed identity, also for the Gaussian field. The split and real calculations are unchanged. In particular for $\mathbb Q(\sqrt3)$ the map at five is the quotient of a cyclic group of order four by its subgroup of order two.
\end{proof}

\subsection{Adding one variable}

Let $L/k$ be a quadratic field extension in characteristic zero. For a closed point $x$ of $\A^1_k$ write $L_x=L\otimes_k k(x)$. When $L_x$ is a field, write $N_x=N_{L_x/k(x)}(L_x^\times)$ for its norm group. Its $2$-torsion subgroup is $N_x[2]=\{u\in N_x : u^2=1\}=N_x\cap\{\pm1\}$.

\begin{proposition}\label{prop:onevariable}
Specialisation at infinity and finite tame symbols give compatible split epimorphisms
\[
\begin{aligned}
 \mathcal C(k(z))&\longrightarrow
 \mathcal C(k)\oplus\bigoplus_{x\,:\,L_x\ {\rm a\ field}}N_x,\\
 \Delta_{Z_2}(k(z))&\longrightarrow
 \Delta_{Z_2}(k)\oplus\bigoplus_{x\,:\,L_x\ {\rm a\ field}}N_x/N_x[2].
\end{aligned}
\]
For the ninefold of Theorem~B$'$ one variable is necessary and sufficient to obtain a free summand of countably infinite rank. In fact every countable direct sum of finitely generated abelian groups occurs as a direct summand over $\mathbb Q(z)$.
\end{proposition}
\begin{proof}
Each such $x$ has a unique lift to $\A^1_L$. Compatibility with transfer gives $\partial_x T\subseteq N_x$, hence $\partial_x(T[2])\subseteq N_x[2]$. The unit $b/\sigma b$ has residue of norm one, so $\partial_x D=1$.

We use $\partial\{\pi,u\}=\bar u$ for a uniformiser $\pi$ and a unit $u$. At infinity take $\pi=1/z$. Specialisation $a\mapsto\partial_\infty(\{-\pi\}\cdot a)$ replaces each entry by its leading coefficient since it reduces units and $\{-\pi,\pi\}=0$. It commutes with transfer for finite constant extensions by the projection formula and the residue rule \cite[Theorem~1.4, rules R2b and R3b]{Rost}, as infinity has a unique lift with the same uniformiser. It preserves $D$ since $\sigma$ fixes $\pi$. Constants split this map and have trivial finite residues.

Let $c_x$ be the image of $z$ in $k(x)$. For $v\in N_x$ take the Milnor $K_2$-transfer (corestriction)
\[
 s_x(v)=\operatorname{cor}_{k(x)(z)/k(z)}\{z-c_x,v\}\in K_2^M(k(z)).
\]
If $v=N_{L_x/k(x)}w$, the projection formula gives $s_x(v)=\operatorname{cor}_{L_x(z)/k(z)}\{z-c_x,w\}$, which lies in $T$ by transitivity through $L(z)$. Only the point $z=c_x$ can contribute a finite residue. Its residue field map is the identity on $k(x)$, so $\partial_x s_x(v)=v$. Specialisation at infinity vanishes since $z-c_x$ is monic. The homomorphism $s_x$ sends $N_x[2]$ into $T[2]$, giving compatible sections for the two rows.

For $L=\mathbb Q(\sqrt3)$, each rational $x$ contributes a copy of $\Z$ generated by $-2=N(1+\sqrt3)$ and split by the $2$-adic valuation. The constant term is torsion and contains infinitely many independent cyclic direct factors of each prime-power order by the proof of Theorem~\ref{thm:fixednine}. Choosing the required factors proves the claim.
\end{proof}

\begin{corollary}\label{cor:nosection}
For every quadratic field extension $L/k$ in characteristic zero the epimorphism
$q\colon\mathcal C\to\Delta_{Z_2}$ of Theorem~\ref{thm:signbridge} has no section in sheaves of sets. For a number field, even on $k(z)$ no set section commutes with $z\mapsto-z$. For $k=\mathbb Q$ the induced homomorphism on rational points, also denoted by $q$, splits if and only if $L=\mathbb Q(\iu)$. In this case the section $s\colon\Delta_{Z_2}(\mathbb Q)\longrightarrow\mathcal C(\mathbb Q)$ \textup{(}with $q\circ s=\mathrm{id}$\textup{)} as a homomorphism of abelian groups is unique.
\end{corollary}
\begin{proof}
Write $L=k(\sqrt d)$. Over $K=k(u)$ with $u$ indeterminate, take the closed point $z=c$ with $c^2=du^2-1$. The polynomial $du^2-1$ has a simple zero, so it represents neither the trivial square class nor that of $d$. Thus $K(c)$ and $K(\sqrt d)$ are distinct quadratic extensions. If $k$ is a number field one may already take $K=k$. Choose an odd split prime where $d$ is a unit and choose $u\in k$ making $du^2-1$ have valuation one there, by lifting a simple root modulo the prime but not modulo its square.

The norm of $1+c/(1+u\sqrt d)$ down to $K(c)$ is $v=2c/(1-du^2)$. This is nonzero and changes sign under $c\mapsto-c$. Take the lift
\[
 \alpha=\operatorname{cor}_{K(c)(z)/K(z)}\{z-c,v\}
\]
of Proposition~\ref{prop:onevariable}. Under $z\mapsto-z$ the new symbol inside transfer may be written $\{-(z-c),-v\}$ by conjugating $c$. Its difference from the old symbol is killed by two, so the image in $\Delta_{Z_2}$ is fixed. Yet every lift to $\mathcal C$ has residue $v$ or $-v$ at this closed point. The involution exchanges these two distinct values, hence fixes no lift. Naturality on function fields excludes a section of sheaves of sets.

Over $\mathbb Q$, if $L\ne\mathbb Q(\iu)$, Chebotarev gives an odd inert prime $p\equiv1\bmod4$. By Theorem~\ref{thm:signbridge}, a homomorphism $s$ with $q\circ s=\mathrm{id}$ would induce a splitting of $\mathbb F_p^\times\to\mathbb F_p^\times/\{\pm1\}$. This is impossible since $\mathbb F_p^\times$ is cyclic and $4\mid p-1$. For $\mathbb Q(\iu)$ the target has odd torsion only. Twice any lift of the unique half defines the required section, necessarily unique since the kernel is killed by two.
\end{proof}

\Needspace{12\baselineskip}
\begin{theorem}\label{thm:interpolation}
Let $L$ be a quadratic number field and let $\mathcal F$ be one of the sheaves $\mathcal C,\Delta_{Z_2},\Delta_{Z_1}$. For $S\subseteq\mathbb P^1(\mathbb Q)$ consider the evaluation map
\[
 \operatorname{ev}_S\colon\mathcal F(\mathbb P^1_{\mathbb Q})\longrightarrow
      \prod_{a\in S}\mathcal F(\mathbb Q).
\]
If $S$ is finite, then $\operatorname{ev}_S$ is surjective. For $S=\mathbb P^1(\mathbb Q)$ the kernel of $\operatorname{ev}_S$ contains a direct summand of the source isomorphic to $\bigoplus_{\mathbb N}\Z$ for the first two sheaves and to $\bigoplus_{\mathbb N}\Z/3$ for the third. The summands remain split after restriction to the generic point, where every residue at a closed point with $L_x$ a field vanishes on them. For any fixed odd inert prime $p$ the summands can be chosen so that the retractions factor through the Gauss residue at $p$ followed by orders of vanishing. The choices for different $p$ work simultaneously.
\end{theorem}
\begin{proof}
\emph{Interpolation.}
Move the prescribed points into the affine line by a rational automorphism. By Proposition~\ref{prop:small} and the projection formula, the symbols $\{r,Na\}$ with $r\in\mathbb Q^\times$ and $a\in L^\times$ generate $T(\mathbb Q)$. Write $L=\mathbb Q(\sqrt d)$ for a squarefree integer $d$. Interpolate any prescribed nonzero values of $a$ by a monic polynomial $A=U+\sqrt d\,V$ coprime to its conjugate. Indeed take a nonzero interpolant $V$ for the second coordinates, then a monic $U$ of larger degree with the required first coordinates, avoiding the remaining zeros of $V$ by the Chinese remainder theorem. Choose the degree sufficiently large to do the same for a monic $B$ interpolating ones. Every zero of $NA$ or $NB$ splits $L$, since a common zero of the conjugate factors is excluded. Also $f=N(A/B)$ has value one at infinity.

The class of $\{r,f\}$ gives a section of $\mathcal C$ away from the zeros of $NA$ and $NB$, by transfer. The ratio $A/B$ is a unit there, including at infinity. Glue this symbol class to zero on $\mathbb P^1_L$, since all three sheaves vanish after splitting. These two charts form a Nisnevich cover. By prescribing a given value of $a$ at one point and ones at all other points, and then adding the sections, we obtain interpolation for $\mathcal C$ and hence for its two quotients, since taking sections at a field is exact.

\emph{Sections invisible at all rational points.}
Fix an odd inert prime $p$. Starting with $P_0=z$, put
\[
 P_{j+1}=d(P_j^p-P_j),\qquad
 f_j=\frac{(P_j+1)^2-d}{(P_j-1)^2-d},
 \qquad \alpha_{p,j}=\{p,f_j\}\quad (j\geqslant1).
\]
The numerator and denominator are norms with equal leading coefficients, and all their zeros split $L$. As above this gives a section of $\mathcal C$.

At any rational argument, $f_j$ is a unit at every odd inert or ramified prime $q$. For a $q$-integral argument and $q=p$ or $q\mid d$ we have $P_j\equiv0\bmod q$, so $f_j$ reduces to one. At any other inert prime $d$ is a nonsquare modulo $q$. If the argument has negative valuation, each step of the recursion takes a negative valuation $v$ to $v_q(d)+pv<0$, since $d$ is squarefree. Again the ratio reduces to one. At infinity its value is one. Thus at $p$ the second entry has residue one, and elsewhere among these primes both entries are units. By Theorem~\ref{thm:signbridge} all rational evaluations vanish.

\emph{Retractions at one prime.}
Use the Gauss valuation above $p$, with residue field $\mathbb F_p(z)$. It is inert in $L(z)$. Its tame symbol kills $D$ and takes $T[2]$ to signs, as in Proposition~\ref{prop:onevariable}. Modulo $p$ the derivative of $P_j$ is $(-d)^j$. At a zero or pole of the reduced $f_j$ one has
\[
                 P_j=\pm1\pm\sqrt d\ \in\mathbb F_{p^2}.
\]
These are four distinct values of nonzero trace. All zeros and poles are simple. The next iterate has trace zero and so does every subsequent iterate, by the recursion. Hence these supports are pairwise disjoint as $j$ varies.

For each $j$ take the order at one irreducible factor of the reduced numerator after the tame symbol. This gives a homomorphism to $\Z$ for both $\mathcal C$ and $\Delta_{Z_2}$ at $\mathbb Q(z)$. It takes $\alpha_{p,j}$ to one and all the other chosen classes to zero. Indeed for a class constructed at another prime both entries are Gauss units here, since the leading coefficients of its iterates are units at $p$. Only finitely many Gauss residues are nontrivial on a fixed symbol, and each has finite divisor. We therefore have a direct sum retraction, also after precomposition with generic restriction. For $\Delta_{Z_1}=\mathcal C/3$ take the tame symbol modulo cubes and the order modulo three. Finally every $f_j$ is a unit at all nonsplit closed points, including infinity, proving the residue assertion.
\end{proof}

\medskip
\noindent\textbf{Acknowledgements.}
I am grateful to Tom Bachmann for drawing my attention to the error in the proof of \cite[Lemma~2.9]{CH} during my visit to Johannes Gutenberg University Mainz in the summer of 2025.

\Needspace{4.5\baselineskip}
\section*{AI methodology}
I used ChatGPT (OpenAI), in particular GPT-6 Astra Pro in earlier work, to help develop mathematical arguments, test potential counterexamples, search the literature, draft and revise the text, and write code to find and check explicit examples. I take full responsibility for all mathematical claims and proofs.

\end{document}